\documentclass[11pt]{amsart}
\usepackage[margin=1.1in]{geometry}
\usepackage{amsmath,amssymb,amsthm}
\usepackage{enumitem}
\usepackage{booktabs,array}
\usepackage{tikz}
\usetikzlibrary{positioning,arrows.meta,calc,shapes.geometric}
\usepackage[colorlinks=true,linkcolor=blue,citecolor=blue,urlcolor=blue]{hyperref}

\hypersetup{hidelinks}
\newtheorem{theorem}{Theorem}
\newtheorem{proposition}{Proposition}
\newtheorem{lemma}{Lemma}
\newtheorem{corollary}{Corollary}
\newtheorem{maintheorem}{Theorem}

\newtheorem*{mainthm}{Main Theorem}
\theoremstyle{definition}
\newtheorem{definition}{Definition}
\newtheorem{example}{Example}
\newtheorem{remark}{Remark}

\newcommand{\R}{\mathbb{R}}
\newcommand{\Z}{\mathbb{Z}}
\newcommand{\bT}{{}^b T}
\newcommand{\bOm}{{}^b\Omega}
\newcommand{\bH}{{}^b H}
\newcommand{\bd}{{}^b d}
\newcommand{\bgrad}{{}^b\nabla}
\newcommand{\cB}{\mathcal B}
\DeclareMathOperator{\Crit}{Crit}
\DeclareMathOperator{\res}{res}
\DeclareMathOperator{\Hess}{Hess}
\newcommand{\degb}{\deg_b}
\newcommand{\Mod}{\mathcal{M}}
\newcommand{\tr}{{\rm transit}}

\begin{document}

\title[Morse theory and $b$-cohomology]{Morse theory and $b$-cohomology}

\author{Alberto Ibort}
\thanks{Alberto Ibort acknowledges support from the Severo Ochoa Program for Centers of Excellence in R\&D (grant \mbox{CEX-2023-001347-S}), funded by MCIN/\allowbreak AEI/\allowbreak 10.13039/\allowbreak 501100011033, the MINECO research project \mbox{PID2024-160539NB-I00}, and the Comunidad de Madrid project QUITEMAD-CM (\mbox{TEC-2024/COM-84}).}
\address{Alberto Ibort, Departamento de Matem\'aticas, Universidad Carlos III de Madrid, and Instituto de Ciencias Matem\'aticas (ICMAT), Madrid}

\author{Eva Miranda}
\thanks{Eva Miranda acknowledges support from the Catalan Institution for Research and Advanced Studies \mbox{(ICREA)} through the 2021 \mbox{ICREA} Acad\`emia Prize and from AGAUR through the 2026 Acad\`emia \mbox{Excel\kern-.075em\ensuremath{\cdot}\kern-.075em l\`encia} Award. She is also supported by the Spanish State Research Agency through the \mbox{INTERGAP} project \mbox{PID2023-146936NB-I00} (MCIU/\allowbreak AEI/\allowbreak 10.13039/\allowbreak 501100011033/\allowbreak FEDER, UE), the joint DFG--AEI project \mbox{AQUACELL} (\mbox{PCI2024-155042-2}), and the Severo Ochoa and Mar\'{\i}a de Maeztu Program for Centers and Units of Excellence in R\&D (project \mbox{CEX2020-001084-M}). She is also supported by the AGAUR grant 2025 SGR 00878 for GEOMVAP (Geometry of Manifolds and Applications) and by the Distinguished Professors Program 2024-2028 at the ICMAT-Madrid under the Severo Ochoa seal of excellence. E.M. also gratefully acknowledges OpenAI and Anthropic for providing
access to frontier AI models through the
\emph{ChatGPT for Academic Researchers} programme and the
\emph{Claude Team plan for Scientists}, respectively.}
\address{Eva Miranda, Laboratory of Geometry and Dynamical Systems and SYMCREA\\ \mbox{Department} of Mathematics, Universitat Polit\`ecnica de Catalunya\\ and Centre de Recerca Matem\`atica, Barcelona}

\date{December 18, 2026}

\dedicatory{To Kai Cieliebak on the occasion of his sixtieth birthday}

\subjclass[2020]{Primary 57R70, 37D15; Secondary 37C10, 53D17, 58A12, 57R19}
\keywords{Morse theory, $b$-manifolds, $b$-cohomology, $b$-metric, semistable critical points, Thom--Smale complex}

\begin{abstract}
We construct a Morse complex for the $b$-cohomology of a closed manifold $M$ with a distinguished hypersurface $Z$. The anchored gradient of a smooth function $h$ with respect to a $b$-metric is tangent to the hypersurface, and, for generic $h$, the critical points of $h|_Z$ are zeros of saddle-node type. Trajectories off $Z$ approach each such zero from one side and leave it on the other. The complex has two summands. The differential on the first counts direct trajectories and transits. A transit is a broken trajectory that passes through one or more of these zeros. The second is the Morse complex of $h|_Z$ shifted up by one degree. The transit differential agrees with the Morse differential of every Riemannian Morse--Smale gradient of $h$ sufficiently close in $C^1$ to the anchored gradient under a standard stratified Morse--Smale hypothesis, and with the differential obtained by splitting each degenerate zero into two hyperbolic ones by a logarithmic perturbation and canceling them algebraically. The decoupling between the two sectors of the complex is realized by a cellular model in which one attaches a circle at each point of $Z$. We illustrate the construction on the circle, the sphere, and the projective plane.
\end{abstract}

\maketitle

\section{Introduction}\label{sec:intro}

\subsection{Morse theory and its complex}
A Morse function $f$ on a closed manifold $M$, together with a generic Riemannian metric, defines a cochain complex that computes the cohomology of $M$. Its generators are the critical points of $f$, graded by their Morse indices, and its differential counts, with signs, the descending gradient lines that join critical points whose indices differ by one. This is the Thom--Smale--Witten complex \cite{Wi82,La92,Sch93,AD14}. Witten obtained it by studying the low-lying spectrum of the Laplacian associated with $e^{-tf}de^{tf}$ \cite{Wi82,HS85}, and Floer used its formal structure to define homology theories in infinite dimensions, where, in Hamiltonian Floer theory, the critical points are periodic Hamiltonian orbits and the gradient lines solve a perturbed Cauchy--Riemann equation \cite{FlW,FlC}.

\subsection{$b$-Manifolds and $b$-symplectic geometry}
A \emph{$b$-manifold} is a pair $(M,Z)$ consisting of a closed manifold $M$ and a closed embedded hypersurface $Z$. The vector fields tangent to $Z$ are the sections of a vector bundle, the $b$-tangent bundle $\bT M$, which is a Lie algebroid, and the natural cohomology of the pair is the corresponding Lie algebroid cohomology $\bH^\bullet(M)$, the \emph{$b$-cohomology}. The notion goes back to Melrose's $b$-calculus on manifolds with boundary \cite{Me}. Its main source of examples is $b$-symplectic, or log-symplectic, geometry \cite{GMP}. A symplectic form on $\bT M$ is called a $b$-symplectic form. Its inverse induces a Poisson bivector whose top exterior power vanishes transversely along $Z$. Its Poisson cohomology is $\bH^\bullet(M)$ \cite{GMP}. The Arnold conjecture on such manifolds has been studied in \cite{BMO} for admissible Hamiltonians with a logarithmic term. The Floer complex in that work is defined on $M\setminus Z$, where a maximum principle keeps the Floer cylinders away from $Z$.

This work is part of a program \cite{IMw} whose long-term aim is a Morse--Witten--Floer theory adapted to the $b$-structure, whose cohomology would be $\bH^\bullet(M)$ rather than the cohomology of $M$ or of $M\setminus Z$. Here we address the finite-dimensional problem that precedes the analysis of Floer cylinders.

\subsection{The problem}
By a theorem of Mazzeo and Melrose (Theorem~\ref{thm:MM} below),
\[
 \bH^\bullet(M)\cong H^\bullet(M)\oplus H^{\bullet-1}(Z).
\]
Applying ordinary Morse theory separately to $M$ and to $Z$ gives Morse inequalities for $\bH^\bullet(M)$ immediately. Can one recover both summands from a single flow on $(M,Z)$? More precisely, which trajectories of the gradient induced by a $b$-metric should the differential count?

A $b$-metric is a metric on the bundle $\bT M$. The gradient of a smooth function $h$ with respect to it, pushed forward to $TM$, is a smooth vector field $V_h$ on $M$ that we call the \emph{anchored gradient}. For a generic $h$, three features of $V_h$ govern the descending flow $\dot x=-V_h(x)$ (Section~\ref{sec:bmetrics}):
i) $V_h$ is tangent to $Z$, hence no trajectory crosses $Z$;
ii) besides the critical points of $h$, $V_h$ vanishes at the critical points of $h_Z=h|_Z$;
iii) these extra zeros are degenerate, of saddle-node type. Trajectories off $Z$ approach them from one side and leave them on the other.
The simplest candidate, a complex whose generators are all the zeros of $V_h$ and whose differential counts the trajectories joining them, fails to compute $b$-cohomology, as the sphere already shows (Section~\ref{ss:naive}). In this example, the count records outgoing trajectories at the extra zeros and misses incoming ones.

\subsection{The answer}
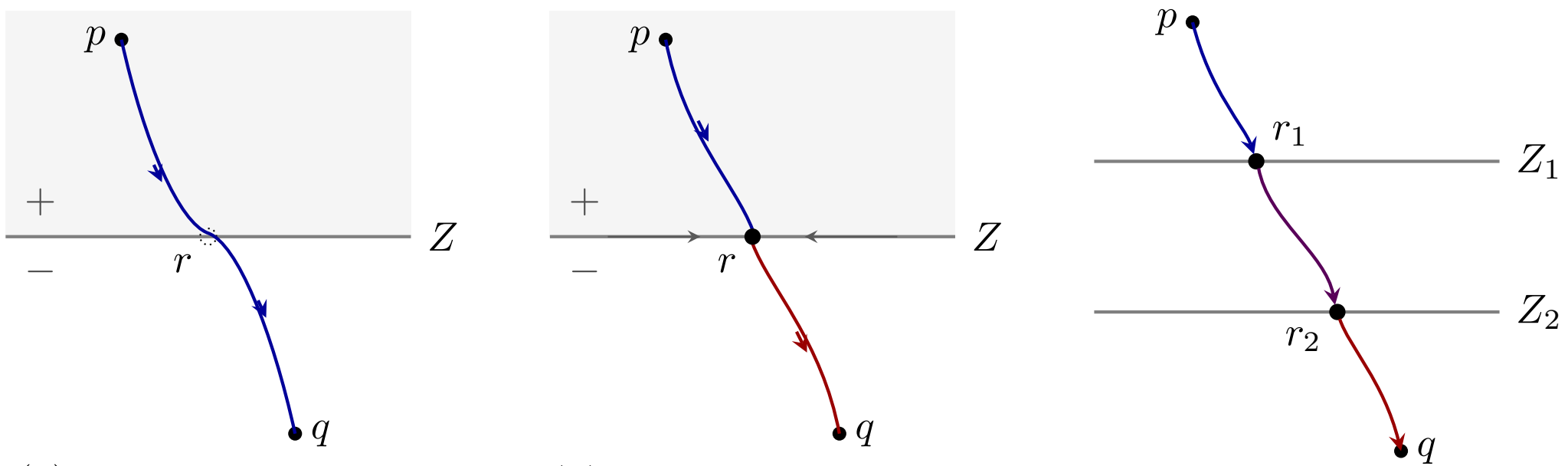
\begin{figure}[ht]
\centering
\begin{tikzpicture}[x=1cm,y=1cm,>=stealth,font=\small]
\begin{scope}
 \fill[gray!8] (-1.75,0) rectangle (1.75,1.95);
 \draw[thick,gray] (-1.75,0)--(1.75,0) node[right,black] {$Z$};
 \node[gray!60!black] at (-1.45,0.3) {$+$};
 \node[gray!60!black] at (-1.45,-0.3) {$-$};
 \fill (-0.75,1.7) circle (1.7pt) node[left] {$p$};
 \fill (0.75,-1.7) circle (1.7pt) node[right] {$q$};
 \draw[densely dotted] (0,0) circle (2pt);
 \node[below left] at (0,-0.02) {$r$};
 \draw[thick,blue!60!black] (-0.75,1.7) .. controls (-0.55,0.8) and (-0.25,0.12) .. (0,0.03)
   .. controls (0.25,-0.06) and (0.55,-0.8) .. (0.75,-1.7);
 \draw[->,thick,blue!60!black] (-0.47,0.62)--(-0.40,0.47);
 \draw[->,thick,blue!60!black] (0.43,-0.55)--(0.50,-0.70);
 \node[align=center] at (0,-2.35) {(a) a gradient line for\\ $(G_b+\varepsilon\bar g^{-1})^{-1}$, $\varepsilon>0$};
\end{scope}
\begin{scope}[xshift=4.7cm]
 \fill[gray!8] (-1.75,0) rectangle (1.75,1.95);
 \draw[thick,gray] (-1.75,0)--(1.75,0) node[right,black] {$Z$};
 \node[gray!60!black] at (-1.45,0.3) {$+$};
 \node[gray!60!black] at (-1.45,-0.3) {$-$};
 \draw[->,gray!70!black] (-1.25,0)--(-0.45,0);
 \draw[->,gray!70!black] (1.25,0)--(0.45,0);
 \fill (-0.75,1.7) circle (1.7pt) node[left] {$p$};
 \fill (0.75,-1.7) circle (1.7pt) node[right] {$q$};
 \draw[thick,blue!60!black] (-0.75,1.7) .. controls (-0.6,0.9) and (-0.15,0.45) .. (0,0.06);
 \draw[->,thick,blue!60!black] (-0.47,1.0)--(-0.38,0.82);
 \draw[thick,red!60!black] (0,-0.06) .. controls (0.15,-0.45) and (0.6,-0.9) .. (0.75,-1.7);
 \draw[->,thick,red!60!black] (0.38,-0.82)--(0.47,-1.0);
 \fill (0,0) circle (2pt);
 \node[below left] at (0,-0.02) {$r$};
 \node[align=center] at (0,-2.35) {(b) the limiting transit\\ $p\to r\to q$ for the $b$-metric};
\end{scope}
\begin{scope}[xshift=9.4cm]
 \draw[thick,gray] (-1.75,0.65)--(1.75,0.65) node[right,black] {$Z_1$};
 \draw[thick,gray] (-1.75,-0.65)--(1.75,-0.65) node[right,black] {$Z_2$};
 \fill (-0.9,1.85) circle (1.7pt) node[left] {$p$};
 \fill (0.9,-1.85) circle (1.7pt) node[right] {$q$};
 \fill (-0.35,0.65) circle (2pt) node[above right] {$r_1$};
 \fill (0.35,-0.65) circle (2pt) node[below left] {$r_2$};
 \draw[->,thick,blue!60!black] (-0.9,1.85) .. controls (-0.75,1.25) and (-0.45,0.95) .. (-0.37,0.71);
 \draw[->,thick,violet!70!black] (-0.33,0.59) .. controls (-0.25,0.15) and (0.25,-0.15) .. (0.33,-0.59);
 \draw[->,thick,red!60!black] (0.37,-0.71) .. controls (0.45,-0.95) and (0.75,-1.25) .. (0.9,-1.85);
 \node[align=center] at (0,-2.35) {(c) a transit through\\ two semistable zeros};
\end{scope}
\end{tikzpicture}
\caption{Transits, with $h$ decreasing downward. In (a) and (b) the shaded half-plane is the positive side at $r$, the side into which $h$ increases. (a) A gradient line of $h$ for the regularized cometric $G_b+\varepsilon\bar g^{-1}$ crosses $Z$ near $r$. (b) For the $b$-metric no trajectory crosses $Z$: the incoming trajectory (blue) converges to $r$ from the positive side, the outgoing one (red) leaves $r$ into the negative side, and the gray arrows show the flow on $Z$. In the local product model, as $\varepsilon\to0^+$ the lines in (a) converge to the transit in (b). (c) A transit through two semistable zeros on two components of $Z$.}\label{fig:transits}
\end{figure}

Let $p,q$ be critical points of $h$ with $\lambda_q=\lambda_p-1$. A \emph{transit} from $p$ to $q$ is a chain of trajectories of $-V_h$ in $M\setminus Z$
\[
 p\longrightarrow r_1\longrightarrow r_2\longrightarrow\cdots\longrightarrow r_m\longrightarrow q,\qquad m\ge1,
\]
through critical points $r_l$ of $h_Z$, with each incoming and outgoing pair lying on opposite local sides of $Z$ (Figure~\ref{fig:transits}). A transit is the $b$-geometric replacement of a gradient line that crosses $Z$. Our results can be summarized as follows.

\begin{mainthm}
Let $(M,Z)$ be a closed $b$-manifold, let $h$ be a Morse function on $M$ such that $h_Z=h|_Z$ is Morse and $\Crit(h)\cap Z=\varnothing$, and let $g$ be a $b$-metric for which the anchored gradient $V_h$ is stratified Morse--Smale (this holds for a residual set of $b$-metrics). Let $C_b(h)$ be the graded real vector space generated by the critical points $p$ of $h$, in degree $\lambda_p$, and by symbols $\theta r$, one for each critical point $r$ of $h_Z$, in degree $j_r+1$, where $j_r$ is the index of $r$ for $h_Z$. Let $\delta_b=\delta_{\tr}\oplus(-\theta\,\partial_{h_Z})$, where $\delta_{\tr}$ counts direct trajectories and transits and $\partial_{h_Z}$ is the Morse cochain differential of $h_Z$ for the induced metric. The following statements hold.
\begin{enumerate}[label=(\roman*)]
\item $\delta_b^2=0$ and $H^\bullet(C_b(h),\delta_b)\cong\bH^\bullet(M)$ (Theorem~\ref{mthm:transit});
\item $\delta_{\tr}$ is the Morse differential of every Riemannian Morse--Smale gradient of $h$ sufficiently close to $V_h$ in $C^1$ (Theorem~\ref{mthm:cometric});
\item $\delta_{\tr}$ is also the differential obtained by splitting each semistable zero into two hyperbolic zeros and canceling the pair algebraically, for every sufficiently small Morse--Smale logarithmic perturbation $h+k\log\zeta$ with $k>0$ and $\zeta=|z|$ locally near $Z$ (Theorem~\ref{mthm:log}).
\end{enumerate}
Neither coorientability of $Z$ nor a product structure of the metric near $Z$ is needed.
\end{mainthm}

\subsection{Comments on the result}
First, the generators of $C_b(h)$ are exactly the zeros of $V_h$, with the critical points of $h_Z$ placed in the degrees that the relative $b$-cohomology of sublevel sets assigns to them (Theorem~\ref{thm:residue}). The complex therefore realizes the $b$-Morse inequalities at the chain level.

Second, the differential has two kinds of blocks. Both regularizations in (ii) and (iii) determine the same \emph{bulk} block $\delta_{\tr}$. Notice that the critical points of $h_Z$, which an ordinary gradient of $h$ does not see at all, enter the bulk differential only through transits. The \emph{residue} block $-\theta\,\partial_{h_Z}$ is the tangential Morse differential. We set the entries between the two sectors equal to zero by convention. The motivation comes from homological algebra, where $b$-cohomology is relative cohomology with its coupling switched off (Proposition~\ref{prop:decoupled}).

Third, the isomorphism $\bH^\bullet(M)\cong H^\bullet(M)\oplus H^{\bullet-1}(Z)$ and the numerical Morse inequalities are classical or formal consequences of classical results, and the algebraic cancellation that produces the transit sum is that of algebraic Morse theory \cite{Fo98,Ko05,Sk06,JW09}. What is new is the analysis of the semistable zeros of anchored gradients for arbitrary $b$-metrics, the transits, the compactness theory for limits of trajectories through such zeros, and the two identifications (ii) and (iii).

Finally, the two regularizations treat a semistable zero in opposite ways. The cometric regularization removes the zero in the normal direction, and trajectories cross $Z$ through a narrow bottleneck; the transit is then reassembled dynamically. The logarithmic regularization splits the zero into a pair of hyperbolic zeros by a transcritical bifurcation; the transit is then reassembled algebraically, by cancellation. The two constructions give the same signed count.

\subsection[Organization of the paper]{Organization of the paper}
Section~\ref{sec:bmanifolds} recalls $b$-manifolds and $b$-cohomology, and Section~\ref{sec:bmetrics} describes $b$-metrics, anchored gradients and the local structure of their zeros. Section~\ref{sec:residue} explains how sublevel sets fix the degrees. Section~\ref{sec:transits} shows why the obvious complex fails, defines transits and the transit complex, and sketches how compactness and an index count yield the finiteness assertion of Theorem~\ref{mthm:transit}. Section~\ref{sec:regularisations} is devoted to the two regularizations. Section~\ref{sec:examples} works out examples on the circle, the sphere, and the projective plane. Section~\ref{sec:other} compares the construction with Morse theory on manifolds with boundary and related theories, and Section~\ref{sec:conclusions} lists some open problems. Appendix~\ref{app:homological} gives the homological algebra of the splitting, and Appendix~\ref{app:compactness} proves the compactness and finiteness statements.

\section{$b$-manifolds and $b$-cohomology}\label{sec:bmanifolds}
In this section we recall the basic notions, mainly to fix notation. The reader will find more details in \cite{Me,GMP} and in Appendix~\ref{app:homological}, especially Section~\ref{ss:app-restriction}.
\subsection{The $b$-tangent bundle}
\begin{definition}
A \emph{$b$-manifold} is a pair $(M,Z)$, where $M$ is a closed connected manifold of dimension $n$ and $Z\subset M$ is a closed embedded hypersurface, with connected components $Z_1,\dots,Z_N$. A component $Z_i$ is \emph{two-sided} if its normal bundle is trivial and \emph{one-sided} otherwise.
\end{definition}

Every point of $Z$ has a neighborhood in which $Z$ has two sides. A \emph{local defining function} is a function $z$ with $Z=\{z=0\}$ and $dz\neq0$ along $Z$, and $(z,y)$, $y=(y_1,\dots,y_{n-1})$, will denote coordinates adapted to $Z$. A vector field is tangent to $Z$ if and only if, in such coordinates, it can be written as
\[
 X=a\,z\partial_z+\sum_i b_i\,\partial_{y_i},\qquad a,b_i\ \text{smooth}.
\]
Hence these vector fields are the sections of a vector bundle $\bT M$ of rank $n$, the \emph{$b$-tangent bundle}, with local frame $z\partial_z,\partial_{y_1},\dots,\partial_{y_{n-1}}$. The inclusion of vector fields induces a bundle map $\rho\colon\bT M\to TM$, the \emph{anchor}, and with the bracket of vector fields $\bT M$ is a Lie algebroid. The anchor is an isomorphism over $M\setminus Z$. Along $Z$ its image is $TZ$ and its kernel is spanned by the section $E=z\partial_z|_Z$, which does not depend on the defining function (if $z'=gz$ then $z\partial_z$ and $z'\partial_{z'}$ agree along $Z$). In particular, $E$ is defined even along one-sided components. The orbits of the Lie algebroid are the components of $M\setminus Z$ and the components of $Z$.

Throughout the paper we fix a tubular neighborhood $\pi\colon U\to Z$, a fiber norm $\zeta$ on the normal bundle, extended to a function on $M$ that is smooth and positive off $Z$, and a nonnegative cutoff $\chi(\zeta)$ equal to one near $Z$ and supported in $U$. Locally $\zeta=|z|$ for suitable defining functions.

\subsection{$b$-Forms and the residue}
The $b$-cotangent bundle has the dual frame $dz/z$, $dy_1$, \dots, $dy_{n-1}$. Sections of $\Lambda^\bullet(\bT M)^*$ are called \emph{$b$-forms}. With the Lie algebroid differential they form a complex $\bOm^\bullet(M)$, and its cohomology $\bH^\bullet(M)$ is the \emph{$b$-cohomology} of $(M,Z)$. Off $Z$ this is just the de Rham complex. Near $Z$ every $b$-form can be written as
\[
 \omega=\alpha+\frac{dz}{z}\wedge\beta,
\]
with $\alpha,\beta$ smooth forms without $dz$, and $\res\omega=\beta|_Z$ is a well-defined form on $Z$, the \emph{residue} of $\omega$. For a smooth function $h$ we write $\bd h$ for its differential seen as a $b$-form,
\[
 \bd h=z\partial_zh\,\frac{dz}{z}+\sum_i\partial_{y_i}h\,dy_i .
\]

\begin{theorem}[Mazzeo--Melrose \cite{Me,GMP}]\label{thm:MM}
The sequence
\[
 0\to\Omega^\bullet(M)\to\bOm^\bullet(M)\xrightarrow{\ \res\ }\Omega^{\bullet-1}(Z)\to0
\]
is exact, and $\res\circ d=-d\circ\res$. The map $s(b)=\chi(\zeta)\frac{d\zeta}{\zeta}\wedge\pi^*b$ satisfies $\res\circ s={\rm id}$ and $d\circ s=-s\circ d$, so that $\Phi(\alpha,b)=\alpha+s(b)$ is an isomorphism of complexes from $\Omega^\bullet(M)\oplus\Omega^{\bullet-1}(Z)$, with differential $(d,-d_Z)$, onto $\bOm^\bullet(M)$. In particular
\[
 \bH^k(M)\cong H^k(M)\oplus H^{k-1}(Z).
\]
\end{theorem}

\begin{example}\label{ex:bH}
We list Betti numbers in increasing degree, $(b_0,b_1,\ldots,b_n)$, and use such tuples throughout as shorthand for graded dimensions. The two summands in Theorem~\ref{thm:MM} give the following examples.
i) $M=S^1$ with $Z$ two points gives $\bH^\bullet=(1,1)+(0,2)=(1,3)$;
ii) $M=S^2$ with $Z$ the equator gives $(1,0,1)+(0,1,1)=(1,1,2)$;
iii) $M=T^2$ with $Z$ two parallel circles gives $(1,2,1)+(0,2,2)=(1,4,3)$.
\end{example}

\subsection{$b$-Cohomology as decoupled relative cohomology}
The following observation guides the construction of the Morse complex.

\begin{proposition}[App. \ref{app:homological}]\label{prop:decoupled}
For $\varepsilon\in\R$ let $C_\varepsilon^k=\Omega^k(M)\oplus\Omega^{k-1}(Z)$, with differential
\[
 D_\varepsilon(\alpha,b)=\bigl(d\alpha,\ \varepsilon\,\iota^*\alpha-db\bigr),
\]
where $\iota\colon Z\to M$ is the inclusion. Then $D_\varepsilon^2=0$, the cohomology of $C_\varepsilon$ is $H^\bullet(M,Z)$ if $\varepsilon\neq0$, and it is $\bH^\bullet(M)$ if $\varepsilon=0$.
\end{proposition}

Indeed, $C_1$ is the shifted mapping cone of $\iota^*$, which computes relative cohomology \cite{BT}, and $C_0$ is the complex of Theorem~\ref{thm:MM}. Thus $H^\bullet(M,Z)$ and $\bH^\bullet(M)$ admit models on the same graded vector space and differ only by the coupling $\iota^*$. In this sense, \emph{$b$-cohomology is relative cohomology with its coupling switched off}. In Morse-theoretic terms the problem is to switch this coupling off using only the $b$-geometry.

We will also need the restriction of $\bT M$ to $Z$. The form $\theta=(d\zeta/\zeta)|_Z$ satisfies $\theta(E)=1$, and its kernel is a subalgebroid mapped isomorphically onto $TZ$ by the anchor. Hence $\bT M|_Z\cong TZ\oplus(Z\times\R)$, with $E$ spanning the second factor, and the Lie algebroid complex of $\bT M|_Z$ is
\begin{equation}\label{eq:restricted}
 \Omega^\bullet(Z)\otimes\Lambda[\theta]=\Omega^\bullet(Z)\oplus\theta\wedge\Omega^{\bullet-1}(Z),\qquad d(a+\theta\wedge b)=da-\theta\wedge db.
\end{equation}
Restricting $b$-forms to $Z$ gives an exact sequence $0\to\Omega^\bullet(M,Z)\to\bOm^\bullet(M)\to\Omega^\bullet(Z)\otimes\Lambda[\theta]\to0$, whose connecting map is the classical coboundary of the pair $(M,Z)$ on the unshifted summand and vanishes on the shifted summand (see Appendix \ref{app:homological}).

\subsection{$b$-Symplectic structures}
We recall a few facts from \cite{GMP}. A \emph{$b$-symplectic form} on $(M,Z)$, $\dim M=2m$, is a closed $b$-form of degree two that is nondegenerate on $\bT M$. Near $Z$ there are coordinates in which $\omega=\frac{dz}{z}\wedge dt+\sum_{i<m}dx_i\wedge dy_i$, and the dual bivector is a Poisson structure whose $m$-th power vanishes transversely precisely along $Z$. The residue of $\omega$ and the restriction of its smooth part define a cosymplectic structure on $Z$. A $b$-function $H$ defines a $b$-Hamiltonian vector field $X_H$ by $\iota_{X_H}\omega=-\bd H$. For instance, if $c\neq0$, then $X_{c\log|z|}=c\,\partial_t$, which is tangent to $Z$ and does not vanish there. If $J$ is an almost complex structure on $\bT M$ compatible with $\omega$ and $g=\omega(\cdot,J\cdot)$, then
\[
 X_H=J\,\bgrad H,
\]
which relates the $b$-gradient introduced below to the Hamiltonian vector field in the same way as in ordinary symplectic geometry.

\section{$b$-metrics and anchored gradients}\label{sec:bmetrics}
This section describes the gradient dynamics that a $b$-metric induces on $M$. The key point is the local structure of the extra zeros that appear on $Z$. Throughout, $h$ is a smooth function on $M$ and $h_Z=h|_Z$.

\subsection{$b$-metrics}
\begin{definition}
A \emph{$b$-metric} on $(M,Z)$ is a smooth positive definite fiber metric $g$ on $\bT M$ ~\cite[Definition~2.8]{MOP22}. In adapted coordinates
\[
 g=g_{00}\Bigl(\frac{dz}{z}\Bigr)^2+2\sum_i g_{0i}\,\frac{dz}{z}\,dy_i+\sum_{i,j}g_{ij}\,dy_i\,dy_j,
\]
where the matrix $(g_{ab})$ is smooth and positive definite up to and including $z=0$.
\end{definition}

$b$-metrics always exist: if $\bar g$ is a Riemannian metric on $M$, then $\rho^*\bar g+\chi(\zeta)(d\zeta/\zeta)^2$ is one. A $b$-metric is a \emph{product} near $Z$ if it is $(d\zeta/\zeta)^2+\pi^*g_Z$ on a tubular neighborhood. On a two-sided collar, this product form is called an \emph{asymptotically exact} $b$-metric in \cite[Definition~2.12]{MOP22}. We allow arbitrary mixed terms unless a product model is specified. The number $|E|_g^2=g_{00}|_Z$ is an intrinsic positive function on $Z$, and $g$ induces a metric $g_Z$ on $Z$ by identifying $TZ$ with the $g$-orthogonal complement of $E$.

\begin{figure}[ht]
\centering
\begin{tikzpicture}[x=1cm,y=1cm,>=stealth,font=\small]
\begin{scope}
 \fill[blue!5] (1.3,0) arc (0:180:1.3cm) arc (180:360:1.3cm and 0.32cm);
 \draw[thick] (0,0) circle (1.3);
 \draw[gray,dashed] (1.3,0) arc (0:180:1.3cm and 0.32cm);
 \draw[very thick,gray!70!black] (-1.3,0) arc (180:360:1.3cm and 0.32cm);
 \node[right] at (1.3,0) {$Z$};
 \node at (0,0.75) {$M_+$};
 \node at (0,-0.8) {$M_-$};
 \node at (0,-1.85) {(a) the pair $(M,Z)$};
\end{scope}
\foreach \yy/\lab in {0.85/{M_+},-0.95/{M_-}}{
\begin{scope}[shift={(3.4,\yy)}]
 \fill[blue!5] (0,0.55) arc (90:270:0.55) -- (3.0,-0.55) -- (3.0,0.55) -- cycle;
 \draw[thick] (0,0.55) arc (90:270:0.55);
 \draw[thick] (0,0.55) -- (3.0,0.55); \draw[thick] (0,-0.55) -- (3.0,-0.55);
 \draw[thick,dotted] (3.0,0.55) -- (3.7,0.55); \draw[thick,dotted] (3.0,-0.55) -- (3.7,-0.55);
 \foreach \xx in {0.7,1.5,2.3}{
  \draw[gray!70] (\xx,-0.55) arc (-90:90:0.13cm and 0.55cm);
  \draw[gray!50,dashed] (\xx,0.55) arc (90:270:0.13cm and 0.55cm);}
 \node at (0.25,0) {$\lab$};
\end{scope}}
\draw[->] (5.0,-0.03) -- (6.6,-0.03) node[right] {$t=\log|z|\to-\infty$};
\node at (5.2,-1.95) {(b) $M\setminus Z$ with a $b$-metric};
\end{tikzpicture}
\caption{A $b$-metric seen from $M\setminus Z$. (a) The sphere with $Z$ the equator. (b) With a $b$-metric, each side of $Z$ becomes an asymptotically cylindrical end, $t=\log|z|\to-\infty$, so that $Z$ lies at infinite distance. For a one-sided component the two ends are glued into a single end whose cross-section is the connected double cover of $Z$.}\label{fig:cylinder}
\end{figure}
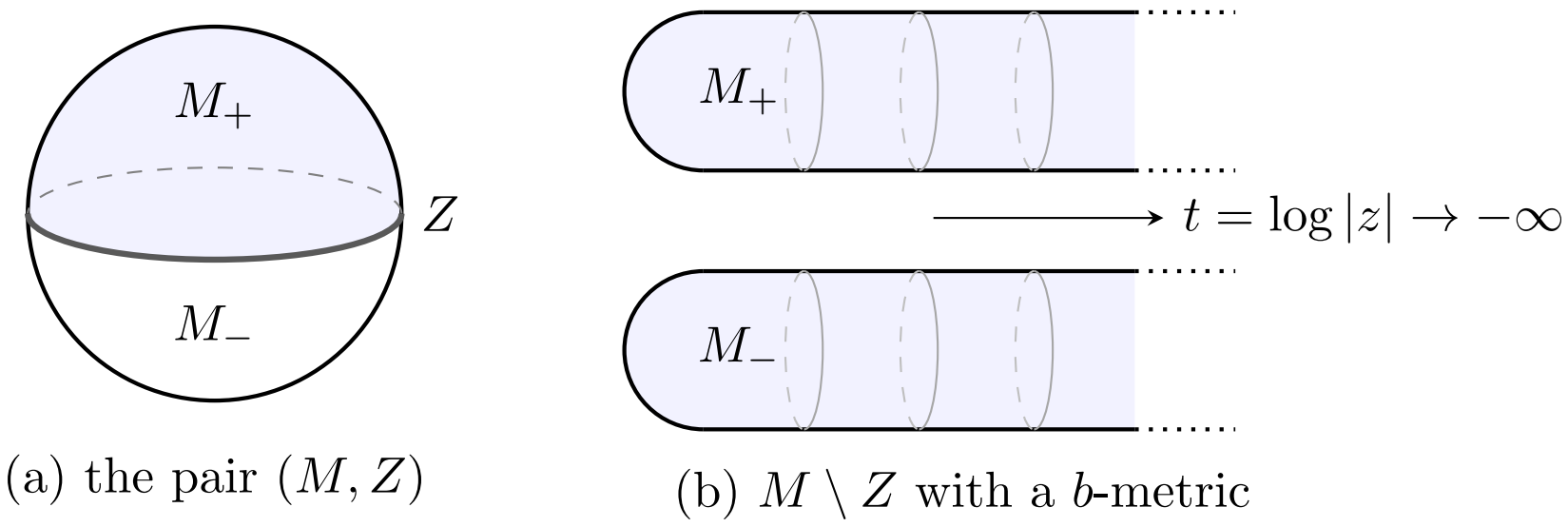

Off $Z$ a $b$-metric is an ordinary Riemannian metric. With $t=\log|z|$ on each local side of $Z$ we have $dz/z=dt$, and the metric becomes, up to terms of order $e^t$, translation invariant in $t$. Thus the ends are \emph{asymptotically cylindrical}, with cross-sections given by the components of the unit normal bundle (Figure~\ref{fig:cylinder}). If $Z\neq\varnothing$, then $M\setminus Z$ is complete, has infinite volume, and $Z$ lies at infinite distance. This is the point of view of Melrose's $b$-calculus \cite{Me}.

\subsection{The anchored gradient}
\begin{definition}
The \emph{$b$-gradient} of $h$ is the section $\bgrad h=g^{-1}(\bd h)$ of $\bT M$, and its image
\[
 V_h=\rho(\bgrad h)=G_b\,dh,\qquad G_b=\rho\circ g^{-1}\circ\rho^*,
\]
is the \emph{anchored gradient} of $h$. The tensor $G_b$ is the \emph{anchored cometric}.
\end{definition}

In adapted coordinates, if $(g^{ab})$ denotes the inverse of $(g_{ab})$,
\[
 G_b=\begin{pmatrix} z^2g^{00} & z\,g^{0j}\\ z\,g^{i0} & g^{ij}\end{pmatrix}.
\]
Thus $G_b$ is a smooth, symmetric, positive semidefinite cometric on $M$. It is positive definite off $Z$, and along $Z$ its kernel is the conormal line. For a product metric $g=(dz/z)^2+g_Z$,
\[
 V_h=z^2\,\partial_zh\,\partial_z+\nabla^{g_Z}_y h,
\]
so the anchored gradient is obtained from an ordinary gradient by multiplying its normal component by $z^2$. All the phenomena described below come from this degeneracy. Trajectories are always those of the descending flow $\dot x=-V_h(x)$, and stable and unstable manifolds refer to it.

\begin{proposition}\label{prop:basic}
For every $b$-metric the following properties hold.
\begin{enumerate}[label=(\alph*)]
\item $V_h$ is smooth and tangent to $Z$, every component of $M\setminus Z$ and of $Z$ is invariant, and no trajectory crosses $Z$;
\item along $Z$, $V_h$ is the $g_Z$-gradient of $h_Z$;
\item the zeros of $V_h$ are the points of $\Crit(h)\cup\Crit(h_Z)$, independently of $g$;
\item $h$ decreases strictly along nonconstant trajectories; a trajectory in $M\setminus Z$ that tends to $Z$ has finite energy and infinite length with respect to the metric on $M\setminus Z$.
\end{enumerate}
\end{proposition}

\emph{Proof.} The matrix for $G_b$ gives (a)--(c). Along the descending flow, $\dot h=-|\bd h|_g^2$, so the energy on any time interval is the drop in $h$, bounded by $\max h-\min h$. On a tubular neighborhood, $d\log\zeta$ has bounded $b$-norm. Since $\log\zeta\to-\infty$ at $Z$, any curve tending to $Z$ has infinite length. \qed

The zeros of $V_h$ are the zeros of $\bd h$, the \emph{$b$-critical points} of $h$. At a critical point $r$ of $h_Z$ that is not a critical point of $h$, every ordinary gradient of $h$ has a nonzero component transverse to $Z$; the anchored cometric annihilates the conormal covector $dh_r$. So $V_h$ is not the gradient of $h$ for any smooth metric, whenever such a point exists.

\begin{definition}
A smooth function $h$ is \emph{$b$-Morse} if $h$ is Morse on $M$ and $h_Z$ is Morse on $Z$. It is \emph{generic $b$-Morse} if moreover $\Crit(h)\cap Z=\emptyset$. We write $\lambda_p$ for the Morse index of $p\in\Crit(h)$, and $j_r$ for the index of $r\in\Crit(h_Z)$ as a critical point of $h_Z$, the \emph{tangential index}.
\end{definition}

By jet transversality, generic $b$-Morse functions form an open dense subset of $C^\infty(M)$. We assume that $h$ is generic $b$-Morse unless stated otherwise.

\subsection{Semistable zeros}
At a critical point $p$ of $h$ the linearization of $V_h$ is $G_b(p)\Hess_ph$, and $p$ is a hyperbolic zero of index $\lambda_p$ as usual. The new zeros are of a different nature.

\begin{theorem}\label{thm:classification}
Let $g$ be any $b$-metric and $r\in\Crit(h_Z)$. Then $DV_h(r)$ has a simple eigenvalue $0$ with an eigendirection transverse to $Z$, and its other eigenvalues are those of $g_Z^{-1}\Hess_r h_Z$. On any local center manifold, written in adapted coordinates as a graph over $z$, the ascending normal dynamics is
\[
 \dot z=\kappa_r z^2+O(z^3),\qquad \kappa_r=\frac{\partial_zh(r)}{|E|_g^2(r)}\neq0.
\]
\end{theorem}

\emph{Proof.} The tangential block is the linearization of the gradient of $h_Z$, by Proposition~\ref{prop:basic}(b). The normal component $z^2g^{00}\partial_z h+z\sum_i g^{0i}\partial_{y_i}h$ has zero first derivative at $r$. The linearization is therefore block triangular, with a zero normal block and an invertible tangential block. Its kernel is a line transverse to $Z$. For the normal direction, write a center manifold as $\gamma(z)=(z,y_c(z))$ and the ascending field on it as $\varphi(z)\gamma'(z)$. Pairing the $b$-gradient with $z\partial_z$ gives the exact identity
\begin{equation}\label{eq:centre-identity}
 \varphi(z)=\frac{z^2\,\partial_zh(\gamma(z))}{g_{00}(\gamma(z))+z\sum_ig_{0i}(\gamma(z))\,y_c'^{\,i}(z)},
\end{equation}
first for $z\ne0$ and then by continuity at $z=0$. The denominator tends to $|E|_g^2(r)$, and $\partial_zh(r)\neq0$ because $r$ is not a critical point of $h$. \qed

\begin{figure}[ht]
\centering
\begin{tikzpicture}[x=1cm,y=1cm,>=stealth,font=\small]
\foreach \yy/\lab in {0/{Cometric ($\varepsilon>0$)},1.05/{Logarithmic ($k>0$)},2.10/{Smooth ($k=0$)}}{
 \node[anchor=east] at (-2.05,\yy) {\lab};
 \draw[gray] (-1.9,\yy)--(2,\yy) node[right] {$z$};
}
\draw[->,thick] (-.45,2.1)--(-1.35,2.1); \draw[->,thick] (1.45,2.1)--(.45,2.1);
\fill (0,2.1) circle (2pt); \node[above] at (0,2.1) {$0$};
\draw[->,thick] (-1.2,1.05)--(-1.7,1.05); \draw[->,thick] (-.78,1.05)--(-.23,1.05); \draw[->,thick] (1.45,1.05)--(.45,1.05);
\filldraw[fill=white] (-1,1.05) circle (2pt); \fill (0,1.05) circle (2pt);
\node[above] at (-1,1.05) {$-k$}; \node[above] at (0,1.05) {$0$};
\draw[->,thick] (1.4,0)--(.55,0); \draw[->,thick] (.35,0)--(-.35,0); \draw[->,thick] (-.55,0)--(-1.4,0);
\draw[dashed,gray] (0,-.3)--(0,.3); \node[below] at (0,-.3) {$Z$};
\begin{scope}[shift={(.0,-2.95)}]
 \draw[gray!45,->] (-1.65,0)--(2.15,0) node[right,text=black] {$k$};
 \draw[gray!65,->] (0,-1.3)--(0,1.35) node[above,text=black] {$z$};
 \draw[very thick,dash pattern=on 4pt off 3pt] (-1.25,0)--(0,0);
 \draw[thick] (0,0)--(1.25,0);
 \node[above] at (0.9,0) {$z=0$};
 \draw[thick] (-1.1,1.1)--(0,0);
 \draw[thick,dashed] (0,0)--(1.1,-1.1) node[right] {$z=-k$};
 \fill (0,0) circle (1.6pt);
 \node[anchor=east,align=right] at (-2.05,0) {Logarithmic\\bifurcation};
\end{scope}
\end{tikzpicture}
\caption{Normal phase lines of the descending dynamics at a semistable zero, in the product model $h=h(r)+z+\dots$ with $z>0$ on the positive side. Top: for a $b$-metric, $\dot z=-z^2$, so the zero attracts on its positive side and repels on its negative side. Middle: the logarithmic perturbation $h+k\log|z|$ gives $\dot z=-z(z+k)$, with a normally attracting zero on $Z$ and a repelling one at $z=-k$ (Section~\ref{ss:log}). Bottom line: the cometric regularization gives $\dot z=-(z^2+\varepsilon)$, with no normal zero at all (Section~\ref{ss:cometric}). Lower panel: the branches $z=0$ and $z=-k$ exchange stability at $k=0$ (solid: attracting, dashed: repelling), a transcritical bifurcation.}\label{fig:phase-lines}
\end{figure}
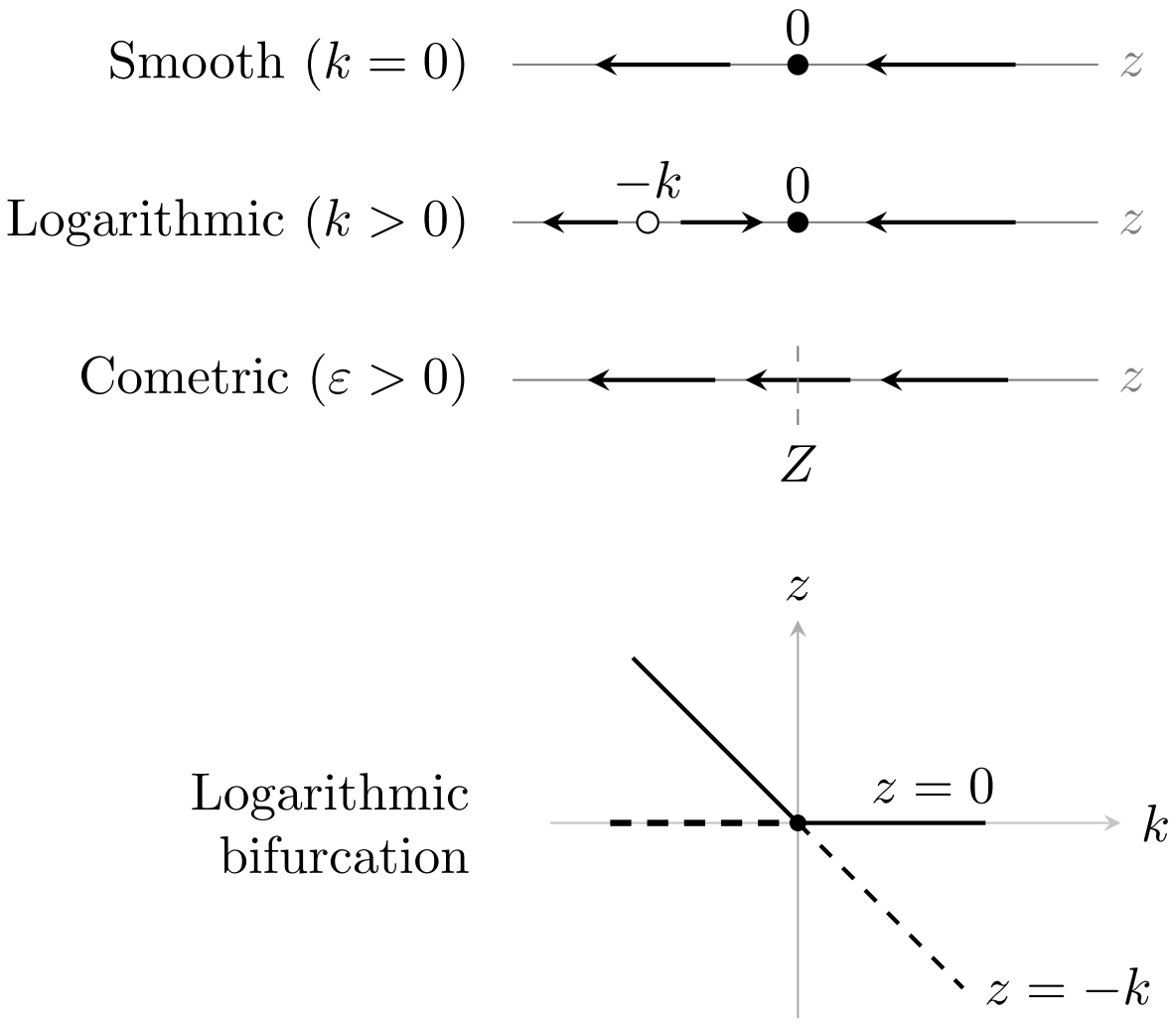

\medskip
Thus $r$ is a zero of \emph{saddle-node type}: in the normal direction the descending flow behaves like $\dot z=-\kappa_r z^2$, which attracts on one side and repels on the other (Figure~\ref{fig:phase-lines}, top line). We call these zeros \emph{semistable}.

\begin{definition}
Let $r\in\Crit(h_Z)$. The \emph{positive side} at $r$ is the local side of $Z$ into which $h$ increases, that is, $\operatorname{sgn}z=\operatorname{sgn}\partial_zh(r)$ in adapted coordinates. The other local side is the \emph{negative side}.
\end{definition}

Notice that the definition is local, so no coorientation of $Z$ is needed. If $Z$ is one-sided or does not separate $M$, the two local sides at $r$ may belong to the same component of $M\setminus Z$.

\begin{proposition}\label{prop:semistable}
Let $r\in\Crit(h_Z)$, of tangential index $j=j_r$, and let $g$ be any $b$-metric.
\begin{enumerate}[label=(\alph*)]
\item Every trajectory in $M\setminus Z$ that converges to $r$ in forward time enters from the positive side, and every one that converges to $r$ in backward time leaves into the negative side. The convergence is algebraic, $|z(\tau)|\sim(|\kappa_r||\tau|)^{-1}$.
\item The stable set is $W^s(r)=W^s_Z(r)\sqcup W^s_+(r)$, of dimension $n-j$, where $W^s_Z(r)$ is the stable manifold of $r$ for $h_Z$ and $W^s_+(r)$ consists of the trajectories entering from the positive side. Likewise $W^u(r)=W^u_Z(r)\sqcup W^u_-(r)$, of dimension $j+1$. In particular $\dim W^s(r)+\dim W^u(r)=n+1$.
\item In a sufficiently small neighborhood of $r$ the local stable set is the half $W^{cs}\cap\{z\ge0\}$ of a local center-stable manifold, and the local unstable set is the half $W^{cu}\cap\{z\le0\}$ of a local center-unstable manifold, where $z>0$ on the positive side. They are manifolds with boundary, of any prescribed finite differentiability, with boundaries the local stable and unstable manifolds of $r$ in $Z$.
\end{enumerate}
\end{proposition}

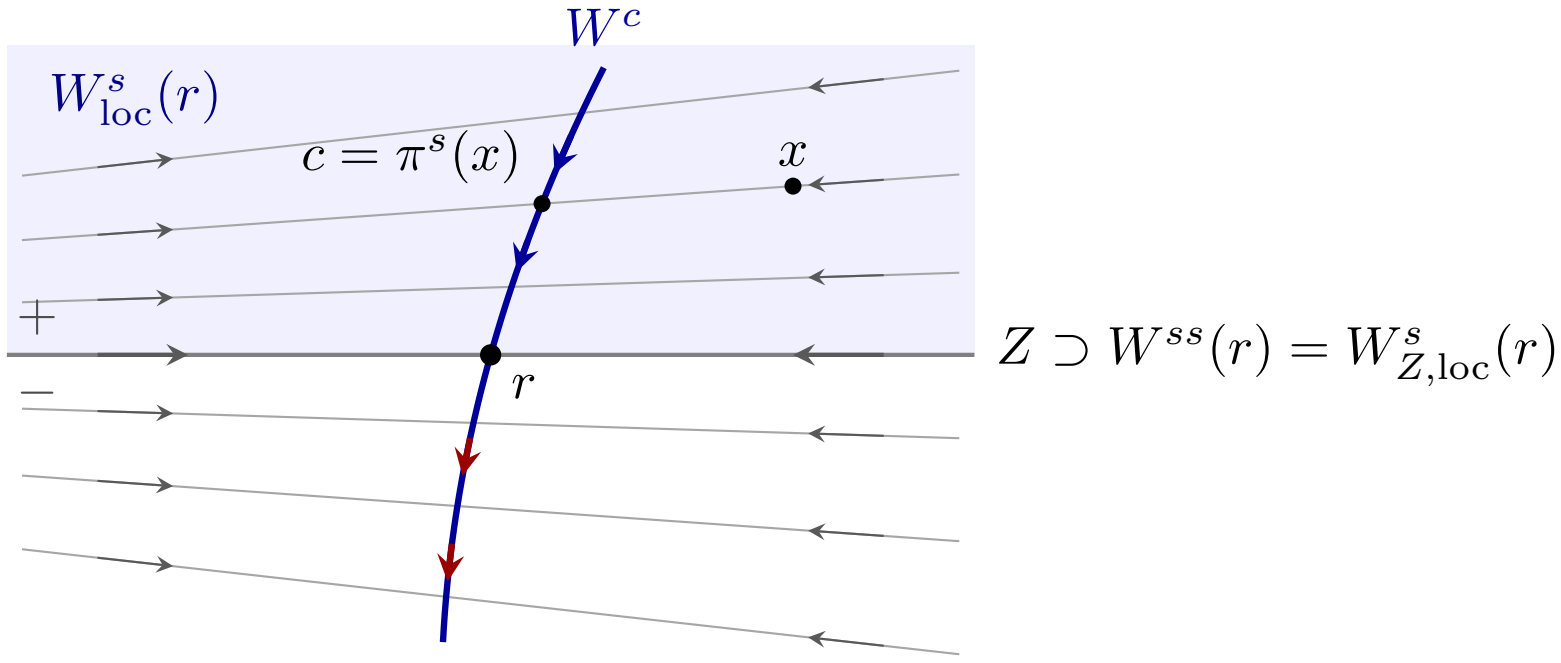
\begin{figure}[ht]
\centering
\begin{tikzpicture}[x=1cm,y=1cm,>=stealth,font=\small]
 \fill[blue!6] (-3.2,0) rectangle (3.2,2.05);
 \foreach \zz in {-1.6,-1.0,-0.45,0.45,1.0,1.6}{
   \pgfmathsetmacro{\xc}{0.28*\zz+0.06*\zz*\zz}
   \draw[gray!70] plot[domain=-3.1:3.1,samples=2] (\x,{\zz*(1+0.07*(\x-\xc))});
   \draw[->,gray!70!black] (-2.6,{\zz*(1+0.07*(-2.6-\xc))}) -- (-2.1,{\zz*(1+0.07*(-2.1-\xc))});
   \draw[->,gray!70!black] (2.6,{\zz*(1+0.07*(2.6-\xc))}) -- (2.1,{\zz*(1+0.07*(2.1-\xc))});
 }
 \draw[thick,gray] (-3.2,0)--(3.2,0) node[right,black,align=left] {$Z\supset W^{ss}(r)=W^s_{Z,\rm loc}(r)$};
 \draw[->,thick,gray!70!black] (-2.6,0)--(-2.0,0);
 \draw[->,thick,gray!70!black] (2.6,0)--(2.0,0);
 \draw[very thick,blue!60!black] plot[domain=-1.9:1.9,samples=40] ({0.28*\x+0.06*\x*\x},\x) node[above] {$W^c$};
 \draw[->,very thick,blue!60!black] ({0.28*1.45+0.06*1.45*1.45},1.45) -- ({0.28*1.2+0.06*1.2*1.2},1.2);
 \draw[->,very thick,blue!60!black] ({0.28*0.75+0.06*0.75*0.75},0.75) -- ({0.28*0.55+0.06*0.55*0.55},0.55);
 \draw[->,very thick,red!60!black] ({-0.28*0.55+0.06*0.55*0.55},-0.55) -- ({-0.28*0.8+0.06*0.8*0.8},-0.8);
 \draw[->,very thick,red!60!black] ({-0.28*1.25+0.06*1.25*1.25},-1.25) -- ({-0.28*1.5+0.06*1.5*1.5},-1.5);
 \fill (0,0) circle (2pt) node[below right] {$r$};
 \pgfmathsetmacro{\xcc}{0.28*1.0+0.06*1.0}
 \fill ({\xcc},1.0) circle (1.6pt) node[above left] {$c=\pi^s(x)$};
 \fill (2.0,{1.0*(1+0.07*(2.0-\xcc))}) circle (1.6pt) node[above] {$x$};
 \node[blue!50!black] at (-2.35,1.7) {$W^s_{\rm loc}(r)$};
 \node[gray!60!black] at (-3.0,0.25) {$+$};
 \node[gray!60!black] at (-3.0,-0.25) {$-$};
\end{tikzpicture}
\caption{The local stable set at a semistable zero, for $n=2$ and $j_r=0$, so that $W^{cs}$ is a full neighborhood of $r$. The thin curves are strong stable fibers, which contract onto the center curve $W^c$ (thick). Along $W^c$ the descending flow moves toward $r$ on the positive side and away from $r$ on the negative side. A point $x$ tracks its base point $c=\pi^s(x)$ exponentially, while $c$ moves only algebraically. Hence $x$ converges to $r$ if and only if $z(x)\ge0$, and the local stable set is the shaded half. The center curve is tilted, as can occur for a nonproduct $b$-metric.}\label{fig:half-manifold}
\end{figure}

\emph{Proof.} Choose $z$ positive on the attracting side (Figure~\ref{fig:half-manifold}). By the center-stable manifold theorem with its strong stable fibration \cite{Ke67,Fe74,HPS,Va89}, each point $x$ of a local center-stable manifold tracks a point $c=\pi^s(x)$ of the center curve exponentially closely while the two orbits remain in the chart. On the center curve, by Theorem~\ref{thm:classification}, the orbit of $c$ approaches $r$ only like $1/\tau$ if $z(c)>0$, and leaves a neighborhood of $r$ if $z(c)<0$. The fiber over $r$ is precisely $W^s_{Z,\mathrm{loc}}(r)$, by the uniqueness of the strong stable manifold. This is also the local intersection of $W^{cs}$ with $Z$, since the two meet transversely and the dimensions agree. Thus $z(x)$ and $z(c)$ have the same sign after shrinking the chart. The scalar equation gives $|z(c(\tau))|\sim 1/(|\kappa_r|\tau)$ on the attracting side, and exponential tracking gives the same asymptotic for $x$. Reversing time gives the unstable half. Flowing these local halves out gives (a) and (b), since the respective strong fibers have dimensions $n-1-j$ and $j$. For any prescribed finite differentiability order, one may shrink the neighborhood in the center manifold theorem. For the counts below we use $C^1$ dependence of the traces in the sense of continuous variation in the $C^1$ topology. \qed

\begin{figure}[ht]
\centering
\begin{tikzpicture}[>=stealth,x=1cm,y=1cm,font=\small]
\begin{scope}
 \draw[thick,gray] (-2.1,0)--(2.1,0) node[right] {$Z$};
 \node[above left] at (-1.8,.85) {$z>0$}; \node[below left] at (-1.8,-.85) {$z<0$};
 \draw[blue!65!black,very thick,->] (0,1.15)--(0,.25);
 \draw[red!65!black,very thick,->] (0,-.25)--(0,-1.15);
 \draw[blue!65!black,->,thick] (-1.5,0)--(-.2,0); \draw[blue!65!black,->,thick] (1.5,0)--(.2,0);
 \fill (0,0) circle (2pt); \node[above right] at (0,0) {$r$};
 \node at (0,-1.6) {Tangential minimum ($j=0$)};
\end{scope}
\begin{scope}[shift={(5.5,0)}]
 \draw[thick,gray] (-2.1,0)--(2.1,0) node[right] {$Z$};
 \draw[blue!65!black,very thick,->] (0,1.15)--(0,.25);
 \draw[red!65!black,very thick,->] (0,-.25)--(0,-1.15);
 \draw[red!65!black,->,thick] (-.2,0)--(-1.5,0); \draw[red!65!black,->,thick] (.2,0)--(1.5,0);
 \fill (0,0) circle (2pt); \node[above right] at (0,0) {$r$};
 \node at (0,-1.6) {Tangential maximum ($j=1$)};
\end{scope}
\end{tikzpicture}
\caption{Semistable zeros on a surface, in descending time, with the positive side $z>0$ upward. Blue arrows indicate stable directions and red arrows unstable ones. For a tangential minimum the stable set is two-dimensional and the outgoing branch is one-dimensional; for a tangential maximum the dimensions are reversed.}\label{fig:semistable-surface}
\end{figure}
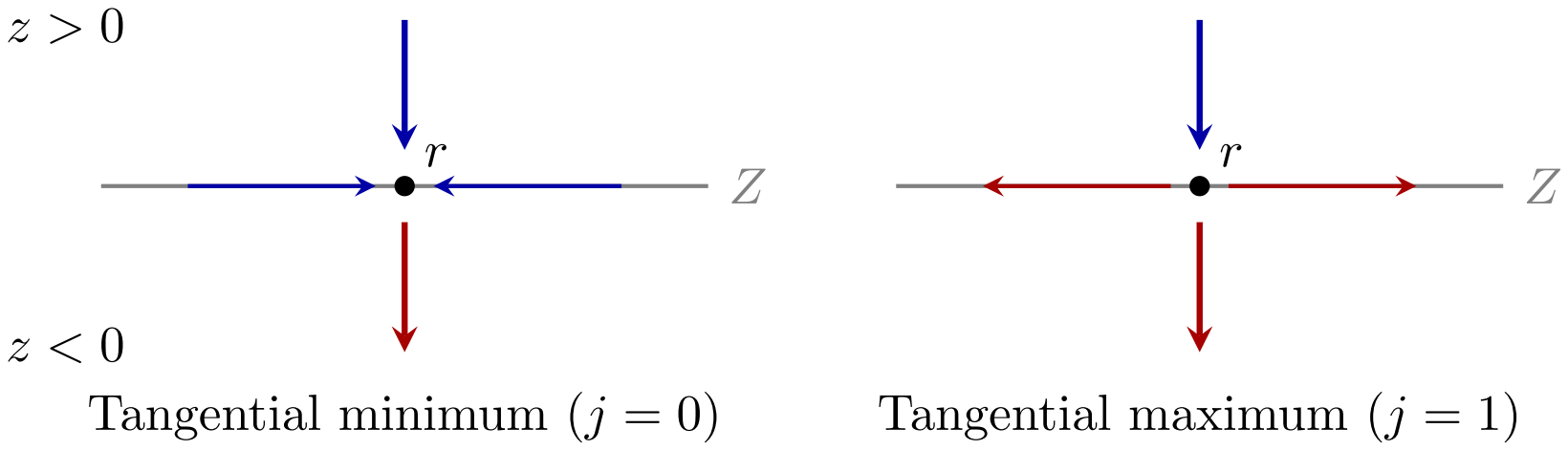

\medskip
Figure~\ref{fig:semistable-surface} shows the two kinds of semistable zeros on a surface.

\subsection{Dimension counts and transversality}\label{ss:dimensions}
Let $\Mod(x,y)$ denote the space of unparameterized nonconstant descending trajectories from a zero $x$ to a zero $y$. For $p,q\in\Crit(h)$ and $r,s\in\Crit(h_Z)$ we use the notation in the table below. When both endpoints are semistable we write $\Mod_{\rm off}(x,y)$ and $\Mod_Z(x,y)$ for the trajectories in $M\setminus Z$ and in $Z$. Transversality of the relevant stable and unstable manifolds, together with Proposition~\ref{prop:semistable}, gives the following dimensions:
\begin{center}
\renewcommand{\arraystretch}{1.15}
\begin{tabular}{@{}llp{8.85cm}@{}}
\toprule
space & dimension & sides\\
\midrule
$\Mod(p,q)$ & $\lambda_p-\lambda_q-1$ & \\
$\Mod(p,r)$ & $\lambda_p-j_r-1$ & enters $r$ from the positive side\\
$\Mod(r,q)$ & $j_r-\lambda_q$ & leaves $r$ into the negative side\\
$\Mod_{\rm off}(r,s)$ & $j_r-j_s$ & from the negative side of $r$ to the positive side of $s$\\
$\Mod_Z(r,s)$ & $j_r-j_s-1$ & inside $Z$\\
\bottomrule
\end{tabular}
\end{center}
The asymmetry between incoming and outgoing trajectories at a semistable zero, visible in the second and third rows, explains why counting single trajectories in consecutive $b$-degrees misses the incoming ones.

\begin{definition}
$V_h$ is \emph{stratified Morse--Smale} if, for every pair of zeros $x,y$, the parts of $W^u(x)$ and $W^s(y)$ in $M\setminus Z$ intersect transversally there, and, for zeros on $Z$, $W^u_Z(x)$ and $W^s_Z(y)$ intersect transversally in $Z$.
\end{definition}

The second condition cannot be replaced by transversality in $M$, since both manifolds lie in $Z$. For a fixed generic $b$-Morse function $h$, the $b$-metrics for which $V_h$ is stratified Morse--Smale form a residual set.

To see this, first vary the metric induced on $Z$. Any variation there extends to a variation of the tangential block of a $b$-metric using a tubular neighborhood and a cutoff. The usual Morse--Smale theorem gives transversality on $Z$. For a connecting orbit off $Z$, choose a short flow box disjoint from $Z$ and the endpoint neighborhoods. At a point in the box, $dh\ne0$, so $A\mapsto A\,dh$ maps symmetric cometric variations onto the tangent space. Variations supported in the box therefore move the intersection with a transverse section in every direction while fixing the local endpoint data. Applying parametric transversality to the transported traces, then taking a countable exhaustion by compact pieces and bounded flight times, gives the residual set off $Z$. These perturbations leave the metric on $Z$ unchanged.

\begin{example}\label{ex:circle-basic}
Let $M=S^1$, $Z=\{\pm\pi/2\}$, $h=\cos\theta$ and $g=d\theta^2/\cos^2\theta$. Then $V_h=-\cos^2\theta\sin\theta\,\partial_\theta$. The critical points of $h$ are $0$ (index one) and $\pi$ (index zero), and $V_h$ has two more zeros at $\pm\pi/2$; near them, with $z=\cos\theta$, one has $h=z$ and $V_h=z^2(1-z^2)\partial_z$. The positive side at each of them is the side of $0$. Each of the two smooth gradient lines from $0$ to $\pi$ crosses one point of $Z$. For the $b$-metric it is replaced by a pair of trajectories $0\to\pm\pi/2$ and $\pm\pi/2\to\pi$.
\end{example}

\section{Sublevel sets and the residue rule}\label{sec:residue}
We first determine the grading of the complex. As in classical Morse theory, the answer comes from the way the cohomology of sublevel sets changes when a critical value is crossed.

A value $a$ is \emph{$b$-regular} if the level $h^{-1}(a)$ contains no $b$-critical point, that is, if $a$ is a regular value of both $h$ and $h_Z$. Then $M_a=h^{-1}((-\infty,a])$ is a compact manifold with boundary, $Z_a=Z\cap M_a$ is a hypersurface transverse to $\partial M_a$, and for a second $b$-regular value $b>a$ we define $\bH^\bullet(M_b,M_a)$ using the kernel of restriction from $b$-forms on $(M_b,Z_b)$ to those on $(M_a,Z_a)$.

\begin{theorem}[Residue rule]\label{thm:residue}
Let $h$ be $b$-Morse, allowing $\Crit(h)\cap Z\ne\varnothing$, let $a<b$ be $b$-regular values, and suppose that $h^{-1}([a,b])$ contains exactly one $b$-critical point $p$. Then $\bH^\bullet(M_b,M_a)$ is $\R$ placed in degree
\begin{enumerate}[label=(\roman*)]
\item $\lambda_p$, if $p\in\Crit(h)\setminus Z$;
\item $j_p+1$, if $p\in\Crit(h_Z)\setminus\Crit(h)$;
\end{enumerate}
and it is the sum of $\R$ in degree $\lambda_p$ and $\R$ in degree $j_p+1$ if $p\in\Crit(h)\cap Z$.
\end{theorem}

\emph{Proof.} The residue sequence of Theorem~\ref{thm:MM} has a relative version for sublevel pairs, $0\to\Omega^\bullet(M_b,M_a)\to\bOm^\bullet(M_b,M_a)\to\Omega^{\bullet-1}(Z_b,Z_a)\to0$. For surjectivity, choose a tubular projection onto $Z$ that preserves $h$ near the two regular levels. Such a projection is obtained there by taking the normal direction to $Z$ inside the level sets of $h$, since $h_Z$ is regular there. Extend the tubular data away from these collars and shrink the tube so that it respects both sublevels. The cutoff lift of Theorem~\ref{thm:MM} then preserves relative forms. Classical Morse theory computes the outer terms. Alternatively, the only possible nonzero connecting map would require a common critical point with $\lambda_p=j_p+2$, which never happens, since $j_p\le\lambda_p\le j_p+1$ at a critical point of $h$ on $Z$. \qed

\medskip
For generic $h$, an isolated critical value of $h_Z$ containing just one $b$-critical point $r$ contributes a generator of degree $j_r+1$. As the level crosses $h(r)$, $M_a$ retains its diffeomorphism type while $Z_a$ acquires a handle. The residue detects this change in the pair. The shift by one also has an algebraic reason. At a zero of $\bd h$ the second derivative defines a symmetric form on $\bT_rM$ that vanishes on the isotropy line $\R E$: the isotropy direction carries no Hessian data, and the residue sequence moves the tangential index up by one. Accordingly, we define the \emph{$b$-degree} of $r\in\Crit(h_Z)$ as $\degb(r)=j_r+1$, and we write $m^b_k(h)$ for the number of critical points of $h$ of index $k$ plus the number of critical points of $h_Z$ of $b$-degree $k$.

\begin{corollary}[$b$-Morse inequalities]
Let $P_b(t)=\sum_k\dim\bH^k(M)\,t^k$ and $M^b_h(t)=\sum_km^b_k(h)\,t^k$. Then $M^b_h(t)-P_b(t)=(1+t)R(t)$ for a polynomial $R$ with nonnegative integer coefficients. In particular $m^b_k(h)\ge\dim\bH^k(M)$ and $\sum_k(-1)^km^b_k(h)=\chi(M)-\chi(Z)$.
\end{corollary}

This is a formal consequence of the strong Morse inequalities for $h$ on $M$ and for $h_Z$ on $Z$ and of Theorem~\ref{thm:MM}. The geometric content of Theorem~\ref{thm:residue} is the local appearance of the shifted generator, whose differential we now seek to recover from the flow.

\begin{example}\label{ex:sphere-degrees}
Let $M=S^2$, $Z$ the equator $\{x_3=0\}$, and $h=x_3+\eta x_1$ with $0<\eta\ll1$. The critical points of $h$ are a minimum $S$ and a maximum $N$ near the poles, of degrees $0$ and $2$. On the equator, $h_Z=\eta x_1$ has a minimum $r_0=(-1,0,0)$ and a maximum $r_1=(1,0,0)$, of $b$-degrees $1$ and $2$. So $m^b(h)=(1,1,2)=\dim\bH^\bullet(S^2)$, and $h$ is $b$-perfect.
\end{example}

\section{Transits and the transit complex}\label{sec:transits}
In this section we first show why counting trajectories of $V_h$ in the usual way does not give a complex computing $\bH^\bullet(M)$. Then we define transits and the transit complex, state the main theorem, and explain how compactness and an index count restrict the possible limits in both regularizations. Throughout, $h$ is generic $b$-Morse and $V_h$ is stratified Morse--Smale.

\subsection{The naive count}\label{ss:naive}
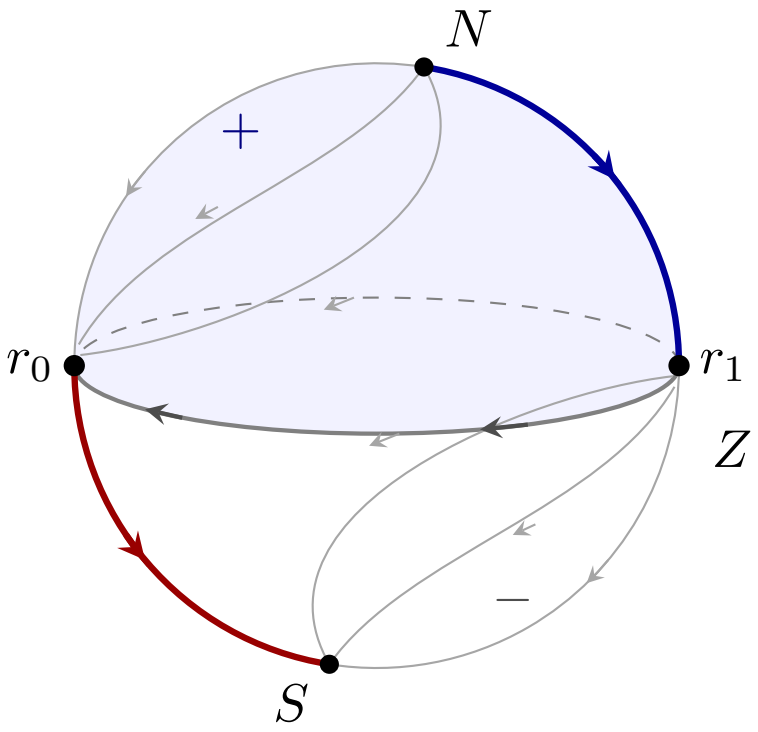
\begin{figure}[ht]
\centering
\begin{tikzpicture}[x=1cm,y=1cm,>=stealth,font=\small]
 \fill[blue!5] (2,0) arc (0:180:2cm) arc (180:360:2cm and 0.45cm);
 \draw[gray,dashed] (2,0) arc (0:180:2cm and 0.45cm);
 \draw[thick,gray] (-2,0) arc (180:360:2cm and 0.45cm);
 \draw[gray!70] (81:2) arc (81:180:2);
 \draw[gray!70] (0:2) arc (0:-99:2);
 \draw[very thick,blue!60!black] (81:2) arc (81:0:2);
 \draw[very thick,red!60!black] (180:2) arc (180:261:2);
 \draw[->,very thick,blue!60!black] (44:2) arc (44:38:2);
 \draw[->,very thick,red!60!black] (214:2) arc (214:220:2);
 \draw[->,gray!70] (140:2) arc (140:146:2);
 \draw[->,gray!70] (-40:2) arc (-40:-46:2);
 \draw[gray!70] (81:2) .. controls (-0.2,1.25) and (-1.5,0.95) .. (-1.97,0.14);
 \draw[->,gray!70] (-1.05,1.05) -- (-1.2,0.97);
 \draw[gray!70] (81:2) .. controls (0.9,0.95) and (-1.0,0.18) .. (-1.96,0.07);
 \draw[->,gray!70] (-0.15,0.45) -- (-0.35,0.37);
 \draw[gray!70] (1.97,-0.14) .. controls (1.5,-0.95) and (0.2,-1.25) .. (261:2);
 \draw[->,gray!70] (1.05,-1.05) -- (0.9,-1.12);
 \draw[gray!70] (1.96,-0.07) .. controls (1.0,-0.18) and (-0.9,-0.95) .. (261:2);
 \draw[->,gray!70] (0.15,-0.45) -- (-0.05,-0.53);
 \draw[->,thick,gray!60!black] (1,-0.39) -- (0.684,-0.423);
 \draw[->,thick,gray!60!black] (-1.286,-0.345) -- (-1.532,-0.289);
 \fill (81:2) circle (1.8pt) node[above right] {$N$};
 \fill (261:2) circle (1.8pt) node[below left] {$S$};
 \fill (-2,0) circle (2pt) node[left] {$r_0$};
 \fill (2,0) circle (2pt) node[right] {$r_1$};
 \node at (2.35,-0.55) {$Z$};
 \node[blue!50!black] at (-0.9,1.55) {$+$};
 \node[gray!60!black] at (0.9,-1.55) {$-$};
\end{tikzpicture}
\caption{The descending anchored flow of $h=x_3+\eta x_1$ for a reflection-symmetric $b$-metric on $S^2$, with $Z$ the equator, seen along the $x_2$-axis. The northern (positive) hemisphere is shaded. Every northern trajectory from $N$ ends at $r_0$, except the meridian arc into $r_1$ (blue), which is rigid. Every southern trajectory ending at $S$ starts at $r_1$, except the meridian arc from $r_0$ (red), which is rigid. On the equator the flow runs from $r_1$ to $r_0$. The naive count records the red arc, which lowers the $b$-degree, but not the blue one.}\label{fig:sphere}
\end{figure}

The natural first guess is the complex generated by the zeros of $V_h$ in their $b$-degrees, whose differential counts the rigid trajectories of $V_h$ between generators of consecutive degree. Let us test it on the sphere of Example~\ref{ex:sphere-degrees} (Figure~\ref{fig:sphere}). The northern hemisphere is the positive side of $Z$. The outgoing branch of $r_0$ off $Z$ is a single trajectory in the southern hemisphere, which ends at $S$; the incoming branch of $r_1$ off $Z$ is a single trajectory from $N$. Both are rigid. The generators are $S,r_0,r_1,N$ in degrees $0,1,2,2$. The trajectory $r_0\to S$ joins degrees $0$ and $1$ and is counted, so $\langle\delta S,r_0\rangle=\pm1$. The trajectory $N\to r_1$ joins two generators of degree $2$ and is not counted. The two equatorial trajectories from $r_1$ to $r_0$ have opposite signs and cancel. The cohomology of the resulting complex is $(0,0,2)$, which is $H^\bullet(S^2,Z)$, not $\bH^\bullet(S^2)=(1,1,2)$.

The dimension table of Section~\ref{sec:bmetrics} explains this failure. A rigid trajectory entering a semistable zero $r$ from its positive side has $\lambda_p=j_r+1=\degb(r)$, so it joins generators of equal $b$-degree and is never counted. A rigid trajectory leaving $r$ into its negative side has $\lambda_q=j_r=\degb(r)-1$, so it is counted. The naive count keeps the second half of a broken gradient line and loses the first. In the sphere example the outgoing trajectory contributes the same nonzero entry as the coupling $\iota^*$ in Proposition~\ref{prop:decoupled}. Whether the naive count always computes relative cohomology remains open.

\subsection{Transits}
\begin{definition}
Let $p,q\in\Crit(h)$ with $\lambda_q=\lambda_p-1$. A \emph{transit} from $p$ to $q$ is a finite chain
\[
 p\longrightarrow r_1\longrightarrow r_2\longrightarrow\cdots\longrightarrow r_m\longrightarrow q,\qquad m\ge1,
\]
whose edges are descending trajectories in $M\setminus Z$. At each intermediate vertex $r_l\in\Crit(h_Z)$ the incoming edge approaches $r_l$ from its positive side and the outgoing edge leaves on its negative side. We denote by $\Mod(p,r^+)$, $\Mod(s^-,q)$ and $\Mod(s^-,r^+)$ the spaces of trajectories in $M\setminus Z$ with the indicated incoming and outgoing sides.
\end{definition}

The dimensions of the factors in a transit sum to $\lambda_p-\lambda_q-1=0$. Since each nonempty factor has nonnegative dimension, every piece is rigid and every intermediate zero has $j_{r_l}=\lambda_q$. To count transits with signs we choose an orientation $o_p$ of the unstable space of each $p\in\Crit(h)$ and an orientation $o_r$ of the unstable space of each $r$ in $Z$. Let $e^+_r$ be the vector of the center direction with $dh_r(e^+_r)=1$; it points into the positive side. The outgoing half $W^u_-(r)$ is oriented by $(-e^+_r)\wedge o_r$, the incoming half $W^s_+(r)$ is cooriented by $o_r$, and we assign sign $+1$ when the descending flow direction followed by the target coorientation gives the source orientation, and sign $-1$ otherwise. We write $\#$ for signed counts. These signs use neither an orientation of $M$ nor a coorientation of $Z$. Reversing $o_r$ changes two factors of each product below, so the count does not depend on the choice of $o_r$.

\begin{definition}\label{def:transit-complex}
The \emph{transit complex} of $(h,g)$ is the graded vector space
\[
 C_b^j(h)=\R\langle p\in\Crit(h):\lambda_p=j\rangle\ \oplus\ \theta\,\R\langle r\in\Crit(h_Z):j_r=j-1\rangle
\]
with the operator $\delta_b=\delta_{\tr}\oplus(-\theta\,\partial_{h_Z})$, where $\partial_{h_Z}$ is the Morse cochain differential of $h_Z$ on $Z$ and, for $\lambda_p=\lambda_q+1$,
\begin{equation}\label{eq:transit}
 \langle\delta_{\tr}q,p\rangle=\#\Mod(p,q)+\sum_{m\ge1}\ \sum_{r_1,\dots,r_m}\#\Mod(p,r_1^+)\,\#\Mod(r_1^-,r_2^+)\cdots\#\Mod(r_m^-,q).
\end{equation}
\end{definition}

The formula has a convenient matrix form. Write $B=\R\langle\Crit(h)\rangle$ and $V=\R\langle\Crit(h_Z)\rangle$, and let $d_0\colon B\to B$ count direct trajectories, $D\colon B\to V$ the outgoing half-trajectories $s^-\to q$, $N\colon V\to V$ the trajectories $s^-\to r^+$ between semistable zeros, and $P\colon V\to B$ the incoming half-trajectories $p\to r^+$. Here $V$ is graded by $j_r$, so $D$ and $N$ have degree zero and $P$ has degree one. Then
\begin{equation}\label{eq:matrix}
 \delta_{\tr}=d_0+P(I-N)^{-1}D=d_0+\sum_{\ell\ge0}PN^\ell D.
\end{equation}
Since $h$ decreases along trajectories, $N$ is strictly triangular with respect to any ordering refining the order of the critical values of $h_Z$, hence nilpotent, and the sum is finite.

\begin{remark}[The decoupling convention]\label{rem:decoupling}
The definition of $\delta_b$ sets to zero every matrix entry between the \emph{bulk} generators $p$ and the \emph{residue} generators $\theta r$. In particular the rigid half-transits $r^-\to q$, which the naive count keeps, give no mixed entry. They still contribute to the bulk block when they occur as the final pieces of transits. This is a convention, made by analogy with the decoupled de Rham complex $C_0$ of Proposition~\ref{prop:decoupled}. It is justified a posteriori by Theorem~\ref{mthm:transit}. The bulk block, in contrast, is not a choice: it is determined by the two regularizations of Section~\ref{sec:regularisations}. So the generators, the bulk differential and the residue differential are all read off from the dynamics of $V_h$; what is imposed is the vanishing of the coupling.
\end{remark}

\begin{maintheorem}[Geometric transit complex]\label{mthm:transit}
Let $h$ be generic $b$-Morse and let $g$ be a $b$-metric for which $V_h$ is stratified Morse--Smale.
\begin{enumerate}[label=(\roman*)]
\item Each of the four kinds of rigid trajectories in $M\setminus Z$, $p\to q$, $p\to r^+$, $s^-\to q$ and $s^-\to r^+$, forms a finite set, and along every rigid transit the values $h_Z(r_l)$ strictly decrease. Hence \eqref{eq:transit} is a finite sum.
\item $\delta_b^2=0$ and
\[
 H^j(C_b(h),\delta_b)\cong H^j(M)\oplus H^{j-1}(Z)\cong\bH^j(M).
\]
\item For fixed $h$, the $b$-metrics for which $V_h$ is stratified Morse--Smale form a residual subset of the space of smooth $b$-metrics.
\end{enumerate}
No coorientability of $Z$ and no product structure near $Z$ are required.
\end{maintheorem}

\begin{figure}[ht]
\centering
\begin{tikzpicture}[font=\small,>=Stealth,
 box/.style={draw,rounded corners=3pt,fill=gray!6,align=flush center,inner sep=5pt}]
\node[box,text width=13.6cm,anchor=north] (F) at (0,0) {\textbf{Common foundations}\\[2pt]
   zeros and their half-manifolds (Section~\ref{sec:bmetrics})\\
 compactness by regular levels and an index count (Section~\ref{ss:compactness})};
\node[box,text width=6.5cm,anchor=north] (L) at (-3.5,-2.2) {\textbf{Logarithmic resolution}, Theorem~\ref{mthm:log}\\[3pt]
 $\dot z=-z(z+k)$\\[1pt]
 boundary zero and satellite\\
 unitriangular $A_k$, Schur complement\\[3pt]
 $d_{BB}-d_{BV}A_k^{-1}d_{SB}$};
\node[box,text width=6.5cm,anchor=north] (C) at (3.5,-2.2) {\textbf{Cometric regularization}, Theorem~\ref{mthm:cometric}\\[3pt]
 $\dot z=-(z^2+\varepsilon)$\\[1pt]
 the normal zero disappears\\
 no handle slides, local gluing, first jets\\[3pt]
 $\delta_{h,g_\varepsilon}$};
\node[box,text width=13.6cm,anchor=north,fill=blue!5] (T) at (0,-6.1) {\textbf{Geometric transit complex}, Theorem~\ref{mthm:transit}\\[3pt]
 $d_{BB}-d_{BV}A_k^{-1}d_{SB}=\delta_{\rm transit}=\delta_{h,g_\varepsilon}$\\[2pt]
 $\delta_b=\delta_{\rm transit}\oplus(-\theta\,\partial_{h_Z})$,\qquad $H^\bullet(C_b(h),\delta_b)\cong H^\bullet(M)\oplus H^{\bullet-1}(Z)\cong\bH^\bullet(M)$};
\draw[->,thick] (L.north |- F.south) -- (L.north);
\draw[->,thick] (C.north |- F.south) -- (C.north);
\draw[->,thick] (L.south) -- (L.south |- T.north);
\draw[->,thick] (C.south) -- (C.south |- T.north);
\end{tikzpicture}
\caption{The logical structure of the main results. The two regularizations are independent as constructions, but rest on the same foundations, and each identifies the geometric differential $\delta_{\tr}$.}\label{fig:architecture}
\end{figure}
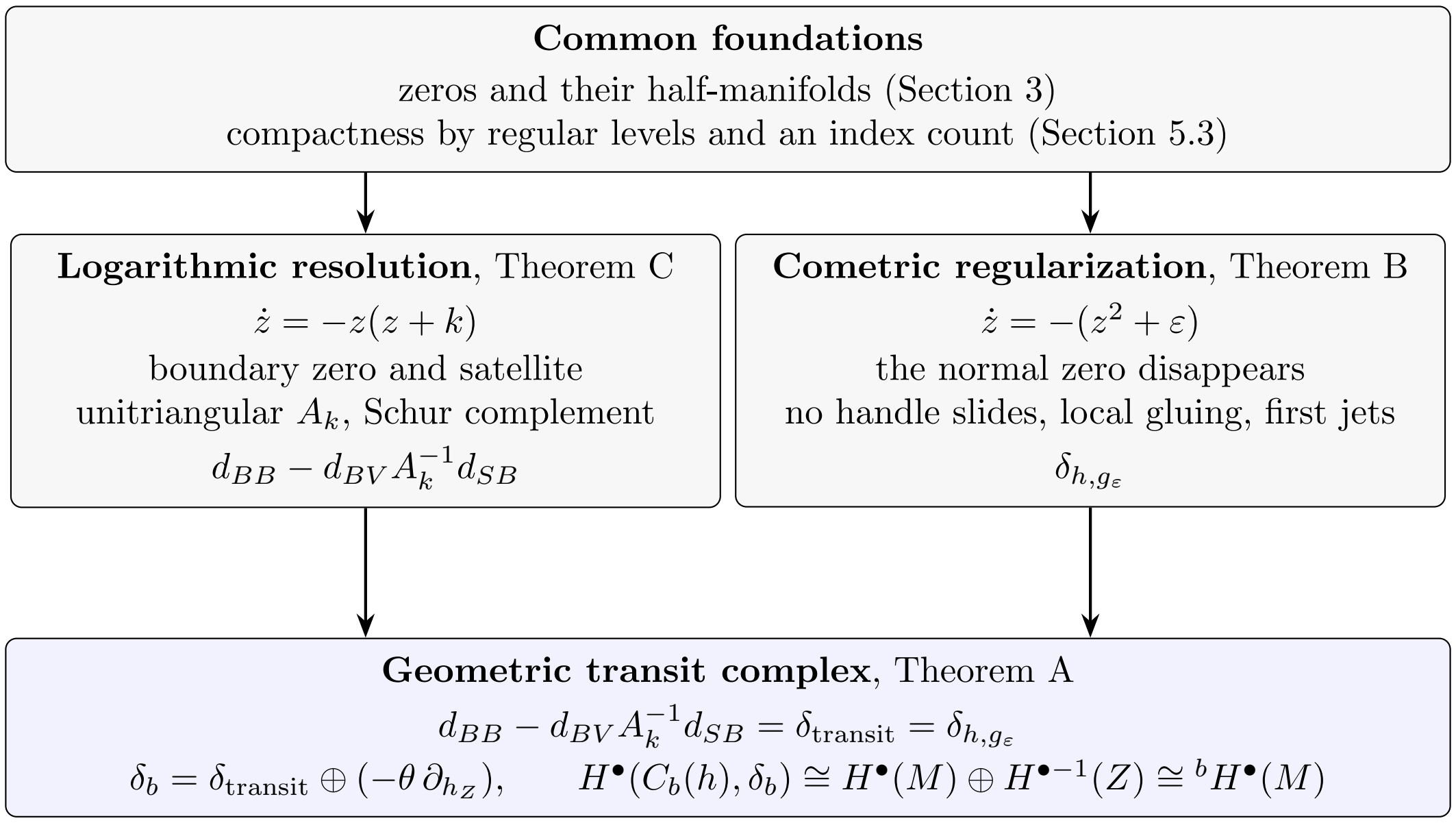

For part (i) see Proposition~\ref{prop:index-drop}, and for part (iii) see Section~\ref{ss:dimensions}. To prove (ii), we identify $\delta_{\tr}$ with a Morse differential in Section~\ref{sec:regularisations}. This avoids having to compactify one-dimensional spaces of transits. By the Morse cohomology theorem the bulk complex computes $H^\bullet(M)$, and the residue sector computes $H^{\bullet-1}(Z)$. Theorem~\ref{thm:MM} gives the claimed isomorphism (Figure~\ref{fig:architecture}).

\subsection{Compactness by regular levels and an index count}\label{ss:compactness}
Both arguments apply to the descending anchored flow and its two regularizations. See Appendix~\ref{app:compactness}.

\begin{lemma}[Compactness by regular levels]\label{lem:compactness}
Let $X_0$ be a smooth vector field on a compact manifold with finitely many zeros, and let $h$ be a smooth function with $X_0h<0$ away from them. Let $X_\nu\to X_0$ in $C^1$ and let $\gamma_\nu$ be complete orbits of $X_\nu$ with limiting zeros $x_\nu$ and $y_\nu$ at times $-\infty$ and $+\infty$, respectively, with $x_\nu\to x$ and $y_\nu\to y$, $x\neq y$. Then a subsequence of the closures of the $\gamma_\nu$ converges in the Hausdorff distance to a finite broken trajectory of $X_0$ from $x$ to $y$. Moreover, subarcs of $\gamma_\nu$ localize near the corresponding subarcs of the limit, in the correct order.
\end{lemma}

For any fixed $c$ outside the values of $h$ at the zeros of $X_0$, the field $X_\nu$ crosses $\{h=c\}$ only downward for all sufficiently large $\nu$. Choosing a finite set of such values with arbitrarily small spacing gives approximate monotonicity of $h$ along $\gamma_\nu$. Each level of the limit set is therefore connected. Traversing a small annulus around a nonzero point of the field costs a definite drop in $h$. Together with finiteness of the zero set this forces each level to be a single point, and the limit set is an arc broken at zeros of $X_0$. Notice that no hyperbolicity of the limit is needed, which is why the lemma applies to the semistable field $V_h$.

To determine which broken trajectories can occur, set $\iota(p)=\lambda_p$ for $p\in\Crit(h)$ and $\iota(r)=j_r$ for $r\in\Crit(h_Z)$. The \emph{index drop} along a piece from $x$ to $y$ is $\iota(x)-\iota(y)$. The dimension formulas in Section~\ref{ss:dimensions} give the following lower bounds.
\begin{center}
\renewcommand{\arraystretch}{1.15}
\begin{tabular}{lc}
\toprule
piece of a broken trajectory & minimal index drop\\
\midrule
critical point $\to$ critical point, or critical point $\to$ semistable zero & $1$\\
semistable zero $\to$ critical point, or $\to$ semistable zero through $M\setminus Z$ & $0$\\
semistable zero $\to$ semistable zero inside $Z$ & $1$\\
\bottomrule
\end{tabular}
\end{center}
For a broken trajectory from $p$ to $q$ with $\lambda_p=\lambda_q+1$, the total index drop is one. A simple index count shows that the first piece accounts for the entire drop. Its index drop is at least one, and all subsequent drops are nonnegative. Thus every subsequent piece preserves the index. This rules out intermediate critical points of $h$ and pieces contained in $Z$. At each intermediate semistable zero the trajectory arrives from the positive side and leaves on the negative side, as in a transit (Proposition~\ref{prop:index-drop}).

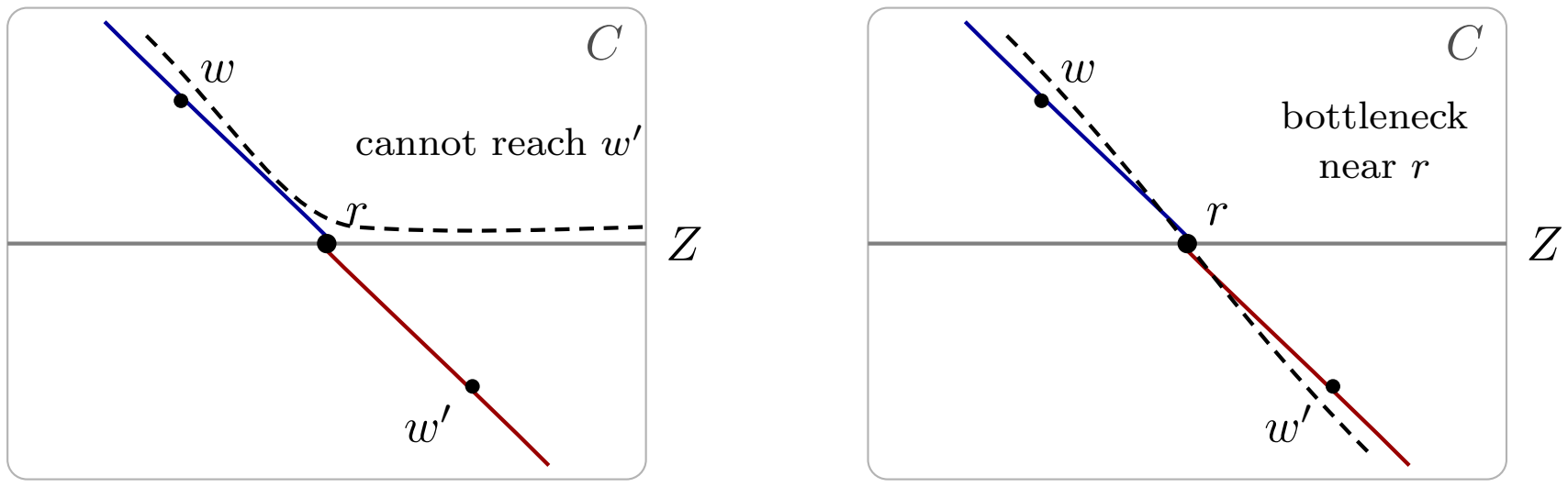
\begin{figure}[ht]
\centering
\begin{tikzpicture}[x=1cm,y=1cm,>=stealth,font=\small]
\foreach \xs/\lab in {0/{(a) $X_\nu$ tangent to $Z$},6.2/{(b) $X_\nu$ crossing $Z$ (cometric)}}{
\begin{scope}[xshift=\xs cm]
 \draw[gray!60,rounded corners] (-2.3,-1.7) rectangle (2.3,1.7);
 \node[gray!60!black] at (2.0,1.45) {$C$};
 \draw[thick,gray] (-2.3,0)--(2.3,0) node[right,black] {$Z$};
 \draw[thick,blue!60!black] (-1.6,1.6) .. controls (-1.0,1.0) and (-0.3,0.35) .. (0,0.05);
 \draw[thick,red!60!black] (0,-0.05) .. controls (0.3,-0.35) and (1.0,-1.0) .. (1.6,-1.6);
 \fill (0,0) circle (2pt) node[above right] {$r$};
 \fill (-1.05,1.03) circle (1.5pt) node[above right] {$w$};
 \fill (1.05,-1.03) circle (1.5pt) node[below left] {$w'$};
 \node at (0,-2.15) {\lab};
\end{scope}}
\draw[densely dashed,thick] (-1.3,1.5) .. controls (-0.6,0.8) and (-0.3,0.2) .. (0.2,0.12) .. controls (0.9,0.07) and (1.6,0.1) .. (2.3,0.12);
\node[align=center,font=\scriptsize] at (1.25,0.75) {cannot reach $w'$};
\begin{scope}[xshift=6.2cm]
\draw[densely dashed,thick] (-1.3,1.5) .. controls (-0.7,0.9) and (-0.2,0.25) .. (0,0) .. controls (0.2,-0.25) and (0.7,-0.9) .. (1.3,-1.5);
\node[align=center,font=\scriptsize] at (1.35,0.75) {bottleneck\\ near $r$};
\end{scope}
\end{tikzpicture}
\caption{A limit passing through a semistable zero $r$ from its positive to its negative side (solid). Approximating orbits (dashed) must run inside the chart $C$ from near $w$ to near $w'$. If the approximating fields are tangent to $Z$, this is impossible. The cometric fields cross $Z$, and their trajectories pass through a bottleneck near $r$; this is how transits arise as limits.}\label{fig:no-crossing}
\end{figure}

For fields tangent to $Z$, such as $-V_h$ itself or the logarithmic family of Section~\ref{ss:log}, this passage is impossible: by the localization part of Lemma~\ref{lem:compactness}, the approximating orbits would have to cross $Z$ inside a small chart (Figure~\ref{fig:no-crossing}). So for these fields the limit is a single trajectory, and this gives the finiteness in Theorem~\ref{mthm:transit}(i). For the cometric family, whose fields cross $Z$ near each semistable zero, transits do occur as limits, and this is precisely how they enter the differential.

\section[Two regularizations]{Two regularizations}\label{sec:regularisations}
Up to now the transit differential has been defined geometrically. The degeneracy of $V_h$ comes from the fact that the anchored cometric $G_b$ vanishes in the normal direction along $Z$. We can regularize the cometric while keeping $h$ fixed, or perturb the function while keeping the $b$-metric fixed. The first construction gives the transit differential by gluing, the second by algebraic cancellation.

\subsection[The cometric regularization]{The cometric regularization}\label{ss:cometric}
Choose a Riemannian metric $\bar g$ on $M$ and put
\[
 G_\varepsilon=G_b+\varepsilon\,\bar g^{-1},\qquad g_\varepsilon=G_\varepsilon^{-1},\qquad X_\varepsilon=-G_\varepsilon\,dh,\qquad\varepsilon>0.
\]
For $\varepsilon>0$, $g_\varepsilon$ is a Riemannian metric on $M$ and $X_\varepsilon$ is its descending gradient of $h$. Its zeros are exactly the critical points of $h$, and $X_\varepsilon\to-V_h$ smoothly as $\varepsilon\to0^+$. At every Morse--Smale parameter the Thom--Smale complex of $(h,g_\varepsilon)$ computes $H^\bullet(M)$. The question is what its differential has to do with $V_h$.

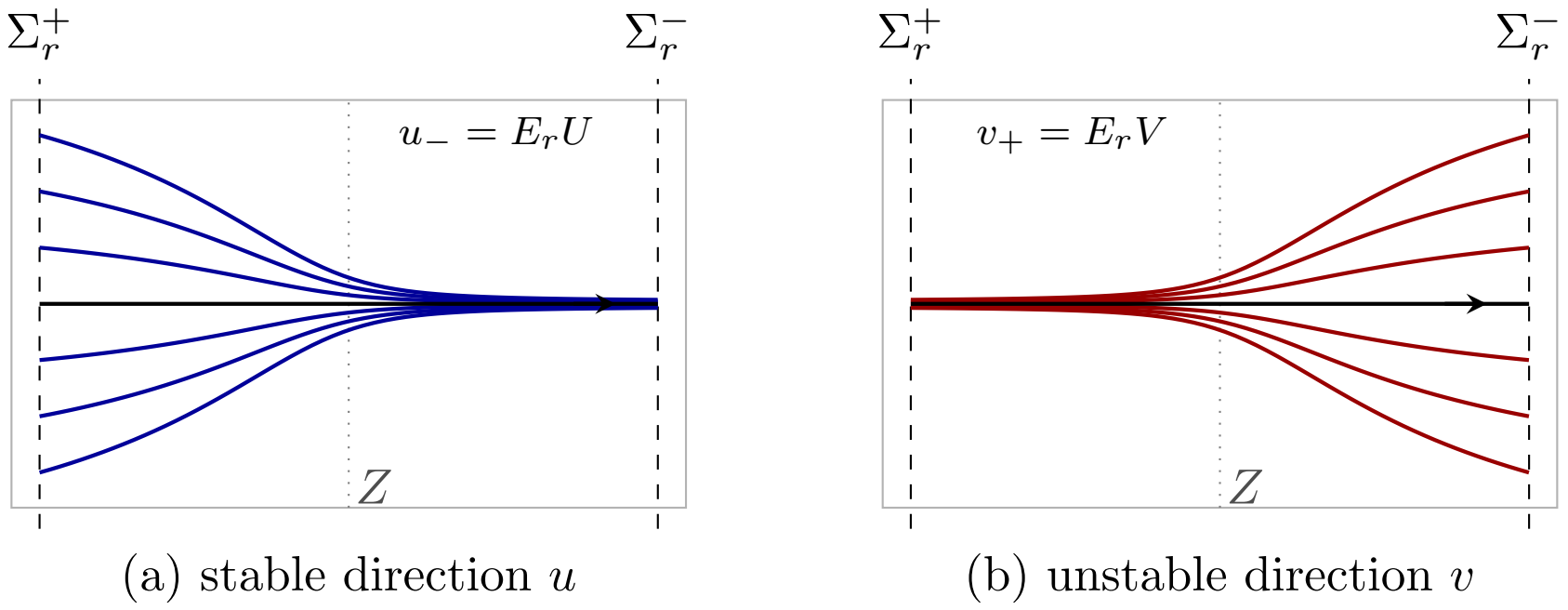
\begin{figure}[ht]
\centering
\begin{tikzpicture}[x=1cm,y=1cm,>=stealth,font=\small]
\pgfmathsetmacro{\sq}{0.387}
\pgfmathsetmacro{\Aa}{rad(atan(1/0.387))}
\begin{scope}
 \draw[gray!60] (-2.4,-1.45) rectangle (2.4,1.45);
 \draw[dashed] (-2.2,-1.6)--(-2.2,1.6) node[above] {$\Sigma_r^+$};
 \draw[dashed] (2.2,-1.6)--(2.2,1.6) node[above] {$\Sigma_r^-$};
 \draw[gray,dotted] (0,-1.45)--(0,1.45);
 \node[gray!60!black] at (0.18,-1.3) {$Z$};
 \foreach \uo in {-1.2,-0.8,-0.4,0.4,0.8,1.2}{
  \draw[thick,blue!60!black] plot[domain=1:-1,samples=60] ({-2.2*\x},{\uo*exp(-0.6*(\Aa-rad(atan(\x/\sq)))/\sq)});
 }
 \draw[thick,black] (-2.2,0)--(2.2,0);
 \draw[->,thick] (1.6,0)--(1.9,0);
 \node at (0,-1.95) {(a) stable direction $u$};
 \node[font=\scriptsize,fill=white,inner sep=1pt] at (1.05,1.2) {$u_-=E_rU$};
\end{scope}
\begin{scope}[xshift=6.2cm]
 \draw[gray!60] (-2.4,-1.45) rectangle (2.4,1.45);
 \draw[dashed] (-2.2,-1.6)--(-2.2,1.6) node[above] {$\Sigma_r^+$};
 \draw[dashed] (2.2,-1.6)--(2.2,1.6) node[above] {$\Sigma_r^-$};
 \draw[gray,dotted] (0,-1.45)--(0,1.45);
 \node[gray!60!black] at (0.18,-1.3) {$Z$};
 \foreach \vo in {-1.2,-0.8,-0.4,0.4,0.8,1.2}{
  \draw[thick,red!60!black] plot[domain=1:-1,samples=60] ({-2.2*\x},{\vo*exp(-0.6*(rad(atan(\x/\sq))+\Aa)/\sq)});
 }
 \draw[thick,black] (-2.2,0)--(2.2,0);
 \draw[->,thick] (1.6,0)--(1.9,0);
 \node at (0,-1.95) {(b) unstable direction $v$};
 \node[font=\scriptsize,fill=white,inner sep=1pt] at (-1.05,1.2) {$v_+=E_rV$};
\end{scope}
\end{tikzpicture}
\caption{Passage through the bottleneck near a semistable zero for the cometric flow $\dot z=-(z^2+\varepsilon)$, with $z$ decreasing from $\Sigma^+_r$ (left) to $\Sigma^-_r$ (right) and $Z$ at the dotted line. (a) In a stable tangential direction, every trajectory leaves exponentially close to the outgoing trace $u=0$. (b) In an unstable tangential direction, a trajectory crosses the box only if it enters exponentially close to the incoming trace $v=0$. As $\varepsilon\to0^+$ the factor $E_r$ vanishes to infinite order and the passage converges to the product of the two traces.}\label{fig:bottleneck}
\end{figure}

We begin with a special local model near a semistable zero. Assume there are coordinates $(z,u,v)$, $u\in\R^{n-1-j_r}$, $v\in\R^{j_r}$, in which $h=h(r)+z+|u|^2-|v|^2$, $g=(dz/z)^2+|du|^2+|dv|^2$ and $\bar g=dz^2+|du|^2+|dv|^2$. Then
\[
 \dot z=-(z^2+\varepsilon),\qquad \dot u=-2(1+\varepsilon)u,\qquad \dot v=2(1+\varepsilon)v.
\]
The normal equation has no zero. For a trajectory that stays in the box throughout the passage, the time needed to go from $z=b$ to $z=-b$ is
\[
 T(\varepsilon)=\frac{2}{\sqrt\varepsilon}\arctan\frac{b}{\sqrt\varepsilon}\sim\frac{\pi}{\sqrt\varepsilon}.
\]
The stable coordinates are multiplied by $E(\varepsilon)$ and the unstable coordinates by $E(\varepsilon)^{-1}$, where $E(\varepsilon)=\exp(-2(1+\varepsilon)T(\varepsilon))$. By the explicit formula for $T(\varepsilon)$, $E$ extends smoothly by zero to $\varepsilon\le0$, with all its derivatives vanishing at $0$. On the sections $\Sigma^\pm=\{z=\pm b\}$ the passage is best written in mixed endpoint coordinates,
\begin{equation}\label{eq:passage}
 (u_+,v_+)=(U,\,E\,V),\qquad (u_-,v_-)=(E\,U,\,V),
\end{equation}
with $U,V$ in small balls. As $\varepsilon\to0^+$ this relation converges smoothly to $\{v_+=0,\ u_-=0\}$, which is the product of the incoming trace $\{v=0\}$ and the outgoing trace $\{u=0\}$ of $V_h$, that is, a transit (Figure~\ref{fig:bottleneck}). When $j_r>0$, the domain of the local passage map shrinks in the incoming unstable coordinates. The mixed coordinates give its graph a fixed parameter domain.

\begin{maintheorem}[Local constancy and cometric regularization]\label{mthm:cometric}
Let $h$ be generic $b$-Morse and let $V_h$ be stratified Morse--Smale. There is a $C^1$-neighborhood $\mathcal U$ of $-V_h$ in the space of vector fields on $M$ such that, for every smooth positive definite cometric $G$ with $X=-G\,dh\in\mathcal U$ Morse--Smale, the Thom--Smale differential of $X$ on $\R\langle\Crit(h)\rangle$ equals $\delta_{\tr}$, with orientations continued from those of $-V_h$. Two consequences will be useful.
\begin{enumerate}[label=(\roman*)]
\item for every Riemannian metric $\bar g$ there is $\varepsilon_0>0$ such that the Morse differential of $(h,g_\varepsilon)$ equals $\delta_{\tr}$ at every Morse--Smale parameter $0<\varepsilon<\varepsilon_0$, and for a residual set of auxiliary metrics $\bar g$ every member of a prescribed sequence $\varepsilon_m\to0^+$ is a Morse--Smale parameter;
\item if $g$ and $\bar g$ have the local product form above near each semistable zero, then for all small $\varepsilon>0$ the $g_\varepsilon$-trajectories between critical points of consecutive index are in one-to-one correspondence with the direct trajectories and rigid transits of $V_h$, with matching signs.
\end{enumerate}
\end{maintheorem}

The descending anchored field belongs to the $C^1$ closure of the Riemannian descending gradients of $h$. All sufficiently close Morse--Smale gradients have the same differential. Since $g_\varepsilon$ is a genuine Riemannian metric, Theorem~\ref{mthm:cometric} proves that $\delta_{\tr}^2=0$ and that the bulk complex computes $H^\bullet(M)$.

\emph{Proof.} We proceed in three steps.

\emph{Step 1. Gluing for local product data.} A transit $p\to r_1\to\dots\to r_m\to q$, with $j=\lambda_q$, is glued as follows. Between the boxes around the $r_l$ the flow is a finite-time flow, which depends smoothly on $\varepsilon$ up to $\varepsilon=0$. Using \eqref{eq:passage} in each box, with coordinates $x\in\R^j$ on the incoming trace of $W^u(p)$ and the $m$ outgoing coordinates $V_l\in\R^j$ as unknowns, the condition that a trajectory of $X_\varepsilon$ follows the transit becomes a system of $j(m+1)$ equations in $j(m+1)$ unknowns. More explicitly, write $(U_l,b_l)$ for the incoming coordinates supplied by the preceding finite-time flow. For $l=1$ the input is $x$, and for $l>1$ it is $(E_{l-1}U_{l-1},V_{l-1})$. Eliminate the $U_l$ recursively. The first $m$ equations are $b_l-E_lV_l=0$. The last equation imposes membership of the final image in the stable trace of $q$, of codimension $j$. At $\varepsilon=0$, after extending the flat factors $E_l$ by zero, the system decouples into the transversality equations of the individual pieces, so its derivative is invertible, and the implicit function theorem gives exactly one glued trajectory for every small $\varepsilon>0$.

The sign of the glued trajectory is the product of the signs of the pieces, as can be seen by eliminating the $V_l$ for $\varepsilon>0$. Moving the $x$-columns to the end contributes $(-1)^{mj^2}$. The first $m$ rows in block notation then have lower triangular $V$-derivative with diagonal blocks $-E_l I_j$, of total sign $(-1)^{mj}$. These signs multiply to $+1$, and the remaining determinant is the oriented intersection at the final section. Direct trajectories persist by transversality on an ordinary transverse section. Conversely, Lemma~\ref{lem:compactness} and the index count in Proposition~\ref{prop:index-drop} show that every trajectory of $X_\varepsilon$ between critical points of consecutive index is close to a direct trajectory or to a transit, and ordered localization places its successive crossings in the sections used above. Thus the local solutions exhaust the count.

\emph{Step 2. Excluding handle slides near $-V_h$.} Suppose that gradients of $h$ converging to $-V_h$ had nonconstant trajectories from $p$ to $q$ with $\lambda_p\le\lambda_q$. By Lemma~\ref{lem:compactness}, a subsequence would converge to a broken trajectory. The index drops by at least one along the first piece and never increases thereafter, contradicting $\lambda_p\le\lambda_q$. Thus gradients of $h$ in some $C^1$-ball $\mathcal U$ about $-V_h$ have no connections of nondecreasing index. Join two positive cometrics by linear interpolation. The associated fields remain in the ball by convexity. Perturb this path generically, fixing its Morse--Smale endpoints and staying in the ball. Parametric transversality gives oriented one-manifolds for index difference one. A broken limit would require two strict index drops, so compactness leaves only the endpoint moduli spaces as boundary. Their signed counts agree.

\emph{Step 3. Matching the first jets.} We allow constant positive diagonal coefficients in the tangential cometric of the model in Step~1. Each tangential coordinate then has its own positive exponential factor, flat at $\varepsilon=0$. Neither the implicit function argument nor the determinant sign changes. What has to be matched is not the metric but the first jet of the anchored field at each $r$, and this can be done by interpolating cometrics in balls of radius $\delta$ at a cost $O(\delta)$ in the $C^1$ topology of vector fields. Choose Morse coordinates on $Z$ that diagonalize the tangential cometric at $r$. Extend them by flowing along a transverse vector field $Y$ with $dh(Y)=1$ and $Y(r)=e_r^+$, taking the flow time as $z$. Then $h=h(r)+z+|u|^2-|v|^2$, and the $z$-column of $DV_h(r)$ vanishes. The constant product cometric with the same tangential block therefore gives the same first jet. The two anchored fields differ by $O(\delta^2)$ in value and $O(\delta)$ in derivative on the ball. A cutoff with derivative $O(\delta^{-1})$ gives the asserted estimate.

To compare counts on fixed sections, write $X_\delta$ for the modified descending fields. Their second derivatives are uniformly bounded, since the two derivatives of the cutoff cost at most $O(\delta^{-2})$ and multiply a difference vanishing to second order. Use the same outer cutoff for all the local fields. The center-stable graph transform for the common splitting then gives graphs $v=\psi_\delta(z,u)$ on a fixed ball, of uniformly small slope, converging in $C^1$ to the corresponding graph for $-V_h$ \cite{HPS,Va89}. For clarity, take the backward time-one map in an adapted norm. Its linear part expands the center-stable base weakly and contracts the unstable fiber by a factor $\sigma<1$. After shrinking the common cutoff, the graph transform contracts the uniform distance between small-slope graphs, uniformly in $\delta$. Differentiating the graph transform twice gives $\|D^2\psi_{\rm new}\|_\infty\le C+q\|D^2\psi_{\rm old}\|_\infty$, with $q<1$. Indeed the coefficient of the highest derivative involves the fiber contraction and two inverse base derivatives, so it is at most $\sigma+o(1)$ as the cutoff neighborhood shrinks. All remaining terms are bounded by the uniform second derivative estimate. Iteration from the zero graph therefore gives equicontinuous first derivatives. Uniform convergence of the fixed graphs and compactness in $C^1$ on smaller balls give the claimed $C^1$ convergence. On these graphs and for $z\ge0$, the small slope gives $h-h(r)=z+|u|^2-|\psi_\delta|^2\ge (z+|u|^2)/2$ on a sufficiently small ball. A sufficiently low positive sublevel in this half-graph is thus trapped in the chart in forward time, because $Z$ is invariant and $h$ decreases. Its only possible limit is $r$. Conversely every local orbit remaining in the chart in forward time belongs to the center-stable graph. This identifies the stable traces on a fixed small transverse section near each incoming branch. Apply the same argument to $-h$ in reversed time for the outgoing traces. Lemma~\ref{lem:branch-id} gives persistence with signs. Any additional sequence of rigid connections would limit to one of the original rigid connections by Proposition~\ref{prop:index-drop}(b), applied with limiting field $-V_h$. The exhaustiveness assertion of the lemma excludes it.

Now choose the auxiliary metric to be Euclidean in the smaller boxes. Step~1 gives the count for the model. Its transverse index-one intersections persist under a small generic perturbation, and Step~2 identifies the result with every nearby Morse--Smale count. Finally, for fixed $\varepsilon>0$ the map $\bar g^{-1}\mapsto G_b+\varepsilon\bar g^{-1}$ is a homeomorphism onto an open set of cometrics. Taking the countable intersection of the inverse images of the Morse--Smale residual sets proves the last assertion of (i). \qed

\subsection{The logarithmic resolution}\label{ss:log}
The second regularization keeps the metric and changes the function. For $k>0$ put
\[
 f_k=h+k\log\zeta .
\]
This is a $b$-function, with the same logarithmic singularity as the admissible Hamiltonians in \cite{BMO}. Its $b$-differential $\bd f_k=k\,d\zeta/\zeta+\bd h$ has residue $k$, so $f_k$ has no $b$-critical points on $Z$. Nevertheless its descending anchored gradient $X_k=-\rho(g^{-1}(\bd f_k))$ is a smooth vector field on $M$, tangent to $Z$, and it vanishes at points of $Z$. In the product model the normal equation becomes
\[
 \dot z=-z(z+k),
\]
and the semistable zero splits by a transcritical bifurcation into a normally attracting zero on $Z$ and a normally repelling one at $z=-k$ (Figure~\ref{fig:phase-lines}).

\begin{lemma}[Satellites]
For all sufficiently small $k>0$ the zeros of $X_k$ are hyperbolic and of three kinds:
\begin{enumerate}[label=(\alph*)]
\item continuations $p_k$ of the critical points $p$ of $h$, of index $\lambda_p$;
\item \emph{boundary zeros} $r_k\in Z$, continuations of the critical points $r$ of $h_Z$, normally attracting, of index $j_r$;
\item \emph{satellites} $r'_k$ on the negative side of each $r$, with $\zeta(r'_k)=k/|a_r|+O(k^2)$, where $a_r=\partial_z h(r)$ in a chart with $\zeta=|z|$, of index $j_r+1$.
\end{enumerate}
\end{lemma}

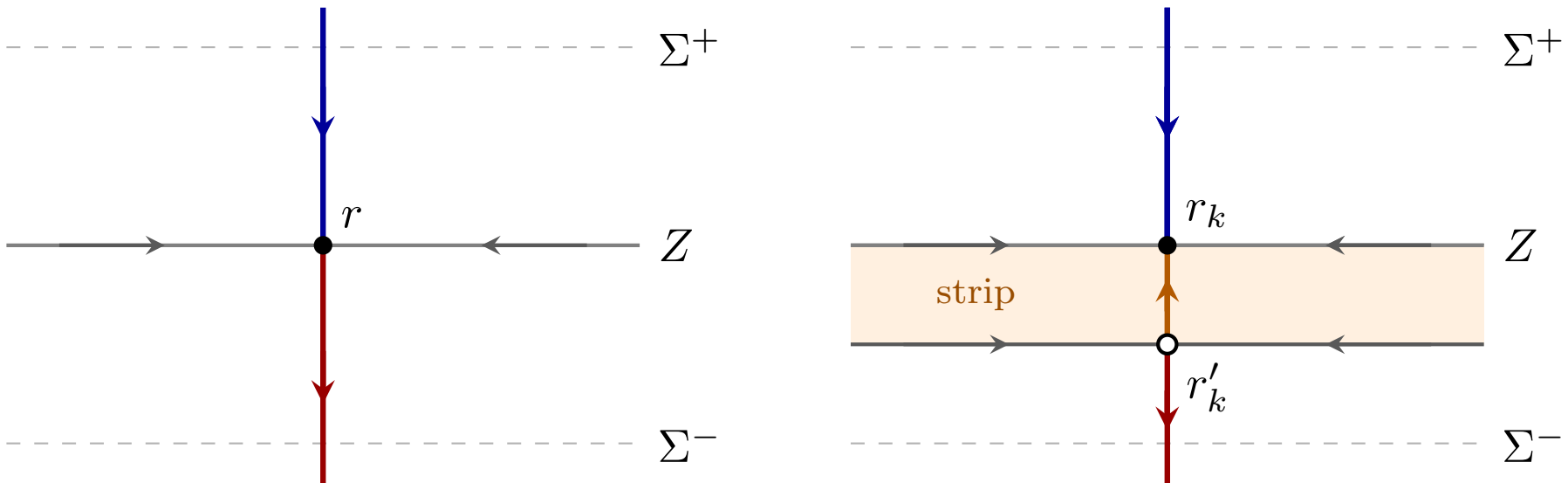
\begin{figure}[ht]
\centering
\begin{tikzpicture}[x=1cm,y=1cm,>=stealth,font=\small]
\foreach \xs/\ttl in {0/{(a) $k=0$: a semistable zero},6.4/{(b) $k>0$: boundary zero and satellite}}{
\begin{scope}[xshift=\xs cm]
 \draw[gray!60,dashed] (-2.4,1.5)--(2.4,1.5) node[right,black] {$\Sigma^+$};
 \draw[gray!60,dashed] (-2.4,-1.5)--(2.4,-1.5) node[right,black] {$\Sigma^-$};
 \draw[thick,gray] (-2.4,0)--(2.4,0) node[right,black] {$Z$};
 \draw[->,thick,gray!70!black] (-2.0,0)--(-1.2,0);
 \draw[->,thick,gray!70!black] (2.0,0)--(1.2,0);
 \draw[very thick,blue!60!black] (0,1.8)--(0,0.05);
 \draw[->,very thick,blue!60!black] (0,1.2)--(0,0.8);
 \node at (0,-2.2) {\ttl};
\end{scope}}
\draw[very thick,red!60!black] (0,-0.05)--(0,-1.8);
\draw[->,very thick,red!60!black] (0,-0.8)--(0,-1.2);
\fill (0,0) circle (2pt) node[above right] {$r$};
\begin{scope}[xshift=6.4cm]
 \fill[orange!12] (-2.4,-0.75) rectangle (2.4,0);
 \draw[thick,gray] (-2.4,0)--(2.4,0);
 \draw[->,thick,gray!70!black] (-2.0,0)--(-1.2,0);
 \draw[->,thick,gray!70!black] (2.0,0)--(1.2,0);
 \draw[thick,gray!70!black] (-2.4,-0.75)--(2.4,-0.75);
 \draw[->,thick,gray!70!black] (-2.0,-0.75)--(-1.2,-0.75);
 \draw[->,thick,gray!70!black] (2.0,-0.75)--(1.2,-0.75);
 \draw[very thick,blue!60!black] (0,1.8)--(0,0.05);
 \draw[->,very thick,blue!60!black] (0,1.2)--(0,0.8);
 \draw[very thick,orange!70!black] (0,-0.7)--(0,-0.05);
 \draw[->,very thick,orange!70!black] (0,-0.5)--(0,-0.25);
 \draw[very thick,red!60!black] (0,-0.8)--(0,-1.8);
 \draw[->,very thick,red!60!black] (0,-1.1)--(0,-1.4);
 \fill (0,0) circle (2pt) node[above right] {$r_k$};
 \draw[fill=white,thick] (0,-0.75) circle (2pt) node[below right] {$r'_k$};
 \node[orange!60!black,font=\scriptsize] at (-1.45,-0.37) {strip};
\end{scope}
\end{tikzpicture}
\caption{Logarithmic resolution of a semistable zero, for $n=2$ and $j_r=0$, with the positive side upward. (a) For $k=0$ the zero $r$ attracts on its positive side and repels on its negative side. (b) For $k>0$ it splits into a normally attracting zero $r_k\in Z$ and a satellite $r'_k$ on the negative side, of index $j_r+1$. The strip between them contains exactly one orbit from $r'_k$ to $r_k$ (orange). On $\Sigma^+$ the incoming trace of $r_k$ converges to that of $r$, and on $\Sigma^-$ the outgoing trace of $r'_k$ converges to that of $r$.}\label{fig:satellite}
\end{figure}

\emph{Proof.} Off a fixed tube, the ordinary critical points persist by the implicit function theorem. In the tube, an off-$Z$ zero solves $\partial_yh=0$ and $z\partial_zh+k=0$. At $(r,0)$ the Jacobian in $(y,z)$ has invertible diagonal blocks $\Hess_r h_Z$ and $a_r$. Thus $z=-k/a_r+O(k^2)$, and the negative normal Hessian term $-k/z^2$ dominates the bounded mixed terms and adds one to the index (Figure~\ref{fig:satellite}). On $Z$, the restricted field is $C^1$-close to $-\nabla^{g_Z}h_Z$, so its simple zeros persist. At $r_k$ the $b$-gradient lies in $\R E$, and pairing with $E$ gives $\bgrad f_k=(k/|E|_g^2)E$. Hence the normal eigenvalue of $X_k$ is $-k/|E|_g^2(r_k)<0$. Compactness and convergence to $-V_h$ exclude further zeros. \qed

For small $k>0$ the descending field $X_k$ admits a smooth Morse Lyapunov function on $M$. At Morse--Smale parameters its complex $C(X_k)$ therefore computes $H^\bullet(M)$.

\emph{Construction of the Lyapunov function.} Write $Y=X_k|_Z$. Transport $h_Z$ by a diffeomorphism close to the identity carrying $r$ to $r_k$, and denote the transported function by $H$. Then $YH<0$ off its zeros. Indeed, near each zero the negative definite quadratic part of the derivative along the unperturbed gradient persists, and away from these neighborhoods the inequality is uniform. In particular $YH\le-c|dH|^2$ for some $c>0$. Extend $H$ to the tube by $\pi$. The function $X_k\log\zeta$ extends smoothly to $Z$ and is strictly negative at the $r_k$. Thus, for fixed $k$ and $A$ sufficiently large, $w=e^{AH}\zeta$ satisfies $X_k\log w\le-a<0$ on a smaller tube off $Z$. There $X_kH\le-c|dH|^2+Cw|dH|$, using the norm of $dH$ on $Z$. It follows that $F=H+Bw^2$ is strictly decreasing off the zeros for sufficiently large $B$, and its normal Hessian at $Z$ is positive. On an annulus in this tube subtract a constant from $F$ so that $F<f_k$. Interpolate by $(1-\chi_0(w))F+\chi_0(w)f_k$, with $\chi_0$ increasing from zero to one across the annulus. The cutoff term in the derivative is nonpositive since $X_kw<0$. The resulting function equals $F$ near $Z$ and $f_k$ outside the tube, and is Morse.

Since the boundary zeros are normally attracting, their unstable manifolds lie in $Z$, and $Z$ is the union of the unstable cells of the boundary zeros. Hence the interior zeros $p_k$ and $r'_k$ span a subcomplex $C(f_k)$, which computes $H^\bullet(M,Z)$, and the quotient is the complex of the flow on $Z$. For small $k$ this identifies with the Morse complex of $h_Z$ by persistence of its Morse--Smale trajectories, with orientations continued from $k=0$. To go back to $\bH^\bullet(M)$ we add, as in Definition~\ref{def:transit-complex}, a shifted copy $\theta\,C(h_Z)$ with differential $-\theta\,\partial_{h_Z}$:
\[
 C_b(f_k)=C(X_k)\oplus\theta\,C(h_Z),
\]
whose cohomology is $H^\bullet(M)\oplus H^{\bullet-1}(Z)\cong\bH^\bullet(M)$. In this complex each critical point of $h_Z$ appears three times, as $r_k$, $r'_k$ and $\theta r$. The satellites are there to cancel the boundary zeros, and the following elementary lemma, standard in algebraic Morse theory \cite{Fo98,Ko05,Sk06,JW09}, does the cancellation.

\begin{lemma}[Algebraic cancellation]\label{lem:cancel}
Let $(C,d)$ be a bounded cochain complex of finitely generated free modules over a commutative ring, with a decomposition $C=B\oplus V\oplus S$, and write $d_{XY}$ for the component of $d$ from $Y$ to $X$. If the block $A=d_{SV}\colon V^j\to S^{j+1}$ is invertible in every degree, then $(C,d)$ deformation-retracts onto $(B,d_{\rm red})$, with
\begin{equation}\label{eq:schur}
 d_{\rm red}=d_{BB}-d_{BV}A^{-1}d_{SB}.
\end{equation}
In particular $d_{\mathrm{red}}^2=0$ and the two complexes have isomorphic cohomology.
\end{lemma}

\emph{Proof.}   Define the degree-$(-1)$ map $H=\iota_V A^{-1}\pi_S$. Directly from the block defining $A$ we get $H^2=0$ and $HdH=H$. Set $P=1-dH-Hd$. Since $d^2=0$, these relations imply
\[
 P^2=P,\qquad dP=Pd,\qquad PH=HP=0.
\]
In fact $P$ projects onto $\ker H\cap\ker(Hd)$: $HP=HdP=0$, and if $Hx=Hdx=0$ then $Px=x$. Writing $x=(b,v,s)$, this intersection is characterized by $s=0$ and $d_{SB}b+Av=0$. Consequently the map
\[
 I(b)=\iota_B b-\iota_V A^{-1}d_{SB}b
\]
is an isomorphism from $B$ onto $\operatorname{im}P$, with inverse $\pi_B$ restricted to that image. Set $Q=\pi_B P$. Explicitly,
\[
 Q=\pi_B-d_{BV}A^{-1}\pi_S,\qquad
 QI=1_B,\qquad IQ=P=1_C-dH-Hd.
\]
Also $HI=QH=0$. The induced differential on $B$ is $QdI=\pi_BdI$, which is precisely~\eqref{eq:schur}. Because $\operatorname{im}P$ is a subcomplex and $I$ identifies it with $B$, this is a differential and $I,Q$ are cochain maps. The displayed identities give the claimed strong deformation retraction, including the contracting homotopy. \qed

 In our case $B$, $V$ and $S$ are spanned by the $p_k$, the $r_k$ and the $r'_k$, and $A_k=d_{SV}$ is the matrix of signed counts of trajectories from satellites to boundary zeros. We orient the unstable space at $r_k$ by continuation of $o_r$ and that at $r'_k$ by the direction toward $r_k$ along the center curve followed by the continued tangential orientation $o_r$.

\begin{maintheorem}[Logarithmic resolution]\label{mthm:log}
Let $h$ be generic $b$-Morse and let $g$ be a $b$-metric whose tangential gradient on $Z$ is Morse--Smale. Parts (i) and (ii) also apply along a smooth family $g(k)$ with $g(0)=g$ and $g(k)|_Z=g|_Z$, with the limiting field in (ii) defined using $g$.
\begin{enumerate}[label=(\roman*)]
\item At every sufficiently small Morse--Smale parameter $k>0$, the incidence matrix $A_k$ is unitriangular with respect to the order of the critical values of $h_Z$: $\langle A_kr_k,r'_k\rangle=1$, and $\langle A_kr_k,s'_k\rangle\neq0$ with $s\neq r$ only if $h_Z(s)>h_Z(r)$. Consequently $C(X_k)$ deformation-retracts onto the span of the $p_k$, with differential $d_{\rm red}=d_{BB}-d_{BV}A_k^{-1}d_{SB}$.
\item If moreover $V_h$ is stratified Morse--Smale, then $d_{\rm red}=\delta_{\tr}$ at every sufficiently small Morse--Smale parameter.
\item There are smooth families of $b$-metrics $g(k)$, equal to $g$ at $k=0$ and along $Z$, for which the associated logarithmic fields are Morse--Smale along a sequence $k_m\to0^+$.
\end{enumerate}
\end{maintheorem}

Notice that (i) needs no transversality of the limiting field off $Z$. Under the additional hypothesis in (ii), combining that assertion with Theorem~\ref{mthm:cometric} gives, at sufficiently small Morse--Smale parameters,
\begin{equation}\label{eq:triple}
 d_{BB}-d_{BV}A_k^{-1}d_{SB}=\delta_{\tr}=\delta_{h,g_\varepsilon}.
\end{equation}

\emph{Proof.} The diagonal entries of $A_k$ come from the short orbit from $r'_k$ to $r_k$ inside the strip between them (Figure~\ref{fig:satellite}), which has sign $+1$ by the orientation convention. To prove uniqueness, suppose there were additional such orbits for $k_\nu\to0$. Both endpoints tend to $r$, so the equal-endpoint case of Appendix~\ref{ss:app-proof-compactness} forces their closures to converge to $\{r\}$. Every complete orbit confined to the local chart lies in the center manifold of the extended system. On its fixed-$k$ slice the scalar equation below admits only the one connecting orbit, up to translation. A nonzero off-diagonal entry requires a trajectory from $s'_k$ to $r_k$, with $s\ne r$. If such trajectories occur along a sequence $k_\nu\to0$, a subsequence limits to a broken trajectory of $-V_h$ from $s$ to $r$. Hence $h_Z(s)>h_Z(r)$. There are finitely many pairs, so the bound on $k$ can be chosen uniformly. This gives unitriangularity.

For (ii) one continues traces. The extended field $(X_k,0)$ on $M\times\R$ has a two-dimensional center manifold at $(r,0)$ containing both $r_k$ and $r'_k$, and, with $z>0$ on the positive side, its reduced equation is $\dot z=-z(z-z_s(k))\,b(z,k)$, where $z_s(k)=z(r'_k)$ and $b>0$. This follows by factoring out the two smooth zero branches and using $b(0,0)=\kappa_r>0$. On fixed small sections on the positive and negative sides, respectively, the strong stable fibers over the attracting interval and the strong unstable fibers over the repelling interval give the incoming trace of $r_k$ and the outgoing trace of $r'_k$. Their $C^1$ limits are the corresponding traces of $r$. The outgoing orientation is reversed because the short orbit points toward $Z$. Since $X_k$ is tangent to $Z$, Lemma~\ref{lem:compactness} and the index count in Proposition~\ref{prop:index-drop}(b) exclude broken limits. The rigid trajectories $p_k\to q_k$, $p_k\to r_k$, $s'_k\to q_k$, $s'_k\to r_k$ (with $s\ne r$ in the last case) correspond bijectively to the rigid exterior trajectories $p\to q$, $p\to r^+$, $s^-\to q$, $s^-\to r^+$ of $V_h$. In the notation of \eqref{eq:matrix} this says
\[
 d_{BB}=d_0,\qquad d_{BV}=P,\qquad d_{SB}=-D,\qquad A_k=I-N .
\]
Hence $A_k^{-1}=\sum_{\ell\ge0} N^\ell$, and the Schur complement expands exactly into the sum over transits: $d_{\rm red}=d_0+P(I-N)^{-1}D=\delta_{\tr}$.

For (iii), fix a sequence of positive parameters tending to zero, small enough that the restricted fields on $Z$ are Morse--Smale. Consider smooth families of positive $b$-metrics fixed at $k=0$ and along $Z$. At each prescribed parameter, variations supported in a flow box off $Z$, multiplied by a parameter cutoff equal to one there, give the transverse perturbations of Section~\ref{ss:dimensions}, now with $\bd f_k$ in place of $\bd h$. For connections in $Z$ the unstable manifold is tangent to $Z$ and the stable manifold contains a transverse direction, so transversality on $Z$ suffices. The countable intersection of the resulting residual sets of families gives the assertion. The proof of (i) and (ii) applies to these families because $(X_k,0)$ is still smooth in the extended variables, its limiting field is unchanged, and the same two branches of zeros persist. \qed

\medskip
The comparison of the two regularizations is instructive. The cometric term removes the normal zero, and the transit is reassembled dynamically, by trajectories that cross the bottleneck. The logarithmic term splits the zero, and the transit is reassembled algebraically, by cancellation; in the inverse of $A_k=I-N$ each power of $N$ corresponds to one more intermediate semistable zero. The two equalities in \eqref{eq:triple} are proved independently of each other. The left one continues individual trajectories; the right one, for a general $b$-metric, is an equality of signed counts obtained through a cobordism of ordinary gradients, and we prove a one-to-one correspondence of trajectories for the local product data of Theorem~\ref{mthm:cometric}(ii).


\section{Examples}\label{sec:examples}
We now work out three examples that illustrate the different terms in the transit formula. On the circle a transit passes through two semistable zeros, and the off-diagonal entries of $A_k$ appear. On the sphere there are half-transits but no transits. On the projective plane the hypersurface is one-sided, the normal derivative of the lift changes sign on the double cover, and transits contribute to both bulk differentials.

\subsection{The circle: a transit through two semistable zeros}\label{ss:circle}
On a one-dimensional manifold the unparameterized trajectories are the arcs between consecutive zeros, so they do not depend on the $b$-metric, and every $b$-metric gives a stratified Morse--Smale anchored gradient. We orient the unstable line of each maximum of $h$ by $\partial_\theta$ and take $o_r=+1$ at the points of $Z$ (here $j_r=0$). Then a trajectory leaving a maximum has sign $+1$ exactly when it moves in the direction of $\partial_\theta$, and every trajectory leaving a semistable zero into its negative side has sign $+1$.

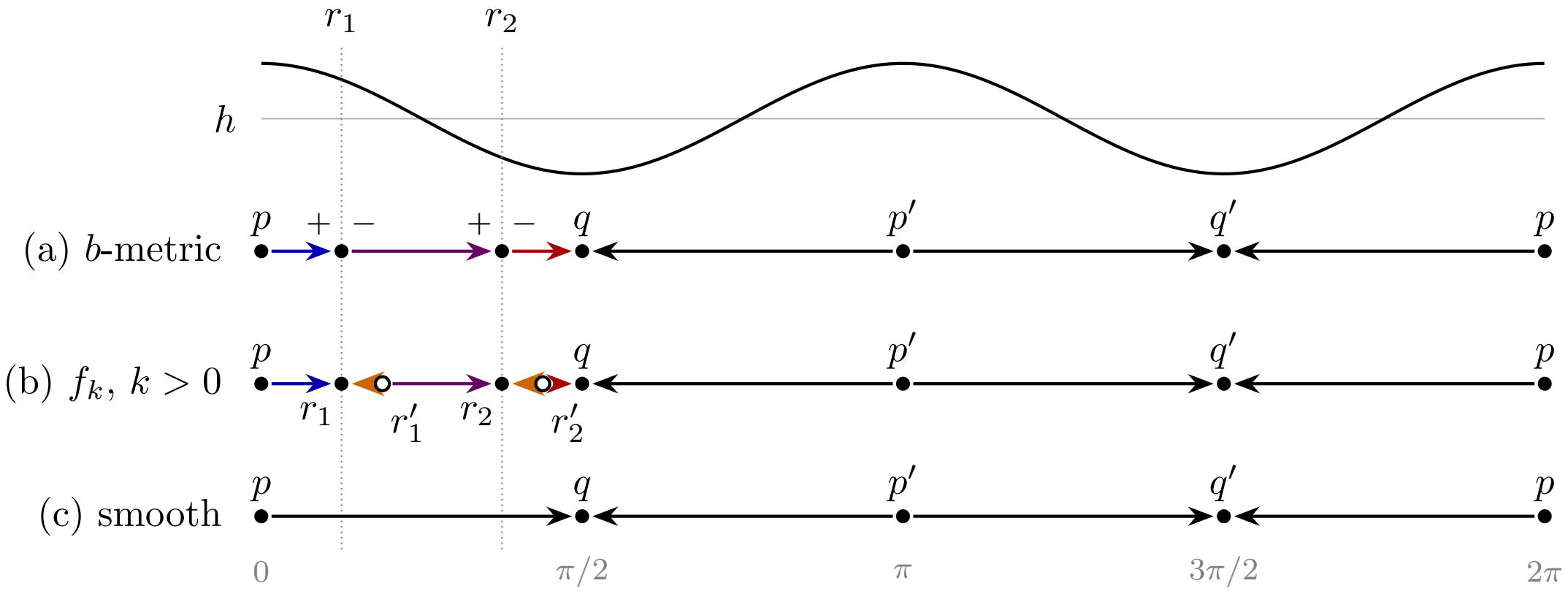
\begin{figure}[ht]
\centering
\begin{tikzpicture}[x=1.85cm,y=1cm,font=\small,>=Stealth]
\def\ra{0.3927}\def\rb{1.1781}\def\q{1.5708}\def\pp{3.1416}\def\qq{4.7124}\def\tp{6.2832}
\def\sa{0.5927}\def\sb{1.3781}
\def\ya{1.25}\def\yb{0.05}\def\yc{-1.15}
\draw[gray!60] (0,2.45) -- (\tp,2.45);
\draw[thick,domain=0:\tp,samples=160] plot (\x,{2.45+0.5*cos(2*\x r)});
\node[left] at (-0.05,2.45) {$h$};
\foreach \t in {\ra,\rb} \draw[densely dotted,gray] (\t,-1.45) -- (\t,3.1);
\node[above] at (\ra,3.1) {$r_1$}; \node[above] at (\rb,3.1) {$r_2$};
\node[left] at (-0.12,\ya) {(a) $b$-metric};
\node[left] at (-0.12,\yb) {(b) $f_k$, $k>0$};
\node[left] at (-0.12,\yc) {(c) smooth};
\draw[->,thick,blue!65!black] (0.05,\ya) -- (\ra-0.05,\ya);
\draw[->,thick,violet!80!black] (\ra+0.05,\ya) -- (\rb-0.05,\ya);
\draw[->,thick,red!65!black] (\rb+0.05,\ya) -- (\q-0.05,\ya);
\draw[->,thick] (\pp-0.05,\ya) -- (\q+0.05,\ya);
\draw[->,thick] (\pp+0.05,\ya) -- (\qq-0.05,\ya);
\draw[->,thick] (\tp-0.05,\ya) -- (\qq+0.05,\ya);
\foreach \t/\l in {0/p,\q/q,\pp/p',\qq/q',\tp/p} \fill (\t,\ya) circle (1.8pt) node[above] {$\l$};
\foreach \t in {\ra,\rb} {\fill (\t,\ya) circle (1.8pt);
 \node[font=\scriptsize] at (\t-0.11,\ya+0.25) {$+$}; \node[font=\scriptsize] at (\t+0.11,\ya+0.25) {$-$};}
\draw[->,thick,blue!65!black] (0.05,\yb) -- (\ra-0.05,\yb);
\draw[->,very thick,orange!80!black] (\sa-0.05,\yb) -- (\ra+0.05,\yb);
\draw[->,thick,violet!80!black] (\sa+0.05,\yb) -- (\rb-0.05,\yb);
\draw[->,very thick,orange!80!black] (\sb-0.05,\yb) -- (\rb+0.05,\yb);
\draw[->,thick,red!65!black] (\sb+0.05,\yb) -- (\q-0.05,\yb);
\draw[->,thick] (\pp-0.05,\yb) -- (\q+0.05,\yb);
\draw[->,thick] (\pp+0.05,\yb) -- (\qq-0.05,\yb);
\draw[->,thick] (\tp-0.05,\yb) -- (\qq+0.05,\yb);
\foreach \t/\l in {0/p,\q/q,\pp/p',\qq/q',\tp/p} \fill (\t,\yb) circle (1.8pt) node[above] {$\l$};
\fill (\ra,\yb) circle (1.8pt) node[below left=1pt and -2pt] {$r_1$};
\fill (\rb,\yb) circle (1.8pt) node[below left=1pt and -2pt] {$r_2$};
\draw[fill=white,thick] (\sa,\yb) circle (1.8pt) node[below right=1pt and -2pt] {$r_1'$};
\draw[fill=white,thick] (\sb,\yb) circle (1.8pt) node[below right=1pt and -2pt] {$r_2'$};
\draw[->,thick] (0.05,\yc) -- (\q-0.05,\yc);
\draw[->,thick] (\pp-0.05,\yc) -- (\q+0.05,\yc);
\draw[->,thick] (\pp+0.05,\yc) -- (\qq-0.05,\yc);
\draw[->,thick] (\tp-0.05,\yc) -- (\qq+0.05,\yc);
\foreach \t/\l in {0/p,\q/q,\pp/p',\qq/q',\tp/p} \fill (\t,\yc) circle (1.8pt) node[above] {$\l$};
\foreach \t/\l in {0/0,\q/{\pi/2},\pp/\pi,\qq/{3\pi/2},\tp/{2\pi}} \node[gray,font=\scriptsize] at (\t,-1.65) {$\l$};
\end{tikzpicture}
\caption{The circle with $h=\cos2\theta$ and $Z=\{\pi/8,3\pi/8\}$, unrolled, with the graph of $h$ on top. The positive side ($+$) at both points faces $\theta=0$. (a) For a $b$-metric the flow contains the transit $p\to r_1\to r_2\to q$, with incoming (blue), middle (violet) and outgoing (red) pieces. (b) The logarithmic resolution splits each $r_l$ into a boundary zero and a satellite $r'_l$ (distances exaggerated); the orange orbits give the diagonal of $A_k$ and the violet orbit $r'_1\to r_2$ the off-diagonal entry. (c) For a smooth metric the transit is a single gradient line crossing $Z$ twice.}\label{fig:circle}
\end{figure}

\begin{example}\label{ex:two-step}
Let $M=S^1=\R/2\pi\Z$, $h=\cos2\theta$ and $Z=\{r_1,r_2\}$ with $r_1=\pi/8$, $r_2=3\pi/8$ (Figure~\ref{fig:circle}). The critical points of $h$ are the maxima $p=0$ and $p'=\pi$, of index one, and the minima $q=\pi/2$ and $q'=3\pi/2$, of index zero. Since $h'(r_l)=-\sqrt2<0$, the positive side at both points of $Z$ faces $\theta=0$, and $h_Z(r_1)=\sqrt2/2>h_Z(r_2)=-\sqrt2/2$.

\emph{The transit complex.} For every $b$-metric the trajectories are
\[
 p\to r_1,\quad r_1\to r_2,\quad r_2\to q,\quad p'\to q,\quad p'\to q',\quad p\to q',
\]
the first three forming the transit $p\to r_1\to r_2\to q$. In the notation of \eqref{eq:matrix} the nonzero entries are
\[
 d_0(q)=-p',\quad d_0(q')=p'-p,\quad D(q)=r_2,\quad N(r_2)=r_1,\quad P(r_1)=p .
\]
The term $PD$ vanishes and the coefficient of $p$ comes from $PND$:
\[
 \delta_{\tr}(q)=d_0(q)+P(I+N)D(q)=p-p',\qquad \delta_{\tr}(q')=p'-p.
\]
This has rank one, so the bulk complex has cohomology $(1,1)=H^\bullet(S^1)$. The residue generators $\theta r_1,\theta r_2$ sit in degree one with zero differential, and in total we obtain $(1,3)=\dim\bH^\bullet(S^1)$. For any Riemannian metric the gradient line from $p$ to $q$ crosses $Z$ twice, and the Morse differential is $\delta(q)=p-p'$, $\delta(q')=p'-p$, which is $\delta_{\tr}$, as Theorem~\ref{mthm:cometric} predicts.

\emph{The logarithmic resolution.} For small $k>0$ the satellites are $r'_l=r_l+k/\sqrt2+O(k^2)$, on the negative sides, of index one, and we orient them by the direction of $e^+_{r_l}=-\partial_\theta/\sqrt{2}$. Here and below we use the unperturbed labels for the continued ordinary critical points. Reading the arcs between consecutive zeros, the Morse differential of $X_k$ is
\[
 d(r_1)=p+r'_1,\qquad d(r_2)=-r'_1+r'_2,\qquad d(q)=-p'-r'_2,\qquad d(q')=p'-p .
\]
So the incidence matrix from $\langle r_1,r_2\rangle$ to $\langle r'_1,r'_2\rangle$ and its inverse are
\[
 A_k=\begin{pmatrix}1&-1\\0&1\end{pmatrix},\qquad A_k^{-1}=\begin{pmatrix}1&1\\0&1\end{pmatrix}.
\]
The off-diagonal entry is $-\#\Mod(r_1^-,r_2^+)$, with $h_Z(r_1)>h_Z(r_2)$, as in Theorem~\ref{mthm:log}. The Schur complement is
\[
 d_{\rm red}(q)=-p'-d_{BV}A_k^{-1}(-r'_2)=-p'+d_{BV}(r_1+r_2)=p-p'=\delta_{\tr}(q),
\]
and the two-step transit enters only through the off-diagonal entry of $A_k^{-1}$. The subcomplex spanned by the interior zeros $q,q',p,p',r'_1,r'_2$ has cohomology $(0,2)=H^\bullet(S^1,Z)$.

\emph{The naive count.} With $q,q'$ in degree $0$ and $p,p',r_1,r_2$ in $b$-degree $1$, the naive differential is $\delta(q)=-p'+r_2$, $\delta(q')=p'-p$, and its cohomology is again $(0,2)=H^\bullet(S^1,Z)$.
\end{example}

\subsection{The sphere}\label{ss:sphere}
Consider again $h=x_3+\eta x_1$ on $S^2$ with $Z$ the equator (Figure~\ref{fig:sphere}). A transit through a semistable zero $r$ would need a critical point of index $j_r+1$ on the northern (positive) side and one of index $j_r$ on the southern side, but the only bulk indices are $2$ and $0$. Thus $\delta_{\tr}=0$, and $C_b(h)=\langle S,\theta r_0,N,\theta r_1\rangle$ has dimensions $(1,1,2)=\dim\bH^\bullet(S^2)$. There are two rigid half-transits, $N\to r_1$ and $r_0\to S$, at different semistable zeros. The outgoing one is responsible for the failure of the naive count in Section~\ref{ss:naive}, and the decoupling convention omits its mixed entry. In the logarithmic resolution the satellites lie in the southern hemisphere, and $A_k=I$ because there is only one boundary zero of each tangential index. Thus each degree block is a unitriangular matrix of size one.

\subsection{The projective plane}\label{ss:RP2}
Let $M=\R P^2$ and $Z=\R P^1=\{[x_1:x_2:0]\}$. The hypersurface is one-sided, and we work on the double cover $(S^2,\widetilde Z)$, with $\widetilde Z$ the equator, $\tau(x)=-x$ the antipodal map, $z=x_3$, and the longitude $\phi$ on $\widetilde Z$. Fix $\eta>0$ small and let
\[
 h([x])=\frac{x^TQx}{|x|^2},\qquad Q=\begin{pmatrix}1&0&\eta\\0&2&\eta\\ \eta&\eta&3\end{pmatrix}.
\]
The eigenvalues of $Q$ satisfy $\lambda_0<1<\lambda_1<2<\lambda_2$, and the critical points of the lift $\tilde h$ are the six unit eigenvectors, with the two eigenvectors for $\lambda_i$ of index $i$; none lies on $\widetilde Z$. On $\widetilde Z$, $\tilde h_Z=\cos^2\phi+2\sin^2\phi$ has minima $\pm e_1$ and maxima $\pm e_2$. The normal slope is
\[
 a(\phi)=\partial_z\tilde h|_{z=0}=2\eta(\cos\phi+\sin\phi),
\]
which changes sign at $\phi=3\pi/4$ and $7\pi/4$. After choosing a normal splitting, the normal derivative is a section of the conormal line bundle. On a one-sided component it must vanish somewhere. If the section is transverse to zero, its zero locus is Poincar\'e dual modulo two to the first Stiefel--Whitney class of the normal bundle. Let $p_0,p_1,p_2$ be the eigenvectors for $\lambda_0,\lambda_1,\lambda_2$, with positive first, second and third coordinates, respectively, and $r_0=e_1$, $r_1=e_2$; then $p_0,p_1$ lie in the southern hemisphere and $p_2$ in the northern one, and the positive side at $r_0,r_1$ is the northern one.

For every $b$-metric upstairs, $V_{\tilde h}$ is stratified Morse--Smale, and the rigid trajectories entering $\delta_{\tr}$ are the direct trajectories $p_1\to p_0$ and $\tau p_2\to p_1$, the transits
\[
 p_1\to\tau r_0\to\tau p_0,\qquad p_2\to r_1\to p_1,
\]
and the connections between the antipodal endpoints. For an invariant metric these are the antipodal images of the listed trajectories.

To see this, work in the open southern hemisphere. Its ordinary critical points are $p_0,p_1,\tau p_2$. The outgoing branch of $r_0$ must end at $p_0$, since this is the only accessible zero below level $1$. Similarly the incoming branch of $\tau r_1$ starts at $\tau p_2$. The two descending branches at $p_1$ can end only at $p_0$ or $\tau r_0$. On $\{\tilde h<\lambda_1\}$ the scalar product with $p_0$ cannot vanish, by the Rayleigh quotient on $p_0^\perp$. The two branches have opposite signs of this scalar product near $p_1$, since the negative cone of the Hessian there has two components. As $p_0$ and $\tau r_0$ give opposite signs, one branch reaches each. Reversing time and using the scalar product with $p_2$ on $\{\tilde h>\lambda_1\}$ shows that the incoming branches at $p_1$ start at $\tau p_2$ and $r_1$. The same argument applies in the northern hemisphere. There are no connections between distinct saddles in either open hemisphere, and the only remaining intersections there involve an open stable or unstable set. Transversality on the equator is automatic.

For descent, take the pullback of a metric on the projective plane and transport orientations by $\tau$. Identify each nonzero graded group in each summand with the group ring $\Z[\Z_2]$, where $T$ acts by $\tau$. The two branches leaving $p_1$ have opposite signs, as do the equatorial arcs leaving $r_1$. Choose signs so that the corresponding differentials are $1-T$. Each coefficient in the second bulk differential is $\pm1$, and its product with $1-T$ is zero. Its two signs must therefore agree. Choosing the orientation at $p_2$ gives the following complexes upstairs
\[
 \text{bulk:}\ \ \Z[\Z_2]\xrightarrow{\ 1-T\ }\Z[\Z_2]\xrightarrow{\ 1+T\ }\Z[\Z_2],\qquad
 \text{residue:}\ \ \theta\,\Z[\Z_2]\xrightarrow{\ 1-T\ }\theta\,\Z[\Z_2],
\]
in degrees $0,1,2$ and $1,2$, respectively. Over $\R$ the bulk complex upstairs has cohomology $(1,0,1)=H^\bullet(S^2)$, the residue complex $(0,1,1)$, and the total is $(1,1,2)=\dim\bH^\bullet(S^2)$. The invariant part is the transit complex of $(\R P^2,\R P^1)$ itself: in it the direct trajectory and the transit from $p_1$ to $p_0$ cancel, while the two from $p_2$ to $p_1$ add up. The anti-invariant part computes the cohomology with coefficients in the orientation local system:
\begin{center}
\renewcommand{\arraystretch}{1.15}
\begin{tabular}{cccc}
\toprule
sector & bulk (degrees $0,1,2$) & residue (degrees $1,2$) & $b$-Betti numbers\\
\midrule
$+$ & $\R\xrightarrow{0}\R\xrightarrow{2}\R$ & $\R\xrightarrow{0}\R$ & $(1,1,1)$\\
$-$ & $\R\xrightarrow{2}\R\xrightarrow{0}\R$ & $\R\xrightarrow{2}\R$ & $(0,0,1)$\\
\bottomrule
\end{tabular}
\end{center}
These agree with the Mazzeo--Melrose decompositions: $\bH^\bullet(\R P^2)$ has dimensions $(1,0,0)+(0,1,1)$, and the twisted one $(0,0,1)+(0,0,0)$. Over $\Z$ the invariant bulk complex $\Z\xrightarrow{0}\Z\xrightarrow{2}\Z$ recovers $H^\bullet(\R P^2;\Z)=(\Z,0,\Z/2)$.

For the numerical comparison take $\zeta=|z|$ and $g=\rho^*\bar g+(dz/z)^2$, where $\bar g$ is the round metric. For this metric the anchored cometric is simply the horizontal part of the round one, $G_b(\xi,\xi)=\xi_1^2+\xi_2^2$ for $\xi\in T^*_xS^2\cong x^\perp$, so that
\[
 -V_{\tilde h}=-2\Pi_xE\Pi_xQx,\qquad X_\varepsilon=-2\Pi_x(E+\varepsilon I)\Pi_xQx,\qquad X_k=-V_{\tilde h}+k\,\Pi_x Ex,
\]
with $E={\rm diag}(1,1,0)$ and $\Pi_x=I-xx^T$. The flows of Figures~\ref{fig:RP2-flow} and~\ref{fig:RP2-local} were integrated numerically with $\eta=0.4$. The rigid trajectories are those described above, and for $\varepsilon\in\{0.005,0.02,1\}$ the Morse differential of $(\tilde h,g_\varepsilon)$ is the transit matrix. In fact, for this example the equality holds throughout $\varepsilon>0$, with orientations continued along the family. The two saddles have equal critical values, so no trajectory joins them. Every other connection between distinct critical points has an open stable or unstable manifold. Thus the gradients are Morse--Smale throughout the family, and the signed differential is constant on every compact parameter interval. Theorem~\ref{mthm:cometric} identifies it for small $\varepsilon$.

For $k=0.01$ the satellites of $r_0$ and $r_1$ lie at $z=-0.0133$ and $z=-0.0130$, compared with the first-order prediction $-k/(2\eta)=-0.0125$, and $A_k=I$, since the two semistable zeros of each tangential index have equal values. As $k$ grows, the satellite of $r_0$ moves toward $p_0$, and the two cancel in a birth--death bifurcation at $k\approx0.04184$. This value can be reproduced by solving $F(\phi,z,k)=(\partial_\phi\tilde h,z\partial_z\tilde h+k)=0$ together with $\det D_{(\phi,z)}F=0$ on the branch near $r_0$. The solution is approximately $(\phi,z,k)=(0.03968,-0.10272,0.04184)$. This illustrates the smallness requirement on $k$ in Theorem~\ref{mthm:log}.

\begin{figure}[p]
\centering

\caption{The descending anchored flow of $\tilde h$ on $S^2$, computed for $\eta=0.4$ and $g=\bar g+(dz/z)^2$, in the cylindrical projection $(\phi,z)$; the poles are the top and bottom edges. The shaded band lies on the positive side of $\widetilde Z$, with width proportional to $|a(\phi)|$; it changes sides at the two zeros of $a$ (diamonds). The region left of the dashed line is a fundamental domain for $\tau(\phi,z)=(\phi+\pi,-z)$. Black: direct rigid trajectories. Blue and red: incoming and outgoing pieces of the four transits. Gray: trajectories from $p_2$ and $\tau p_2$, showing the basins of $r_0$ and $\tau r_0$ and the tangential flow on $\widetilde Z$.}\label{fig:RP2-flow}

\medskip

\caption{The three flows near $r_0$, for $|\phi|\le0.42$ and $|z|\le0.28$, with $\eta=0.4$; the shaded strip is the positive side. (a) For the $b$-metric, trajectories on the positive side enter $r_0$ along the center curve, while those on the negative side follow the outgoing branch to $p_0$; the rigid transit $\tau p_1\to r_0\to p_0$ is drawn in blue and red. (b) For $G_b+\varepsilon\bar g^{-1}$ each trajectory shown in the passage crosses $Z$ through the bottleneck near $r_0$, and the rigid trajectory $\tau p_1\to p_0$ (black) is close to the transit. (c) For $\tilde h+k\log|z|$ with $k=0.03$, $r_0$ is normally attracting and the satellite $r'_0$ lies at $z=-0.049$. Its stable manifold (dark gray) separates the trajectories that end at $r_0$ from those that end at $p_0$. The diagonal orbit $r'_0\to r_0$ is orange, and the rigid trajectories $\tau p_1\to r_0$ and $r'_0\to p_0$ continue the two pieces of the transit.}\label{fig:RP2-local}
\end{figure}

\section{Relation to other works in the literature}\label{sec:other}
Cutting $M$ along $Z$ relates the transit complex to Morse theory on manifolds with boundary.

\subsection{Manifolds with boundary}
Cutting $M$ along $Z$ produces a compact manifold with boundary $[M;Z]$, the radial blow-up, whose boundary is the unit normal double cover of $Z$. The anchored gradient lifts to a vector field tangent to this boundary. Morse theory on manifolds with boundary has been developed by Kronheimer and Mrowka \cite{KM}, through boundary-stable and boundary-unstable critical points, by Akaho \cite{Ak07,Ak14}, by Laudenbach \cite{La11}, and, through Witten complexes with Neumann and Dirichlet conditions, by Chang and Liu \cite{CL}. On $[M;Z]$ a semistable zero lifts to two points: a boundary-stable one on the sheet of its positive side and a boundary-unstable one on the sheet of its negative side, both degenerate. In Laudenbach's terminology they are of type N and of type D, respectively.

Laudenbach's complex for the cut manifold built on the interior critical points and the type D points has exactly the generators of $C_b(h)$, in the same degrees, and computes the cohomology of the cut manifold relative to its boundary with coefficients in its orientation local system \cite[Theorem~B]{La11}. When the cut manifold is orientable this gives $H^\bullet(M,Z)$, since collapsing its entire boundary to one point gives $M/Z$. The naive count gives these groups in the circle and sphere examples. Akaho's cone-end metrics $r^{a+2}g_N+r^a\,dr^2$ are conformal to the product $b$-metric $(dr/r)^2+g_N$, and the excluded value $a=-2$ is precisely the $b$-metric itself; logarithmic functions correspond, up to reparameterization and homotopy, to Akaho's cone-end functions. What has no counterpart in these theories is the identification of the two sheets of the boundary, along which a transit passes. Cutting can change $b$-cohomology. For the sphere with $Z$ the equator, $\bH^\bullet([M;Z])=(2,2,2)$, while $\bH^\bullet(S^2)=(1,1,2)$. The same example distinguishes it from the ordinary cohomology of the double of $[M;Z]$, whose cohomology is $H^\bullet(M\setminus Z)\oplus H^\bullet(M,Z)$, that is, $(2,0,2)$ for the same example.

\subsection{Other related theories}
Transits resemble the flow lines with cascades of Morse--Bott theory \cite{Fr04,Bo02}, in which broken flows are joined through critical manifolds. Here the joining happens at isolated, nonhyperbolic zeros, and the passage is from one local side of $Z$ to the other. The cancellation formula $d_{BB}-d_{BV}A^{-1}d_{SB}$ and its expansion into alternating paths are the core of algebraic, or discrete, Morse theory \cite{Fo98,Ko05,Sk06,JW09}; here the geometric input is the unitriangularity of the satellite block and the identification of its entries with exterior trajectories. Geometric cancellation of critical points is classical \cite{Mi,LaCancel}. The local analysis rests on invariant-manifold theory \cite{Fe71,Fe74,HPS,Ca,Va89}, and the compactness and transversality arguments follow the standard framework of Morse homology \cite{Sch93,AD14}. Witten-type deformations adapted to other singular or structured settings appear in \cite{Mohsen,CTT}.

Table~\ref{tab:complexes} summarizes the complexes discussed in this paper.

\begin{table}[ht]
\centering
\renewcommand{\arraystretch}{1.2}
\small
\begin{tabular}{>{\raggedright\arraybackslash}p{4.9cm}>{\raggedright\arraybackslash}p{5.4cm}>{\raggedright\arraybackslash}p{4.3cm}}
\toprule
complex & generators (degrees) & computes\\
\midrule
Morse, smooth metric on $M$ & $\Crit h$ $(\lambda)$ & $H^\bullet(M)$\\
$g_\varepsilon$, small Morse--Smale $\varepsilon$ & $\Crit h$ $(\lambda)$, differential $\delta_{\tr}$ & $H^\bullet(M)$\\
logarithmic: $C(X_k)$, $C(f_k)$, $C_b(f_k)$ & interior and $r_k$ for $C(X_k)$, interior only for $C(f_k)$, and all of $C(X_k)$ plus $\theta r$ for $C_b(f_k)$ & $H^\bullet(M)$, $H^\bullet(M,Z)$, $\bH^\bullet(M)$\\
naive count & $\Crit h$ $(\lambda)$, $r$ $(j_r+1)$ & $H^\bullet(M,Z)$ on the circle and sphere\\
transit complex $C_b(h)$ & $\Crit h$ $(\lambda)$, $\theta r$ $(j_r+1)$ & $\bH^\bullet(M)$\\
cellular, $\cB(M,Z)$ & cells of $M$, $e^1\times e_r$ & $H^\bullet(M)\oplus H^{\bullet-1}(Z)$ over $\Z$\\
cellular, $M\cup_ZCZ$ & cells of $M$, $e^1\times e_r$ & $H^\bullet(M,Z)$ (reduced)\\
Laudenbach on $[M;Z]$, type N, dualized & $\Crit h$, $r^+$ $(j_r)$ & $H^\bullet(M\setminus Z)$\\
Laudenbach on $[M;Z]$, type D & $\Crit h$, $r^-$ $(j_r+1)$ & $H^\bullet(M,Z)$ for orientable $[M;Z]$\\
\bottomrule
\end{tabular}
\caption{Morse complexes for $(M,Z)$ and for the cut manifold $[M;Z]$, for a generic $b$-Morse function $h$ or its logarithmic perturbation $f_k$. For the type D row in the nonorientable case one uses the orientation local system on the cut manifold.}\label{tab:complexes}
\end{table}

\section{Conclusions and open problems}\label{sec:conclusions}
For a generic $b$-Morse function the critical points of its restriction to $Z$ are semistable zeros of the anchored gradient. Under stratified Morse--Smale transversality, counting direct trajectories and transits gives the bulk differential of a complex computing $b$-cohomology. Its generators are the zeros of the anchored gradient in the degrees fixed by the residue rule. Its bulk differential is the Morse differential of every sufficiently $C^1$-close Morse--Smale Riemannian gradient of the same function, and also the result of the logarithmic resolution followed by cancellation. Its decoupling is realized by attaching a circle at each point of $Z$, compactifying the isotropy direction by the quotient $\R/\Z$. No coorientability of $Z$ and no product structure of the metric are needed, and over the integers the complex is a deformation retract of a cellular model.

We conclude with four open problems.
\begin{enumerate}
\item \emph{Deriving the decoupling.} The decoupling is not produced by the anchored flow. One would like to see it emerging from a dynamical mechanism. One approach would be using the filtration of the $b$-de Rham complex by sublevel sets of a suitably self-indexing $b$-Morse function, whose associated spectral sequence should recover the generators of $C_b(h)$ on its first page. Another is to construct a cochain map from $b$-forms to $C_b(h)$ given by $b$-integration over unstable manifolds and residues, in the spirit of \cite{La92,BZ}. A related question is whether the naive count is always a differential computing $H^\bullet(M,Z)$, and whether it agrees with Laudenbach's complex on the cut manifold; a positive answer would exhibit the naive and the transit complexes as the dynamical counterparts of $D_1$ and $D_0$.
\item \emph{The residue sector and Floer theory.} Consider the logarithmic functions $f_k=h+k\log\zeta$, which share the logarithmic singularity of the admissible Hamiltonians in \cite{BMO}. At sufficiently small Morse--Smale parameters the zeros of $\bd f_k$ span a complex computing $H^\bullet(M,Z)$, and adding the boundary zeros gives $H^\bullet(M)$. The shifted copy $\theta\,C(h_Z)$ is not produced by any flow considered here, so a Floer theory computing $\bH^\bullet(M)$ needs a mechanism that produces it. A natural place to look is the vector field $kR+X^\beta_h$ on $Z$, where $R$ is the Reeb field of the induced cosymplectic structure \cite{IMw}. This autonomous field is nowhere zero. If it has a periodic orbit, time translation gives a circle of parameterizations. When this circle is an isolated Morse--Bott family, an auxiliary Morse function with two critical points gives two generators in consecutive degrees \cite{BO09}. Could such families account for the pair $r,\theta r$ in the circle model? 
\item \emph{Witten deformation.} When $Z$ is nonempty, the Witten deformation $e^{-th}\,\bd\,e^{th}$ of the $b$-de Rham complex leads to a Laplacian of $b$-type, which is not Fredholm on unweighted spaces. Can one choose weights so that the low-lying eigenforms localize at the zeros of $V_h$? Does the limiting complex recover $C_b(h)$, including its decoupling (cf.\ \cite{HS85,Mohsen,CTT})?
\item \emph{Other singular structures.} The $b^m$-cohomology of a $b^m$-manifold contains $m$ shifted copies of $H^\bullet(Z)$ \cite{Sc16}, and the anchored gradient of a smooth function then has zeros on $Z$ of higher degeneracy. Hypersurfaces with normal crossings, as in log-symplectic geometry, lead to zeros at the corners. Which parts of the compactness and gluing arguments extend to these settings?
\end{enumerate}

\appendix
\section{The homological algebra behind Proposition~\ref{prop:decoupled}}\label{app:homological}
We collect the facts used in the proof of Proposition~\ref{prop:decoupled} and in the description of the restriction of $b$-forms to $Z$. All of them are standard (see for instance \cite{BT}). The proofs identify precisely which coupling vanishes.

\subsection{Complexes, long exact sequences and couplings}\label{ss:app-complexes}
Throughout this appendix a complex is a cochain complex of real vector spaces, $C=\bigoplus_kC^k$ with $d\colon C^k\to C^{k+1}$ and $d^2=0$, and $H^k(C)$ is its cohomology. A cochain map $f\colon A\to B$ induces $H(f)\colon H^\bullet(A)\to H^\bullet(B)$, and it is a \emph{quasi-isomorphism} if $H(f)$ is an isomorphism. The \emph{shifted} complex $C[-1]$ has $C[-1]^k=C^{k-1}$ and differential $-d$; the sign does not change the cohomology, $H^k(C[-1])=H^{k-1}(C)$, and it is the reason for the minus signs in Theorem~\ref{thm:MM} and in Proposition~\ref{prop:decoupled}.

Recall that a short exact sequence of complexes $0\to C'\xrightarrow{\,i\,}C\xrightarrow{\,p\,}C''\to0$ induces a long exact sequence
\[
 \cdots\to H^k(C')\to H^k(C)\to H^k(C'')\xrightarrow{\ \partial\ }H^{k+1}(C')\to H^{k+1}(C)\to\cdots,
\]
where the \emph{connecting homomorphism} is $\partial[x'']=[i^{-1}(dx)]$ for any lift $x$ of a cocycle $x''$. Recall also the \emph{five lemma}: in a commutative diagram of two exact rows of five terms each, if the four outer vertical maps are isomorphisms, so is the middle one. Combined with the long exact sequence, it says that a map of short exact sequences of complexes which is a quasi-isomorphism on two of the three terms is a quasi-isomorphism on the third one.

The following lemma expresses the connecting map in terms of a graded linear splitting.

\begin{lemma}[Splittings and couplings]\label{lem:coupling}
Let $0\to C'\xrightarrow{\,i\,}C\xrightarrow{\,p\,}C''\to0$ be a short exact sequence of complexes, and let $\sigma\colon C''\to C$ be a linear map of degree zero with $p\circ\sigma={\rm id}$, which need not commute with the differentials. Then $c=d\sigma-\sigma d$ takes values in $i(C')$, and, identifying $C'$ with $i(C')$:
\begin{enumerate}[label=(\alph*)]
\item the map $(x',x'')\mapsto x'+\sigma(x'')$ is an isomorphism of complexes onto $C$ from $C'\oplus C''$ with the differential
\[
 D=\begin{pmatrix} d & c\\ 0 & d\end{pmatrix};
\]
\item the connecting homomorphism is $\partial[x'']=[c(x'')]$;
\item if $C''=C''_1\oplus C''_2$ is a direct sum of subcomplexes and $c$ vanishes on $C''_2$, then $C\cong(C'\oplus C''_1,D)\oplus C''_2$ as complexes, and $\partial$ vanishes on $H^\bullet(C''_2)$.
\end{enumerate}
\end{lemma}

\begin{proof}
Since $p$ is a chain map, $p\,c=d\,p\sigma-p\sigma\,d=d-d=0$, so $c$ takes values in $\ker p=i(C')$. The map in (a) is bijective, with inverse $x\mapsto(x-\sigma p(x),\,p(x))$, and
\[
 d\bigl(x'+\sigma(x'')\bigr)=dx'+\sigma(dx'')+c(x''),
\]
which is the image of $D(x',x'')=(dx'+c(x''),\,dx'')$. For (b), lift a cocycle $x''$ to $\sigma(x'')$; then $d\sigma(x'')=c(x'')$. Part (c) follows immediately from (a) and (b).
\end{proof}

We will call $c$ the \emph{coupling} of the splitting $\sigma$. It depends on $\sigma$, but by (b) its effect in cohomology does not. When $c=0$ the splitting is a chain map, and the complex is the direct sum of its two pieces.

\emph{Mapping cones.} Let $f\colon A\to B$ be a cochain map. The complex
\[
 C(f)^k=A^k\oplus B^{k-1},\qquad D(a,b)=\bigl(da,\ f(a)-db\bigr),
\]
will be called the (shifted) \emph{mapping cone} of $f$. Notice that $D^2(a,b)=(0,f(da)-d f(a))=0$ precisely because $f$ is a chain map. There is a short exact sequence $0\to B[-1]\to C(f)\to A\to0$, given by $b\mapsto(0,b)$ and $(a,b)\mapsto a$. The splitting $a\mapsto(a,0)$ has coupling $c(a)=(0,f(a))$, so by Lemma~\ref{lem:coupling}(b) the connecting homomorphism is $H(f)$, and we obtain the long exact sequence
\begin{equation}\label{eq:cone-sequence}
 \cdots\to H^{k-1}(A)\xrightarrow{\ H(f)\ }H^{k-1}(B)\to H^k(C(f))\to H^k(A)\xrightarrow{\ H(f)\ }H^k(B)\to\cdots.
\end{equation}
In particular, for $f=0$ the cone is the direct sum $A\oplus B[-1]$, and $H^k(C(0))=H^k(A)\oplus H^{k-1}(B)$.

\begin{lemma}\label{lem:cone-surjective}
If the cochain map $f\colon A\to B$ is surjective, then $j\colon\ker f\to C(f)$, $j(a)=(a,0)$, is a quasi-isomorphism.
\end{lemma}

\begin{proof}
Since $D(a,0)=(da,f(a))=(da,0)$ for $a\in\ker f$, $j$ is a chain map. As a graded vector space, its cokernel is $(A/\ker f)\oplus B[-1]$, and identifying $A/\ker f$ with $B$ through $f$, which is possible because $f$ is onto, the induced differential is $D(x,y)=(dx,\,x-dy)$, that is, the cone $C({\rm id}_B)$. This complex is acyclic. Indeed, if $dx=0$ and $x=dy$, then $(x,y)=D(y,0)$. The long exact sequence of $0\to\ker f\to C(f)\to C({\rm id}_B)\to0$ shows that $H(j)$ is an isomorphism.
\end{proof}

\subsection{Relative de Rham cohomology}\label{ss:app-relative}
Let $\iota\colon Z\to M$ be the inclusion and $\Omega^\bullet(M,Z)=\ker\bigl(\iota^*\colon\Omega^\bullet(M)\to\Omega^\bullet(Z)\bigr)$. The restriction $\iota^*$ is surjective: with the tubular neighborhood $\pi$ and the cutoff $\chi(\zeta)$ of Section~\ref{sec:bmanifolds}, the form $\chi(\zeta)\pi^*a$ is defined on $M$ and restricts to $a$, because $\chi=1$ on $Z$ and $\pi\circ\iota={\rm id}$. Hence
\begin{equation}\label{eq:pair-sequence}
 0\to\Omega^\bullet(M,Z)\to\Omega^\bullet(M)\xrightarrow{\ \iota^*\ }\Omega^\bullet(Z)\to0
\end{equation}
is a short exact sequence of complexes, and $H^\bullet(M,Z)=H^\bullet(\Omega(M,Z))$ is the \emph{relative de Rham cohomology} of the pair. The splitting $a\mapsto\chi(\zeta)\pi^*a$ has coupling
\begin{equation}\label{eq:c0}
 c_0(a)=d\bigl(\chi(\zeta)\pi^*a\bigr)-\chi(\zeta)\pi^*da=\chi'(\zeta)\,d\zeta\wedge\pi^*a,
\end{equation}
a form supported where the cutoff varies, away from $Z$. By Lemma~\ref{lem:coupling}(b), the coboundary of the long exact sequence of the pair,
\[
 \cdots\to H^k(M,Z)\to H^k(M)\xrightarrow{\ \iota^*\ }H^k(Z)\xrightarrow{\ \delta\ }H^{k+1}(M,Z)\to\cdots,
\]
is $\delta[a]=[\chi'(\zeta)\,d\zeta\wedge\pi^*a]$. Integration over smooth simplices maps this sequence to the long exact sequence of singular cohomology of the pair, and the de Rham theorems for $M$ and $Z$ together with the five lemma show that $H^\bullet(M,Z)$ is the relative singular cohomology with real coefficients.

There is a second, equivalent, definition. Bott and Tu define the relative de Rham cohomology of a map as the cohomology of its mapping cone \cite{BT}; for the inclusion $\iota$ this is the complex $C(\iota^*)$. Since $\iota^*$ is surjective, Lemma~\ref{lem:cone-surjective} shows that the inclusion $\Omega^\bullet(M,Z)\to C(\iota^*)$, $\alpha\mapsto(\alpha,0)$, is a quasi-isomorphism, so the two definitions agree.

\subsection{Proof of Proposition~\ref{prop:decoupled}}\label{ss:app-proof}
The complex $C_\varepsilon$ is the mapping cone $C(\varepsilon\,\iota^*)$ of $\varepsilon\,\iota^*\colon\Omega^\bullet(M)\to\Omega^\bullet(Z)$. Hence $D_\varepsilon^2=0$ because $\iota^*$ commutes with $d$; explicitly,
\[
 D_\varepsilon^2(\alpha,b)=\bigl(d^2\alpha,\ \varepsilon\,\iota^*d\alpha-d(\varepsilon\,\iota^*\alpha-db)\bigr)=\bigl(0,\ \varepsilon(\iota^*d\alpha-d\iota^*\alpha)\bigr)=0 .
\]

\emph{The case $\varepsilon\neq0$.} The map $T_\varepsilon(\alpha,b)=(\alpha,\varepsilon^{-1}b)$ is an isomorphism of complexes from $C_\varepsilon$ onto $C_1$, since both $D_1T_\varepsilon(\alpha,b)$ and $T_\varepsilon D_\varepsilon(\alpha,b)$ are equal to $(d\alpha,\ \iota^*\alpha-\varepsilon^{-1}db)$. Now $C_1=C(\iota^*)$ and $\iota^*$ is surjective, so by Lemma~\ref{lem:cone-surjective} and Section~\ref{ss:app-relative},
\[
 H^\bullet(C_\varepsilon)\cong H^\bullet(C_1)\cong H^\bullet(\Omega(M,Z))=H^\bullet(M,Z).
\]

\emph{The case $\varepsilon=0$.} Now $C_0=C(0)=\Omega^\bullet(M)\oplus\Omega^{\bullet-1}(Z)$ with differential $(d,-d)$, which is the source of the isomorphism $\Phi$ of Theorem~\ref{thm:MM}. For completeness, let us recall why $\Phi$ is an isomorphism, since it is one more instance of Lemma~\ref{lem:coupling}. Choose local defining functions with $\zeta=|z|$, so that $d\zeta/\zeta=dz/z$. The residue of $\omega=\alpha+\frac{dz}{z}\wedge\beta$ does not depend on the choice of $z$: if $z'=\pm e^{\varphi}z$ on a connected overlap, then $\omega=(\alpha-d\varphi\wedge\beta)+\frac{dz'}{z'}\wedge\beta$, with the same pullback of $\beta$ to $Z$. The terms of $d\alpha$ containing $dz$ are $dz\wedge\partial_z\alpha=\frac{dz}{z}\wedge z\,\partial_z\alpha$, whose residue vanishes, and $d(\frac{dz}{z}\wedge\beta)=-\frac{dz}{z}\wedge d\beta$; hence $\res\circ d=-d\circ\res$, that is, $\res$ is a chain map onto $\Omega^\bullet(Z)[-1]$. Its kernel is $\Omega^\bullet(M)$: if $\iota^*\beta=0$, then $\beta=z\beta_1+dz\wedge\beta_2$ and $\frac{dz}{z}\wedge\beta=dz\wedge\beta_1$ is smooth. Finally, $d(d\zeta/\zeta)=0$ and $d\chi\wedge d\zeta=\chi'(\zeta)\,d\zeta\wedge d\zeta=0$ give
\[
 d\Bigl(\chi(\zeta)\frac{d\zeta}{\zeta}\wedge\pi^*b\Bigr)=-\chi(\zeta)\frac{d\zeta}{\zeta}\wedge\pi^*db,
\]
so that $d\circ s=-s\circ d$. Thus the splitting $s$ of the residue sequence commutes with the differentials (that of $\Omega^\bullet(Z)[-1]$ being $-d$), its coupling vanishes, and Lemma~\ref{lem:coupling}(a) shows that $\Phi$ is an isomorphism of complexes. Therefore $H^\bullet(C_0)\cong\bH^\bullet(M)\cong H^\bullet(M)\oplus H^{\bullet-1}(Z)$. \qed

\medskip
The long exact sequence \eqref{eq:cone-sequence} of $C(\varepsilon\,\iota^*)$ explains what happens at $\varepsilon=0$:
\[
 \cdots\to H^{k-1}(M)\xrightarrow{\ \varepsilon\,\iota^*\ }H^{k-1}(Z)\to H^k(C_\varepsilon)\to H^k(M)\xrightarrow{\ \varepsilon\,\iota^*\ }H^k(Z)\to\cdots.
\]
Hence $\dim H^k(C_\varepsilon)=\dim H^k(M)+\dim H^{k-1}(Z)-\operatorname{rank}(\varepsilon\,\iota^*_k)-\operatorname{rank}(\varepsilon\,\iota^*_{k-1})$, where $\iota^*_k$ denotes the restriction $H^k(M)\to H^k(Z)$. Thus, in each degree $k$, the dimension increases at $\varepsilon=0$ by $\operatorname{rank}\iota^*_k+\operatorname{rank}\iota^*_{k-1}$, while the Euler characteristic $\chi(M)-\chi(Z)$ does not change. For instance, for $M=S^1$ and $Z$ two points, $\iota^*_0\colon H^0(S^1)\to H^0(Z)$ has rank one, and the cohomology of $C_\varepsilon$ is $(0,2)=H^\bullet(S^1,Z)$ for $\varepsilon\neq0$ and $(1,3)=\bH^\bullet(S^1)$ for $\varepsilon=0$.

\subsection{The restriction of $b$-forms to $Z$}\label{ss:app-restriction}
We now justify the description, given after Proposition~\ref{prop:decoupled}, of the restriction of $b$-forms to $Z$ and its relation with relative cohomology.

\emph{Lie algebroids and their restrictions.} Recall that a Lie algebroid $A\to M$, with bracket $[\cdot,\cdot]$ on sections and anchor $\rho\colon A\to TM$, has a complex $\Omega^\bullet(A)=\Gamma(\Lambda^\bullet A^*)$ with the differential
\[
 d\omega(X_0,\dots,X_k)=\sum_i(-1)^i\rho(X_i)\,\omega(\dots,\widehat{X_i},\dots)+\sum_{i<j}(-1)^{i+j}\omega([X_i,X_j],\dots,\widehat{X_i},\dots,\widehat{X_j},\dots).
\]
For $A=TM$ this is the de Rham complex, and for $A=\bT M$ it is the complex $\bOm^\bullet(M)$ of $b$-forms. If $N\subset M$ is a submanifold with $\rho(A|_N)\subset TN$, the restricted bundle $A|_N$ is a Lie algebroid over $N$ (the bracket is computed by extending sections), and restricting forms to $N$ is a chain map $\Omega^\bullet(A)\to\Omega^\bullet(A|_N)$. Since the anchor of $\bT M$ maps onto $TZ$ along $Z$, this applies to $N=Z$.

\emph{The restricted algebroid.} The section $E=z\partial_z|_Z$ is central in $\bT M|_Z$: in adapted coordinates
\[
 \Bigl[z\partial_z,\ a\,z\partial_z+\sum_i b_i\,\partial_{y_i}\Bigr]=z(\partial_za)\,z\partial_z+\sum_iz(\partial_zb_i)\,\partial_{y_i},
\]
which vanishes along $Z$ as a section of $\bT M$. The $b$-form $d\zeta/\zeta$ is closed, so its restriction $\theta$ is a closed $1$-form of $\bT M|_Z$, and $\theta(E)=1$. The kernel of a closed $1$-form is closed under the bracket, because $\theta([X,Y])=\rho(X)\theta(Y)-\rho(Y)\theta(X)-d\theta(X,Y)=0$ for $X,Y\in\ker\theta$. Moreover $\ker\theta$ is a complement of $\R E=\ker\rho|_Z$, so the anchor maps it isomorphically, as Lie algebroids, onto $TZ$. Since $E$ is central we obtain $\bT M|_Z\cong TZ\oplus(Z\times\R)$, the product of $TZ$ and the abelian Lie algebra $\R$, and its complex is \eqref{eq:restricted}: $d\theta=0$ gives $d(\theta\wedge b)=-\theta\wedge db$. Its cohomology is $H^\bullet(Z)\otimes\Lambda[\theta]=H^\bullet(Z)\oplus\theta\wedge H^{\bullet-1}(Z)$. The class of $\theta$ is independent of the fiber norm. Indeed, replacing $\zeta$ by $e^{\varphi}\zeta$ replaces $\theta$ by $\theta+d(\varphi|_Z)$.

\emph{The restriction sequence.} With $\zeta=|z|$ as before, the restriction of $\omega=\alpha+\frac{dz}{z}\wedge\beta$ is
\[
 r(\omega)=\iota^*\alpha+\theta\wedge\iota^*\beta=\iota^*\alpha+\theta\wedge\res\omega .
\]
The kernel of $r$ consists of the $b$-forms with $\iota^*\alpha=0$ and $\iota^*\beta=0$. As in the proof of Theorem~\ref{thm:MM}, the second condition means that $\omega$ is smooth, and then the first one means that $\iota^*\omega=0$. Conversely, a smooth form $\omega=\alpha+dz\wedge\gamma=\alpha+\frac{dz}{z}\wedge z\gamma$ with $\iota^*\alpha=0$ has $r(\omega)=0$. So $\ker r=\Omega^\bullet(M,Z)$. The map
\[
 \sigma(a+\theta\wedge b)=\chi(\zeta)\Bigl(\pi^*a+\frac{d\zeta}{\zeta}\wedge\pi^*b\Bigr)
\]
satisfies $r\circ\sigma={\rm id}$, so $r$ is onto. A computation like the one above gives its coupling:
\[
 c(a+\theta\wedge b)=d\sigma(a+\theta\wedge b)-\sigma(da-\theta\wedge db)=\chi'(\zeta)\,d\zeta\wedge\pi^*a=c_0(a),
\]
since the $\theta$-terms cancel exactly as in the proof of Theorem~\ref{thm:MM}. Thus $c$ is the coupling \eqref{eq:c0} of the pair $(M,Z)$ on the first half and vanishes on the $\theta$-half. Applying Lemma~\ref{lem:coupling} twice, first to the restriction sequence and then to the sequence \eqref{eq:pair-sequence}, which has the same coupling $c_0$, we obtain the following statement.

\begin{proposition}\label{prop:restriction-app}
\begin{enumerate}[label=(\alph*)]
\item The sequence $0\to\Omega^\bullet(M,Z)\to\bOm^\bullet(M)\xrightarrow{\ r\ }\Omega^\bullet(Z)\otimes\Lambda[\theta]\to0$ is a short exact sequence of complexes.
\item Its connecting homomorphism $H^k(Z)\oplus\theta\wedge H^{k-1}(Z)\to H^{k+1}(M,Z)$ is $(\delta,0)$, where $\delta$ is the coboundary of the pair $(M,Z)$.
\item As complexes,
\[
 \bOm^\bullet(M)\cong\Bigl(\Omega^\bullet(M,Z)\oplus\Omega^\bullet(Z),\ \begin{pmatrix} d& c_0\\ 0& d\end{pmatrix}\Bigr)\ \oplus\ \bigl(\theta\wedge\Omega^{\bullet-1}(Z),\,-d\bigr),
\]
and the first summand is isomorphic to $\Omega^\bullet(M)$ by $(\kappa,a)\mapsto\kappa+\chi(\zeta)\pi^*a$.
\end{enumerate}
\end{proposition}

So the restriction sequence gives back the Mazzeo--Melrose decomposition $\bOm^\bullet(M)\cong\Omega^\bullet(M)\oplus\Omega^{\bullet-1}(Z)$ by a different route, and it exhibits the same phenomenon as Proposition~\ref{prop:decoupled}. In both pictures the $b$-complex contains a shifted copy of $\Omega^\bullet(Z)$ as a direct summand. In Proposition~\ref{prop:decoupled} this copy is glued to $\Omega^\bullet(M)$ by $\varepsilon\,\iota^*$, which gives relative cohomology as soon as $\varepsilon\neq0$. In Proposition~\ref{prop:restriction-app}, $\Omega^\bullet(M,Z)$ is glued to the unshifted copy $\Omega^\bullet(Z)$ by the classical coupling $c_0$, which rebuilds $\Omega^\bullet(M)$, while the shifted copy $\theta\wedge\Omega^{\bullet-1}(Z)$ is not glued at all. This is the precise sense in which $b$-cohomology is relative cohomology with its coupling switched off. 

\begin{example}
Let $M=S^2$ and $Z$ the equator. Then $H^\bullet(S^2,Z)=(0,0,2)$, and the restricted algebroid has cohomology $H^\bullet(S^1)\otimes\Lambda[\theta]=(1,2,1)$, the two classes in degree one being $[d\phi]$ and $\theta$. The coboundary $\delta\colon H^1(S^1)\to H^2(S^2,S^1)$ is injective, since $H^1(S^2)=0$, so by Proposition~\ref{prop:restriction-app}(b) the connecting homomorphism has rank one in degree one and vanishes elsewhere. The long exact sequence then gives $\dim\bH^0=1$, $\dim\bH^1=2-1=1$ and $\dim\bH^2=(2-1)+1=2$, that is, $(1,1,2)$, in agreement with Example~\ref{ex:bH}.
\end{example}


\section{Compactness and the index count for broken trajectories}\label{app:compactness}
In this appendix we give the details of the compactness argument and the index count outlined in Section~\ref{ss:compactness}. These arguments are used for the descending flow of $V_h$ itself (the finiteness in Theorem~\ref{mthm:transit}), for the cometric family (Theorem~\ref{mthm:cometric}) and for the logarithmic family (Theorem~\ref{mthm:log}). For this reason, we state them for an arbitrary sequence of vector fields converging in $C^1$. Throughout, $X_0$ is a smooth vector field on a compact manifold $M$ with finite zero set $\mathcal C$, and $h$ is a smooth function with $X_0h<0$ on $M\setminus\mathcal C$. The fields $X_\nu\to X_0$ converge in $C^1$, and $\gamma_\nu$ is a complete orbit of $X_\nu$ from a zero $x_\nu$ to a zero $y_\nu$ of $X_\nu$, with $x_\nu\to x$ and $y_\nu\to y$ in $\mathcal C$. The function $h$ need not decrease along $X_\nu$-orbits. We impose no hyperbolicity assumption on the limiting or approximating fields.

\subsection{Approximate monotonicity}\label{ss:app-monotone}
\begin{figure}[ht]
\centering
\begin{tikzpicture}[x=1cm,y=1cm,>=Stealth,font=\small]
 \draw[->] (-2.4,-0.4) -- (-2.4,3.6) node[above] {$h$};
 \foreach \yy/\lab in {2.65/{c_4},2.05/{c_3},0.95/{c_2},0.4/{c_1}}{
   \draw[gray!60,dashed] (-2.2,\yy) -- (3.0,\yy) node[right,gray!60!black] {$\lab$};}
 \draw[thick] (0,3.1) .. controls (0.3,2.5) and (0.9,2.0) .. (0.8,1.5);
 \draw[thick] (0.8,1.5) .. controls (0.7,1.0) and (0.1,0.6) .. (0,0);
 \draw[blue!60!black,densely dashed,thick] (0.14,3.12) .. controls (0.5,2.5) and (1.2,2.15) .. (1.08,1.75)
   .. controls (1.0,1.45) and (1.25,1.62) .. (1.0,1.25) .. controls (0.8,0.9) and (0.3,0.5) .. (0.12,-0.05);
 \fill (0,3.1) circle (2pt) node[left] {$x$};
 \fill (0.8,1.5) circle (2pt) node[left] {$z$};
 \fill (0,0) circle (2pt) node[left] {$y$};
 \node[blue!60!black] at (1.75,2.35) {$\gamma_\nu$};
 \node at (-0.45,2.25) {$L$};
 \draw[->,gray!60!black] (3.75,2.95) -- (3.75,2.35);
 \node[gray!60!black,align=left,font=\scriptsize,right] at (3.85,2.65) {regular levels:\\ crossed only\\ downward};
\end{tikzpicture}
\caption{Compactness by regular levels. The chosen levels $c_i\notin h(\mathcal C)$ (dashed) are crossed by the approximating orbits $\gamma_\nu$ only downward, so between two consecutive levels $\gamma_\nu$ can rise by at most their spacing. The Hausdorff limit $L$ of the $\gamma_\nu$ is a broken trajectory of $X_0$ from $x$ to $y$, here through a third zero $z$.}\label{fig:regular-levels}
\end{figure}
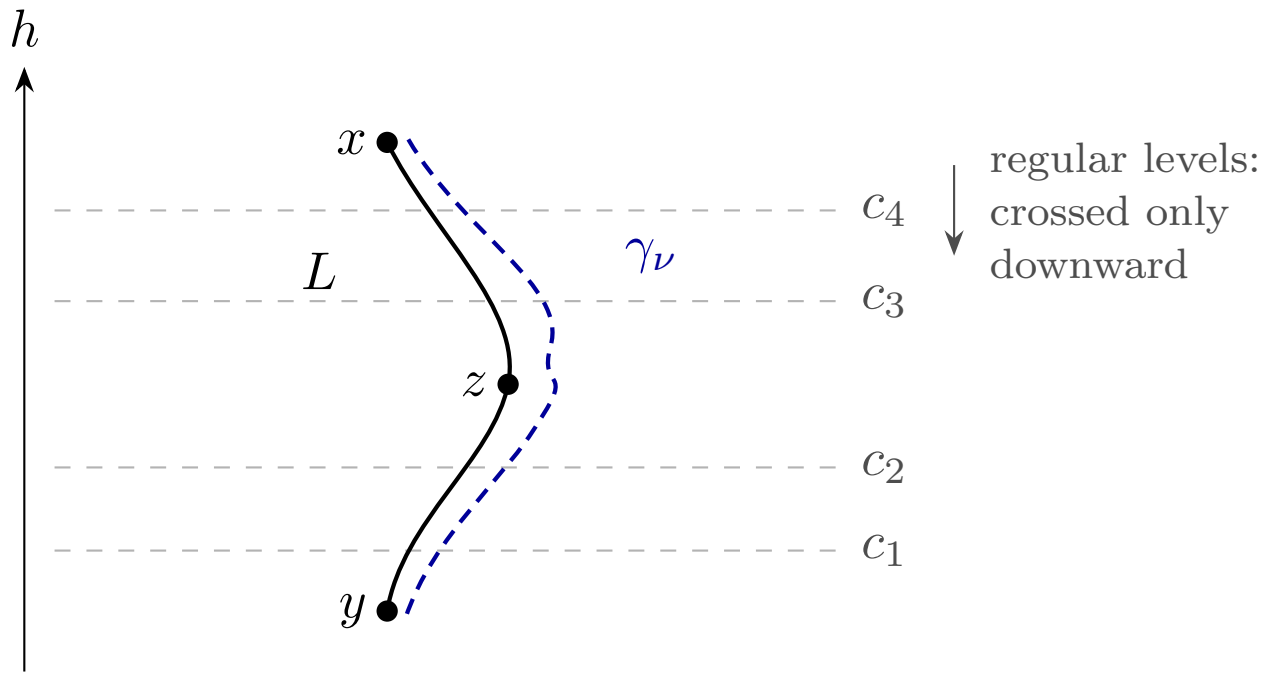

Each fixed level of $h$ disjoint from $\mathcal C$ can be crossed only downward by $X_\nu$ for all sufficiently large $\nu$ (Figure~\ref{fig:regular-levels}).

\begin{lemma}[Approximate monotonicity]\label{lem:monotone}
There are numbers $e_\nu\to0$ such that
\begin{equation}\label{eq:approx-monotone}
 h(\gamma_\nu(t'))\le h(\gamma_\nu(t))+e_\nu\qquad\text{for all } t'\ge t .
\end{equation}
If every $X_\nu$ is a descending gradient of $h$ for some metric, one can take $e_\nu=0$.
\end{lemma}

\begin{proof}
The set $h(\mathcal C)$ is finite. Let $c\notin h(\mathcal C)$. The level $\{h=c\}$ is compact and contains no zero of $X_0$, so $X_0h<0$ on it, and by uniform convergence $X_\nu h<0$ on it for all large $\nu$. It follows that an orbit of $X_\nu$ that is below the level at some time stays below it: otherwise it would have to cross the level upward, with $X_\nu h\ge0$ at the crossing point. Now fix $\eta>0$ and choose finitely many values $c_1<\dots<c_m$ outside $h(\mathcal C)$, with $c_1<\min h$, $c_m>\max h$ and $c_{i+1}-c_i<\eta$. For $\nu$ large, all these levels can be crossed only downward. If $h(\gamma_\nu(t))\in[c_i,c_{i+1}]$, then $h(\gamma_\nu(t'))\le c_{i+1}\le h(\gamma_\nu(t))+\eta$ for $t'\ge t$. Letting $\eta\to0$ along a sequence gives the numbers $e_\nu$. The last assertion follows because $h$ decreases along every orbit of $X_\nu$.
\end{proof}

\subsection{Proof of Lemma~\ref{lem:compactness}}\label{ss:app-proof-compactness}
Let us recall that the Hausdorff distance between two nonempty compact subsets $K,K'\subset M$ is the infimum of the positive numbers $\rho$ such that each of them lies in the $\rho$-neighborhood of the other, and that the space of nonempty compact subsets of a compact metric space is compact with this distance. We prove Lemma~\ref{lem:compactness} in four steps, allowing the limiting endpoints to coincide. We also show that \emph{if $h(x)=h(y)$, then $x=y$} and the only possible limit is $\{x\}$.

\emph{Step 1. The limit set.} Passing to a subsequence, the closures $\overline{\gamma_\nu}=\gamma_\nu\cup\{x_\nu,y_\nu\}$ converge to a compact set $L$, which contains $x$ and $y$ and is connected, as a limit of connected sets. It is also invariant under the flow $\varphi^0_t$ of $X_0$. Indeed, if $w=\lim\gamma_\nu(s_\nu)$, then, since the flows of $X_\nu$ converge to that of $X_0$ uniformly on bounded time intervals, $\varphi^0_t(w)=\lim\gamma_\nu(s_\nu+t)$, which belongs to $L$. Finally, letting $t\to-\infty$ or $t'\to+\infty$ in \eqref{eq:approx-monotone} gives $h(y_\nu)-e_\nu\le h\le h(x_\nu)+e_\nu$ along $\gamma_\nu$, so $h(L)=[h(y),h(x)]$, the inclusion $\supset$ being a consequence of connectedness.

\emph{Step 2. Connectedness of the fibers of $h$ on $L$.} Let $c\in[h(y),h(x)]$ and let $w,w'$ be two points of $F_c=L\cap h^{-1}(c)$, limits of points $\gamma_\nu(t_\nu)$ and $\gamma_\nu(t'_\nu)$. By \eqref{eq:approx-monotone} the values of $h$ on the arc of $\gamma_\nu$ between these two points lie between the smaller endpoint value minus $e_\nu$ and the larger endpoint value plus $e_\nu$. They therefore converge uniformly to $c$. A Hausdorff limit of these arcs is then a connected subset of $F_c$ containing $w$ and $w'$.

\emph{Step 3. Each fiber is a single point.} The key observation now is that near a regular point of $X_0$ an orbit loses a definite amount of $h$. Suppose that $F_c$ contains a point $w$ with $X_0(w)\neq0$ and a second point. Since $F_c$ is connected, it then contains points at any small distance $\rho$ from $w$. Choose $\rho$ so small that $X_\nu h\le-d<0$ on the ball $B_{2\rho}(w)$ for some $d>0$ and all large $\nu$, and let $K$ be a uniform bound for the speeds $|X_\nu|$. Take $w'\in F_c$ at distance $\rho$ from $w$, and arcs of $\gamma_\nu$ joining points close to $w$ and to $w'$, as in Step~2. Each such arc must cross the shell $\{\rho/4\le{\rm dist}(\cdot,w)\le3\rho/4\}$, which takes a time at least $\rho/(2K)$, during which $h$ decreases at least by $d\rho/(2K)$. Before and after the crossing, $h$ can increase at most by $e_\nu$, by \eqref{eq:approx-monotone}. Hence the values of $h$ at the two ends of the arc differ at least by $d\rho/(2K)-2e_\nu$, which contradicts Step~2 for $\nu$ large. Thus a fiber that contains a regular point of $X_0$ is that point alone. Otherwise the fiber is a connected subset of the finite set $\mathcal C$, hence again a single point.

\emph{Step 4. Conclusion.} By Step~3, $h\colon L\to[h(y),h(x)]$ is a continuous bijection from a compact space, hence a homeomorphism, and $L$ is an arc or a point. In particular, if $h(x)=h(y)$ then $L=\{x\}=\{y\}$. If $h(x)>h(y)$, the $h$-values of the finitely many zeros of $X_0$ on $L$ divide $[h(y),h(x)]$ into finitely many open intervals. Let $I$ be one of them and $w\in L$ with $h(w)\in I$. By invariance, the orbit of $X_0$ through $w$ stays in $L$, and $h$ strictly decreases along it. If the range of $h$ along this orbit had an endpoint inside $I$, the orbit would accumulate, in the compact invariant set $L$, at a point of that level, and this point would be a zero of $X_0$, which is impossible. So the orbit runs over the whole of $h^{-1}(I)\cap L$, and $L$ is a finite broken trajectory of $X_0$ from $x$ to $y$ whose nonconstant pieces strictly decrease $h$. \qed

\medskip
Two features of the proof should be stressed. First, the only properties of the limiting field that are used are the finiteness of its zero set and the strict Lyapunov function $h$; this is why the lemma applies to the semistable field $-V_h$ and to its two regularizations. Second, the logarithmic family generally requires a nonzero error $e_\nu$, since $h$ need not decrease along its orbits, while it vanishes for the cometric family, whose fields are honest gradients of $h$.

\subsection[Ordered localization and the identification of branches]{Ordered localization and the identification of branches}\label{ss:app-localisation}
Hausdorff convergence alone says nothing about the order in which $\gamma_\nu$ visits the different parts of $L$. The following consequence of Step~3 is the precise meaning of the localization part of Lemma~\ref{lem:compactness}.

\begin{lemma}[Ordered localization]\label{lem:ordered-localisation}
Let $w,w'\in L$ with $h(w)>h(w')$, let $L[w,w']$ be the closed arc of $L$ between them, and let $t_\nu,t'_\nu$ be times with $\gamma_\nu(t_\nu)\to w$ and $\gamma_\nu(t'_\nu)\to w'$. Then $t_\nu<t'_\nu$ for $\nu$ large. Moreover, if $U$ is an open set containing $L[w,w']$, then $\gamma_\nu([t_\nu,t'_\nu])\subset U$ for $\nu$ large. The same holds with $w=x$ and $t_\nu=-\infty$, or with $w'=y$ and $t'_\nu=+\infty$.
\end{lemma}

\begin{proof}
If $t'_\nu\le t_\nu$ for infinitely many $\nu$, \eqref{eq:approx-monotone} would give $h(w)\le h(w')$. Any limit of points $\gamma_\nu(s_\nu)$ with $s_\nu\in[t_\nu,t'_\nu]$ lies in $L$, and by \eqref{eq:approx-monotone} its value of $h$ lies in $[h(w'),h(w)]$. Since $h$ is injective on $L$, the limit lies on $L[w,w']$. If points $\gamma_\nu(s_\nu)\notin U$ existed for infinitely many $\nu$, one of their limits would lie both in the closed set $M\setminus U$ and in $L[w,w']\subset U$, which is absurd.
\end{proof}

We first use ordered localization to identify the branches at the ends of the approximating orbits.

\begin{lemma}[Branch identification]\label{lem:branch-id}
Let $\gamma$ be a nonconstant $X_0$-trajectory from $x$ to $y$, and let $\Sigma^u$, $\Sigma^s$ be hypersurfaces transverse to $\gamma$ at points $a$ and $b$, with $a$ before $b$. Take each section near its corresponding endpoint, with the intervening compact piece of $\gamma$ in a fixed flow tube. By a local branch we mean the trace of the orbits whose corresponding tail stays in the chosen endpoint neighborhood. Suppose that the local unstable branches of the zeros $x_\nu$ on $\Sigma^u$ and the local stable branches of the zeros $y_\nu$ on $\Sigma^s$ are $C^1$ submanifolds converging in $C^1$ to those of $x$ and $y$, and that the image of the unstable branch of $x$ under the flow from $\Sigma^u$ to $\Sigma^s$ meets the stable branch of $y$ transversally at $b$, in complementary dimensions. Then for $\nu$ large:
\begin{enumerate}[label=(\alph*)]
\item \emph{(persistence)} there is a unique $X_\nu$-trajectory $\gamma_\nu$ from $x_\nu$ to $y_\nu$ following this flow tube from the specified local unstable branch near $a$ to the specified local stable branch near $b$. The intersection is transverse, with the same sign as $\gamma$ when the orientations are continued;
\item \emph{(exhaustiveness)} any sequence of $X_\nu$-trajectories from $x_\nu$ to $y_\nu$ whose closures converge to $\overline\gamma$ in Hausdorff distance agrees with $\gamma_\nu$ for all sufficiently large $\nu$.
\end{enumerate}
\end{lemma}

Part (a) follows from the implicit function theorem applied to the two transported local traces. The point of (b) is that a trajectory converging to $\overline\gamma$ might, a priori, reach $x_\nu$ through some other, globally returning, branch. Ordered localization excludes this: applied to $w=x$ and to a point $w'$ slightly after $a$, it shows that the whole backward tail of the trajectory stays in a small neighborhood of $\{x\}\cup\gamma((-\infty,t_a])$, where $\gamma(t_a)=a$, so that its crossing with $\Sigma^u$ lies on the local unstable branch; and similarly near $b$ for the forward tail. For a hyperbolic zero the convergence of the local branches is standard; for a semistable zero of $-V_h$ itself it is Proposition~\ref{prop:semistable}(c), and for the logarithmic family it follows from the continuation of traces in Section~\ref{ss:log}. For the cometric family there is no endpoint zero near $r$. The relevant object there is the passage relation~\eqref{eq:passage}.

The second application distinguishes fields tangent to $Z$ from fields that cross it (Figure~\ref{fig:no-crossing}).

\begin{lemma}[No crossing in the limit]\label{lem:no-crossing}
Let $X_0=-V_h$, with $h$ generic $b$-Morse, and suppose that every $X_\nu$ is tangent to $Z$. Then no limit $L$ contains a semistable zero $r$ as an intermediate vertex whose incoming piece arrives from the positive side and whose outgoing piece leaves into the negative side.
\end{lemma}

\begin{proof}
Choose an adapted chart $C$ around $r$ in which $Z=\{z=0\}$ and $z>0$ is the positive side, and points $w$ on the incoming piece and $w'$ on the outgoing piece so close to $r$ that the arc $L[w,w']$ lies in $C$. Then $z(w)>0>z(w')$. By Lemma~\ref{lem:ordered-localisation}, for $\nu$ large the arc of $\gamma_\nu$ between points close to $w$ and to $w'$ lies in $C$, and it goes from $\{z>0\}$ to $\{z<0\}$. Being connected, it meets $Z$. But $Z$ is invariant under $X_\nu$, so an orbit that meets $Z$ is contained in $Z$, a contradiction.
\end{proof}

Notice that the argument is purely local, so the lemma holds also when the two local sides of $Z$ at $r$ belong to the same component of $M\setminus Z$, or when $Z$ is one-sided.

\subsection{An index count for broken trajectories}\label{ss:app-index-drop}
Let $X_0=-V_h$, with $h$ generic $b$-Morse and $V_h$ stratified Morse--Smale. As in Section~\ref{ss:compactness}, set $\iota(p)=\lambda_p$ for $p\in\Crit(h)$ and $\iota(r)=j_r$ for $r\in\Crit(h_Z)$. The dimension formulas use the tangential index $j_r$ at a semistable zero. The shift to $j_r+1$ occurs only in the cochain grading.

\begin{proposition}[Index constraints and finiteness of rigid transits]\label{prop:index-drop}
Let $L$ be as in Lemma~\ref{lem:compactness} with $X_0=-V_h$.
\begin{enumerate}[label=(\alph*)]
\item The index drop along each piece of $L$ is bounded below by the corresponding entry in the table of Section~\ref{ss:compactness}. In particular, $\iota$ never increases along $L$.
\item Suppose that the distinct endpoints $x,y$ form one of the four pairs $p\to q$ with $\lambda_p=\lambda_q+1$, $p\to r$ with $\lambda_p=j_r+1$, $s\to q$ with $j_s=\lambda_q$, or $s\to r$ with $j_s=j_r$. If $L$ goes from $x$ to $y$, it is either a single trajectory of $V_h$ in $M\setminus Z$, or a chain whose intermediate vertices are semistable zeros $r_l$ with $j_{r_l}=\iota(y)$, each of them entered from its positive side and left into its negative side. If all the $X_\nu$ are tangent to $Z$, the limit is a single trajectory.
\item Each of the four kinds of rigid trajectories $p\to q$, $p\to r^+$, $s^-\to q$, $s^-\to r^+$ in $M\setminus Z$ forms a finite set. Along every rigid transit the values $h_Z(r_l)$ strictly decrease, so there are finitely many rigid transits between any two critical points of $h$.
\end{enumerate}
\end{proposition}

\begin{proof}
(a) By the stratified Morse--Smale condition, the moduli space containing each piece of $L$ is cut out transversally and has nonnegative dimension. Section~\ref{ss:dimensions} therefore gives $\lambda_p-\lambda_q-1\ge0$ and $\lambda_p-j_r-1\ge0$ for pieces starting at a critical point of $h$, $j_r-\lambda_q\ge0$ and $j_r-j_s\ge0$ for pieces leaving a semistable zero off $Z$, and $j_r-j_s-1\ge0$ for pieces in $Z$. By Proposition~\ref{prop:semistable}(a), pieces off $Z$ approach semistable zeros from the positive side and leave them on the negative side.

(b)To carry out the index count, we sum the drops along the pieces. The total index drop $\iota(x)-\iota(y)$ is one for the first two pairs. By (a), the entire drop occurs along the first piece, since $x$ is a critical point of $h$. For the last two pairs, the total is zero, so every piece preserves the index. In all four cases, (a) rules out intermediate critical points of $h$ and pieces contained in $Z$. Each intermediate vertex is therefore a semistable zero $r_l$ with $j_{r_l}=\iota(y)$, entered from its positive side and left on its negative side. If all the $X_\nu$ are tangent to $Z$, Lemma~\ref{lem:no-crossing} excludes such vertices.

(c) Suppose that one of the four rigid spaces contained infinitely many distinct trajectories $\gamma_\nu$. Apply Lemma~\ref{lem:compactness} with $X_\nu=X_0=-V_h$, which is tangent to $Z$. By (b), a subsequence converges to a single rigid trajectory $\gamma$ of the same type, and by Lemma~\ref{lem:branch-id}(b), $\gamma_\nu=\gamma$ for $\nu$ large, a contradiction. Finally, $h$ strictly decreases along trajectories in $M\setminus Z$ and tends to $h_Z(r)$ at a semistable zero $r$, so the values $h_Z(r_l)$ strictly decrease along a transit. Therefore, a transit has at most $\#\Crit(h_Z)$ intermediate vertices, and there are finitely many choices for its pieces.
\end{proof}

\section{AI use declaration}

All mathematical results and proofs presented in this article are entirely the authors' own work. They were obtained without any AI assistance in the fall of 2025, during Alberto Ibort's visit to Eva Miranda at ETH Zurich. The proofs were written out in full only recently. The use of ChatGPT Astra 6.3 and Claude Fable was confined to the preparation of the manuscript, specifically to revising the final drafts, preparing some of the figures, and improving the clarity and readability of the exposition.

\end{document}